\documentclass[11pt,a4paper]{article}
\usepackage{spdarxiv}

\usepackage{amsmath,amssymb,amsthm,mathtools}
\usepackage{tikz}
\usetikzlibrary{arrows.meta,positioning,fit,calc,backgrounds,
  decorations.pathreplacing,matrix,shapes.geometric}
\pgfdeclarelayer{background}
\pgfdeclarelayer{foreground}
\pgfsetlayers{background,main,foreground}
\usepackage{pgfplots}
\pgfplotsset{compat=1.18}
\usepackage[skip=.6\baselineskip plus 2.4pt]{parskip}
\usepackage{titlesec}
\usepackage{microtype}
\usepackage{algorithm}
\usepackage{algpseudocode}
\usepackage{booktabs}
\usepackage{array}
\usepackage{tabularx}
\usepackage{needspace}
\usepackage{etoolbox}
\usepackage{caption}
\usepackage{xcolor}
\usepackage{colortbl}
\usepackage{url}
\usepackage{natbib}
\usepackage{xspace}
\usepackage{mdframed}
\usepackage{tcolorbox}
\tcbuselibrary{skins,breakable,theorems}

\definecolor{vsBlue}{HTML}{336C9C}
\definecolor{vsViolet}{HTML}{7A5FA6}
\definecolor{vsOrange}{HTML}{FF3E24}   
\definecolor{vsGreen}{HTML}{4A9470}
\definecolor{vsGray}{HTML}{6C7A88}
\definecolor{vsInk}{HTML}{1F2A33}
\definecolor{vsPaper}{HTML}{FAF6EE}    

\newcommand{\vsramp}[1]{%
    \colorlet{vs#1Text}{vs#1!74!black}%
    \colorlet{vs#1Deep}{vs#1!72}%
    \colorlet{vs#1Strong}{vs#1!52}%
    \colorlet{vs#1Mid}{vs#1!30}%
    \colorlet{vs#1Soft}{vs#1!15}%
    \colorlet{vs#1Wash}{vs#1!7}}
\vsramp{Blue}\vsramp{Violet}\vsramp{Orange}\vsramp{Green}\vsramp{Gray}
\colorlet{vsLine}{vsGrayMid}      
\colorlet{vsSurface}{vsGrayWash}  
\colorlet{vsHue}{vsGrayText}      

\newcommand{\vsfigure}{\renewcommand{\sfdefault}{phv}}
\newcommand{\vshead}[1]{{\bfseries\color{vsHue}#1}}

\tikzset{
    vs/base/.style={x=1cm,y=1cm,font=\sffamily\fontsize{9}{11}\selectfont,
        every node/.append style={text=vsInk}},
    vs/nohyphen/.style={execute at begin node={\hyphenpenalty=10000\exhyphenpenalty=10000}},
    vs/small/.style={font=\sffamily\fontsize{8}{9.6}\selectfont},
    vs/title/.style={font=\sffamily\bfseries\fontsize{9}{11}\selectfont,align=center,
        text height=1.6ex,text depth=0.5ex},
    vs/caption/.style={vs/small,text=vsGrayText,align=center,text width=3cm},
    vs/box/.style={draw=#1,line width=0.5pt,rounded corners=2pt,fill=vsPaper,
        align=center,inner sep=3pt,vs/nohyphen,
        execute at begin node={\colorlet{vsHue}{#1Text}\hypersetup{linkcolor=vsHue}}},
    vs/box/.default=vsGray,
    vs/panel/.style={draw=vsLine,line width=0.5pt,rounded corners=4pt,fill=vsSurface},
    vs/group/.style={draw=#1Mid,line width=0.5pt,rounded corners=4pt,fill=#1Wash},
    vstip/.tip={Stealth[length=2.3mm,width=1.55mm,inset=0.6mm]},
    vs/flow/.style={-vstip,line width=0.6pt,draw=vsGrayText,shorten >=0.5pt,
        line cap=round,line join=round},
    vs/link/.style={{Circle[length=2.4pt,width=2.4pt]}-{Circle[length=2.4pt,width=2.4pt]},
        line width=0.6pt,draw=vsGray},
    vs/dot/.style={fill=vsInk!#1},
    vs/tag/.style={circle,draw=vsGrayText,line width=0.5pt,fill=vsPaper,
        font=\sffamily\bfseries\fontsize{7.5}{8}\selectfont,inner sep=0pt,
        minimum size=0.4cm,text=vsInk},
}

\newcommand{\method}{SPD-PDHG\xspace}
\newcommand{\R}{\mathbb{R}}
\newcommand{\Rp}{\mathbb{R}_{+}}
\newcommand{\E}{\mathbb{E}}
\DeclareMathOperator{\proj}{proj}
\DeclareMathOperator{\dist}{dist}
\DeclareMathOperator{\diag}{diag}
\DeclareMathOperator{\nnz}{nnz}
\DeclareMathOperator*{\argmin}{arg\,min}

\newlength{\spdthmtop}
\makeatletter
\newcommand{\spd@thmtop}{%
  \par\if@nobreak\else\addvspace{\spdthmtop}\fi}
\makeatother

\colorlet{spdBoxBack}{vsPaper}           
\definecolor{spdBoxFrame}{HTML}{8F826E}  
\tcbset{
  spdspotlight/.style={
    enhanced,
    breakable,
    colback=spdBoxBack,
    colframe=spdBoxFrame,
    boxrule=0.75pt,
    arc=2pt,
    left=8pt, right=8pt, top=6pt, bottom=6pt,
    before skip=\spdthmtop,
    after skip=\spdthmtop,
  },
  spdassumption/.style={
    spdspotlight,
    colback=white,
    colframe=black,
    before skip=\parskip,
    after skip=\parskip,
  },
}
\newcommand{\spotlightenv}[1]{\tcolorboxenvironment{#1}{spdspotlight}}
\newtcolorbox{spotlight}[1][]{spdspotlight,#1}

\spotlightenv{theorem}                           
\spotlightenv{proposition}                       
\tcolorboxenvironment{assumption}{spdassumption} 
\tcbset{spdproof/.style={spdassumption, parbox=false}}
\newenvironment{thmproof}[1][\proofname]
  {\begin{tcolorbox}[spdproof]\begin{proof}[#1]}
  {\end{proof}\end{tcolorbox}}

\makeatletter
\newcommand{\spd@opentop}{\def\thm@space@setup{\thm@preskip=\parskip \thm@postskip=0pt}}
\AtBeginEnvironment{lemma}{\spd@opentop}
\AtBeginEnvironment{corollary}{\spd@opentop}
\AtBeginEnvironment{definition}{\spd@opentop}
\apptocmd{\th@remark}{\thm@preskip=\parskip \thm@postskip=0pt}{}{}
\makeatother

\definecolor{positive}{HTML}{004080}
\colorlet{posText}{positive}
\definecolor{negative}{HTML}{9E0E4C}
\colorlet{negText}{negative}
\definecolor{contrary}{HTML}{6A1B9A}
\colorlet{conText}{contrary}
\definecolor{highlight}{HTML}{FF3E24}
\colorlet{hltText}{highlight!90!black}
\definecolor{emphasis}{HTML}{016040}
\colorlet{empText}{emphasis}
\definecolor{neutral}{gray}{0.5}
\colorlet{mutedText}{neutral!65!positive}

\newcommand{\pos}[1]{\textcolor{posText}{#1}}
\newcommand{\nev}[1]{\textcolor{negText}{#1}}
\newcommand{\con}[1]{\textcolor{conText}{#1}}
\newcommand{\hlt}[1]{\textcolor{hltText}{#1}}
\newcommand{\emp}[1]{\textcolor{empText}{#1}}
\newcommand{\muted}[1]{\textcolor{mutedText}{#1}}

\title{Spectral Prioritized Dynamic PDHG}
\runningtitle{Spectral Prioritized Dynamic PDHG}

\authors{Gia-Hung Pham$^{\dagger\ddagger}$\quad Hung The Tran$^{\ast\dagger}$}
\affiliations{$^{\dagger}$Quantum AI \& Cyber Security Institute (QACI), FPT Corporation.\\$^{\ddagger}$Secondary research contact: \href{mailto:vibelivinginrl@gmail.com}{\texttt{vibelivinginrl@gmail.com}}.}
\contact{\{HungPG5, HungTT5\}@fpt.com}
\titlefootnote{$^{\ast}$Corresponding author.}

\begin{document}
\maketitle

\begin{abstract}
To solve extreme-scale Linear Programs (LPs), a simple but unavoidable step is to partition the \hlt{constraint matrix}
into submatrices (\textbf{meshes}) so first-order methods can step \emph{asynchronously in a controlled manner}.
D-PDLP \citep{li2026dpdlp} and cuOpt \citep{nvidia2026cuopt} follow this recipe, sweeping PDHG updates over all
meshes across multiple GPUs using either even-division load balance or unweighted min-cut. Updating one mesh
often propagates slack residuals to its neighbors. Both solvers, however, stop at a static partition-and-sweep
structure, sweeping meshes uniformly and ignoring magnitude-weighted primal--dual coupling. We introduce
\con{\textbf{\method}}, which: \textbf{(1)} applies a transport-sharpness power $\kappa$ to the bipartite graph and
runs \textbf{\hlt{S}pectral} clustering on primal and dual support variables, dividing the matrix into dense diagonal
\textbf{core} and sparse off-diagonal \emph{halo} meshes with a coarse coupling graph; \textbf{(2)} casts the
partition-then-sample structure of distributed PDHG as a \textbf{\hlt{D}ynamic} program, formalized through a masked
PDHG operator $\mathcal T_e$ per mesh $e$; and \textbf{(3)} distributes and orders subproblem updates in a
\textbf{\hlt{P}rioritized}-sweeping way. Here we use \pos{spectral graph machinery} to give clustering
geometric preservation, a step beyond memory savings, while sampling on graph-diffused residuals speeds
multi-hop residual propagation. Thus, the three ``\textbf{\hlt{SPD}}'' pillars combine cleanly into one framework.
We prove that under any core-anchored sampling law held after warm-up, iterates converge almost surely, averaged shadows attain
an expected $O(1/T)$ restricted gap, and expected squared KKT residuals decay linearly on bounded trajectories.
We further pose a convex inverse-marginal joint-measure energy, a relaxation of bipartite min-cut, to fit the
joint law with a certified optimality ratio. Together, these results establish explicit
\con{break-even and bounded-price} conditions settling where our \textbf{\hlt{SPD}} design beats uniform sweeps.
\end{abstract}

\section{Introduction}
\label{sec:intro}

\smallskip
Since first-order methods replace super-quadratic matrix factorizations by \hlt{sparse matrix--vector products},
they map well onto GPUs and now form the backbone for industrial linear programs far beyond the reach of classical
methods \citep{luOverviewGPUbasedFirstOrder2025}.
Following this insight, PDLP \citep{chambolle2011firstorder,applegate2021pdlp,applegate2025pdlp} turns PDHG 
into a practical solver through scaling, restarts, and careful termination. Successor GPU solvers of cuPDLP
and cuPDLPx push single-device solvers to their limits \citep{lu2023cupdlp,luCuPDLPxFurtherEnhanced2025}.
Once the instance footprint outgrows one device's capacity, D-PDLP \citep{li2026dpdlp} scales by splitting
the matrix over a two-dimensional device grid and distributing each full sweep into chunked subroutines
across multiple GPU hosts, communicating via \texttt{AllReduce} semantics.

Within one sweep, every matrix tile performs the same optimizer step regardless of its status, incomplete
or converged. D-PDLP splits rows and columns for nonzero balance alone, and cuOpt goes further by cutting
cross-GPU traffic with graph partitioning \citep{nvidia2026cuopt}, yet both still execute \nev{full sweeps
over every block}. One can adopt structure-aware partitioning techniques, like \hlt{spectral co-clustering}
\citep{dhillon2001coclustering,vonluxburg2007clustering} on the constraint matrix to separate dense diagonal
regions from thin off-diagonal mediums, so an asynchronous solver can sample them with more efficiency within
the dense locality.

\smallskip
In practice, residual progress in large LPs concentrates along proximal coupled regions. Because each nonzero entry
couples one primal coordinate to a dual constraint, a large residual on one side signals pressure on the other.
When weighted by coefficient magnitudes, these regional gaps quantify how strongly supply and demand interact.
Thus the constraint matrix carries two complementary spaces: an \pos{endogenous coupling transport geometry}, plus,
once the variables $(x,y)$ evolve, a \con{state-dependent evolving gap field}.

Dynamic programming has a long history of backup-ordering acceleration. In reinforcement learning,
prioritized sweeping \citep{moore1993prioritized,wingate2005prioritization} is one realization that updates states
with the largest expected value change first. A recent upgrade \citep{pham2026graph} uses a \pos{graph successor
operator} to propagate urgency over the transition graph, covering infinite-discounting paths.

Stochastic-PDHG \citep{chambolle2018stochastic,alacaoglu2022convergence,xiao2026dspdhg} and
Asynchronous Prioritized Sweeping \citep{bertsekas1989parallel,schaul2016prioritized} show that sampled, dynamic block updates
\pos{preserve guarantees of full sweeps} when steps are corrected by their selection probabilities.

Uniting the two ideas, our proposal, \method, inherits the stochastic-dynamical foundation of distributional
sampling, proposes to \hlt{sample block pairs by residual priority}, and keeps the guarantees of full sweeps,
so arithmetic goes where the residual is largest.

\begin{figure}[t]
  \centering\vsfigure
  \input{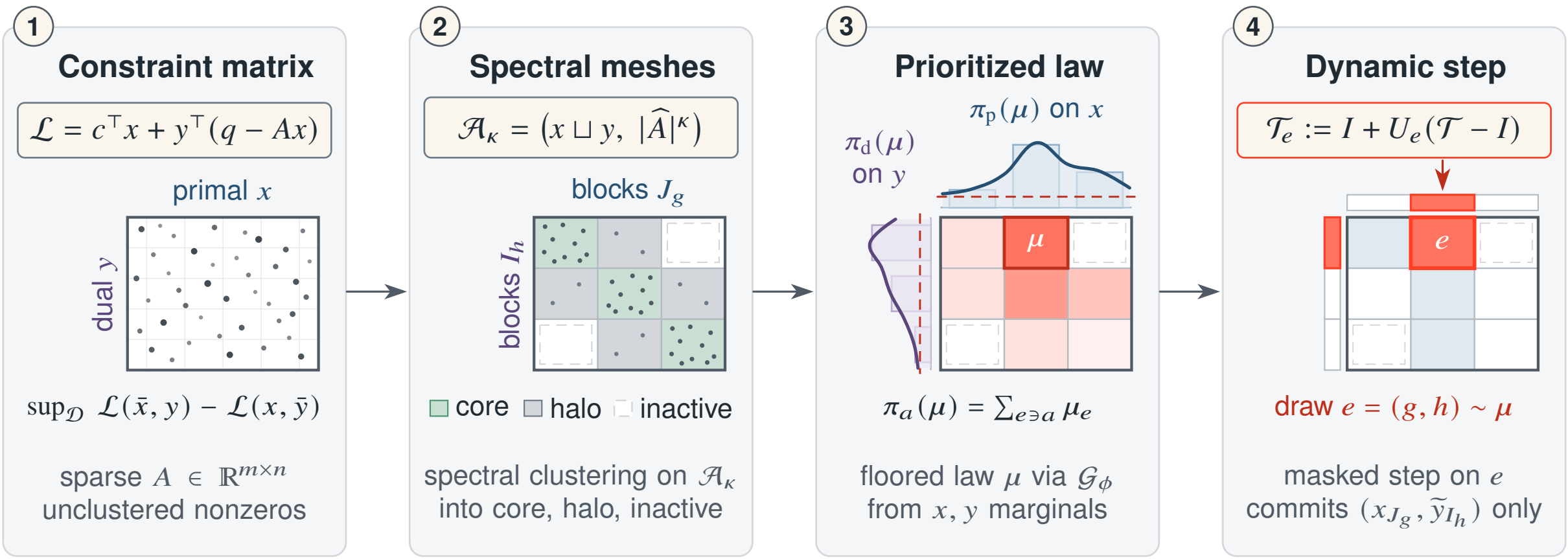}
  \caption{\small Overview of \method. From a sparse constraint matrix (1), spectral
  clustering on $\mathcal A_\kappa$ forms core, halo, and inactive meshes (2),
  diffused block residuals fit a floored sampling law $\mu$ with primal and dual
  selection marginals $\pi_{\mathrm p}(\mu), \pi_{\mathrm d}(\mu)$ (3), and each
  step applies the masked dynamic operator $\mathcal T_e$ on a drawn mesh
  $e\sim\mu$ (4).}
  \label{fig:overview}
\end{figure}

\subsection*{Bird-eye view}

At every step, the solver applies the \hlt{\textbf{dynamic} masked map}
\[
  \mathcal T_e:=I+U_e(\mathcal T-I),
\]
which commits the exact PDHG map $\mathcal T$ on one block pair $e\sim\mu$ through its projector $U_e$.
\Cref{fig:overview} shows how \method chooses $\mu$. Applying a \emph{topology-aware partitioner}, like
\hlt{\textbf{Spectral} co-clustering}, on the sharpened coupling graph $\mathcal A_\kappa$ forms dense diagonal
``\textbf{cores}'' and sparse off-diagonal ``\muted{halos}''. Varying $\kappa$ trades off nonzero count
($\kappa=0$) against magnitude-weighted coupling ($\kappa>0$).

Aggregating entry weights across each cluster pair then forms the coarse bipartite graph $\mathcal A_{\mathrm{crs}}$.
Under this meso-graph, we form the \pos{Green operator} $\mathcal G_\phi$ that diffuses block residuals $\rho$
across clusters in the style of GTA-PS \citep{pham2026graph}. The \hlt{\textbf{prioritized} law} then fits a floored convex
program to those diffused scores,
\[
  w:=\bigl(\rho+\beta\,\mathcal G_\phi\rho\bigr)^{\eta},
  \qquad
  \mu\approx\argmin_{\mu'\in\mathcal S_\xi}F_w(\mu'),
\]
like prioritized experience replay \citep{schaul2016prioritized}, except with a \pos{convex certificate}
instead of a \nev{heuristic queue}. These lenses yield three contributions:

\subsection*{Contributions}

\begin{enumerate}
  \item \emph{\textbf{\hlt{S}pectral} bipartite meshes.} We lift the constraint matrix $\widehat A$
    (\cref{sec:prelim}) into a bipartite coupling graph $\mathcal A_\kappa$ with entrywise power
    $\kappa\ge0$, where $\kappa=0$ \pos{recovers unweighted uniform partition} as in D-PDLP/cuOpt.
    Spectral co-clustering partitions the normalized mixture $(1-\varsigma) \mathcal A_0 + 
    \varsigma\mathcal A_\kappa$ into dense diagonal \textbf{core}, sparse off-diagonal \emp{halo},
    and omitted \muted{inactive} meshes on the device grid. Aggregating entry weights across block pairs induces
    the coarse transition walk $\mathcal P_{\mathrm{crs}}$, which yields the Green resolvent $\mathcal G_\phi$
    for multi-hop residual diffusion.

  \item \emph{\textbf{\hlt{P}rioritized} dynamic-programming law.} Viewing block updates as backup allocation
    in dynamic programming, we treat block residuals $\rho$ as block scores, diffuse them through
    $\mathcal G_\phi$, and apply power normalization. A convex inverse-marginal energy program fits
    the joint law $\mu$ with a \pos{certified optimality ratio}. Raising a probability floor $\xi$
    on uniform core sampling keeps iteration counts within $1/\xi$ of that baseline.

  \item \emph{\textbf{\hlt{D}ynamic} masked PDHG and complexity.} Each step samples $e\sim\mu$ and commits
    the masked operator $\mathcal T_e:=I+U_e(\mathcal T-I)$ through exact two-hop halo access sets, so
    \pos{full-sweep fixed points stay unchanged} and three-hop separated draws commute concurrently.
    Under any core-anchored law held after the warm-up horizon $k_{\mathrm{warm}}$, iterates converge almost surely,
    averaged shadows attain an $O(1/T)$ ergodic gap, and bounded LP trajectories
    contract linearly. One random shadow checkpoint per epoch gives a finite-epoch
    tail bound and an $O(\ln(1/\varepsilon))$ expected wait on LPs, while $Q\ge 2$ clones of one iterate
    module turn the checkpoint tail into an expected wait.
\end{enumerate}

Finally, a capsuled inflation statistic $\chi_\mu$ will dictate the desired arithmetic fruition where our \hlt{\textbf{SPD}}
design reduces cost against full sweeps.

\section{Preliminaries}
\label{sec:prelim}

\subsection{LP saddle form}

Consider the primal LP $\min_{x}\{c^\top x : A_1x\ge q_1,\ A_2x=q_2,\ \ell\le x\le u\}$ with $m_1$ inequality rows,
$m_2$ equality rows, and possibly infinite bounds $\ell\le u$. With $m:=m_1+m_2$, $A:=[A_1;A_2]\in\R^{m\times n}$,
$q:=[q_1;q_2]$, $X:=[\ell,u]$, and $Y:=\Rp^{m_1}\times\R^{m_2}$, the problem takes the saddle-point form
\begin{equation}
  \min_{x\in X}\max_{y\in Y}\ \mathcal L(x,y):=c^\top x+y^\top(q-Ax).
  \label{eq:saddle}
\end{equation}
Because $X$ and $Y$ are products of intervals, projections reduce to \pos{coordinate-wise clamps}, and \con{all coupling
lives in $Ax$ and $A^\top y$}. We assume the optimal saddle set $Z^\star$ is nonempty and $A$ has no empty row
or column. We pose the Karush--Kuhn--Tucker conditions as
\[
0\in\Phi(x,y)+\operatorname{nc}_{X\times Y}(x,y),
\]
where $\Phi(x,y):=(c-A^\top y,\,Ax-q)$ and $\operatorname{nc}_{X\times Y}$ denotes the normal cone of $X\times Y$.

\subsection{Shifted-state PDHG}

On \eqref{eq:saddle}, given diagonal step matrices $\Gamma,\Sigma\succ0$ whose scaled matrix $\widehat A:=\Sigma^{1/2}A\Gamma^{1/2}$ obeys $\|\widehat A\|_2\le\vartheta<1$, standard Chambolle--Pock PDHG \citep{chambolle2011firstorder} alternates a dual
projection and a primal projection with primal extrapolation (a splitting linked to preconditioned ADMM):
\begin{equation}
  y^{t+1}=\proj_Y\Bigl(y^t+\Sigma\bigl(q-A(2x^t-x^{t-1})\bigr)\Bigr),\qquad
  x^{t+1}=\proj_X\bigl(x^t-\Gamma(c-A^\top y^{t+1})\bigr),
  \label{eq:pdhg-std}
\end{equation}
initializing the prior primal iterate at $x^0$ for $t=0$. In these coordinates, the extrapolation $2x^t-x^{t-1}$ depends on two primal
iterates and the classical Lyapunov metric couples $x$ and $y$ through $A$. Folding that extrapolation into
the shifted dual $\widetilde y^t:=y^t-\Sigma A(x^t-x^{t-1})$ with $\widetilde y^0=y^0$ gives:
\[
\widetilde y^t+\Sigma(q-Ax^t)=y^t+\Sigma\bigl(q-A(2x^t-x^{t-1})\bigr),
\]

So the shifted state $z=(x,\widetilde y)$ carries the full step. From this, one sweep evaluates the proximal
\emph{shadow} $(\bar x,\bar y)$ and shifted map $\mathcal T$ in three stages (dual projection, primal projection,
and dual shift):
\begin{equation}
  \bar y=\proj_Y\bigl(\widetilde y+\Sigma(q-Ax)\bigr),\qquad
  \bar x=\proj_X\bigl(x-\Gamma(c-A^\top\bar y)\bigr),\qquad
  \mathcal Tz:=\bigl(\bar x,\ \bar y-\Sigma A(\bar x-x)\bigr).
  \label{eq:shifted-map}
\end{equation}

\pos{The operator $\mathcal T$ wraps the PDHG operation}. Its fixed points coincide with the optimal facet
$Z^\star$  and each step matches one Chambolle--Pock iteration \eqref{eq:pdhg-std}. Under the diagonal metric
$W:=\diag(\Gamma^{-1},\Sigma^{-1})$ and the PDHG matrix \citep{lu2023geometry}
$\displaystyle M:=\left[\begin{smallmatrix}\Gamma^{-1}&A^\top\\A&\Sigma^{-1}\end{smallmatrix}\right]\succ0$,
$\mathcal T$ obeys the \pos{Fej\'er descent}
\begin{equation}
  \|\mathcal Tz-z^\star\|_W^2\le\|z-z^\star\|_W^2-\|\mathcal Tz-z\|_M^2,
  \qquad z^\star\in Z^\star,
  \label{eq:map-descent}
\end{equation}
with $\|r\|_M^2\ge(1-\vartheta)\|r\|_W^2$ for $r:=\mathcal Tz-z$ (\cref{lem:basic}). Because $W$ is diagonal
and the coupling $A$ stays inside the decrement $\|r\|_M^2$, coordinate masks commute with $W$ when
\cref{sec:mesh} localizes $\mathcal T$ to one mesh.

\smallskip
\subsection{Primal--dual bipartite model}

Any nonzero entry $A_{hg}\neq 0$ couples primal variable $x_g$ ($g\in\{1,\dots,n\}$) with dual counterpart $y_h$
($h\in\{1,\dots,m\}$). Hence the support entries of $A$ forms a \pos{bipartite graph} between two sides~\citep{hendrickson2000partitioning}.

In multi-GPU execution \citep{li2026dpdlp}, $A$ is partitioned in a 2D grid, acting on part-wise \texttt{AllReduce}
products $A_e\,x$ and $A_e^\top\,y$. Building on this, \method separates solver design into two layers (\cref{tab:spine}).
The \hlt{frame layer} fixes the partition geometry and active access sets under any positive-marginal sweep law, so
\pos{full-sweep convergence holds}. The \hlt{iterate layer} guides the warm iterate $z^0=(x^0,y^0)$ through
masked updates. \cref{tab:notation} lists the core symbols used below.

\medskip
\section{Related work and application}
\label{sec:related}

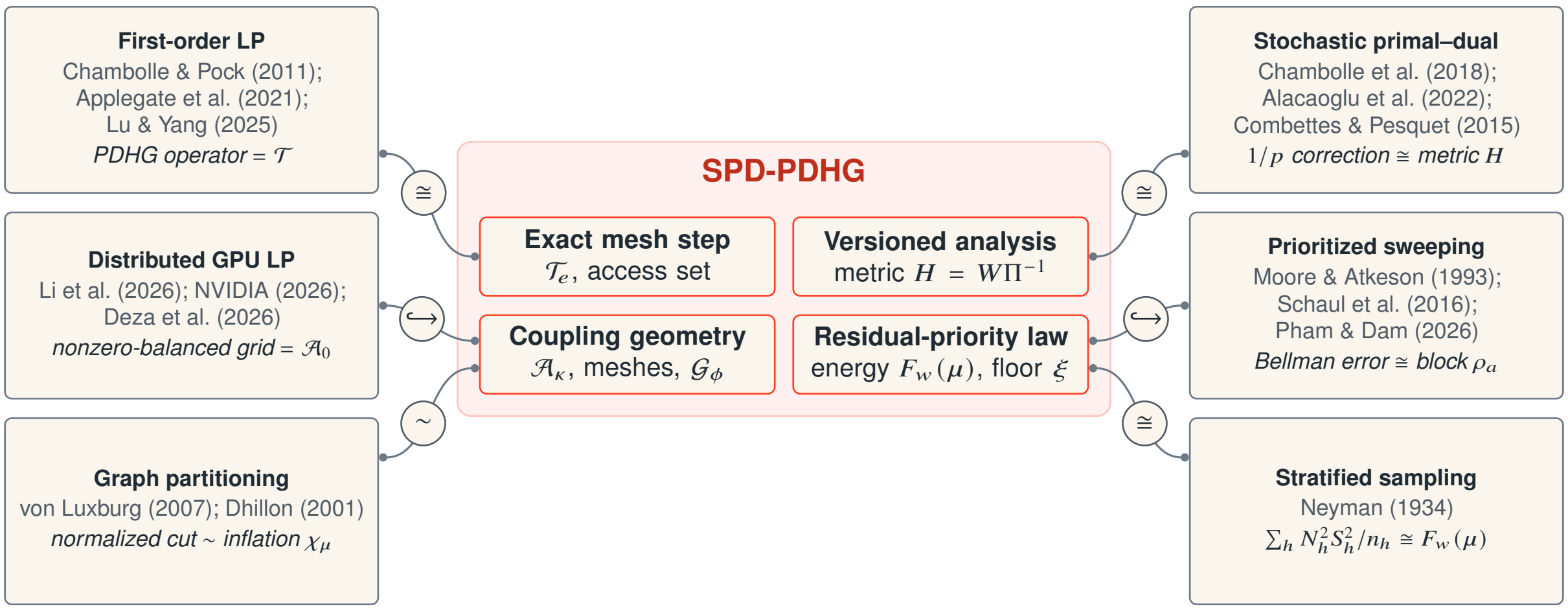
\begin{figure}[t]
  \centering\vsfigure
  \begin{tikzpicture}[vs/base,
    comp/.style={vs/box=vsOrange,minimum width=2.9cm,minimum height=0.8cm,
        text width=2.8cm,font=\sffamily\fontsize{7.5}{9}\selectfont},
    spore/.style={vs/box=vsGray,align=flush center,minimum height=1.9cm,
        text width=3.6cm,font=\sffamily\fontsize{6.5}{7.8}\selectfont},
    link/.style={vs/link},
    grade/.style={vs/tag,minimum size=0.45cm,font=\fontsize{8}{8}\selectfont}]
\def\sx{6.05}   
\def\sy{2.1}    

\node[comp] (step) at (-1.6, 0.5) {\textbf{Exact mesh step}\\ $\mathcal T_e$, access set};
\node[comp] (geom) at (-1.6,-0.5) {\textbf{Coupling geometry}\\ $\mathcal A_\kappa$, meshes, $\mathcal G_\phi$};
\node[comp] (anal) at ( 1.6, 0.5) {\textbf{Versioned analysis}\\ metric $H=W\Pi^{-1}$};
\node[comp] (law)  at ( 1.6,-0.5) {\textbf{Residual-priority law}\\ energy $F_w(\mu)$, floor $\xi$};
\coordinate (htop) at (0,1.45);
\begin{scope}[on background layer]
    \node[vs/group=vsOrange,fit=(step)(geom)(anal)(law)(htop),inner sep=0.22cm] (hub) {};
\end{scope}
\node[font=\sffamily\bfseries\fontsize{9}{11}\selectfont,text=vsOrangeText]
    at ($(hub.north)+(0,-0.3)$) {\method};

\node[spore] (lp) at (-\sx, \sy) {\textbf{First-order LP}\\[1pt]
    {\color{vsGrayText}Chambolle~\&~Pock~(2011); Applegate~et~al.~(2021); Lu~\&~Yang~(2025)}\\[1pt]
    \emph{PDHG operator $=\mathcal T$}};
\node[spore] (dist) at (-\sx,0) {\textbf{Distributed GPU LP}\\[1pt]
    {\color{vsGrayText}Li~et~al.~(2026); NVIDIA~(2026); Deza~et~al.~(2026)}\\[1pt]
    \emph{nonzero-balanced grid $=\mathcal A_0$}};
\node[spore] (spec) at (-\sx,-\sy) {\textbf{Graph partitioning}\\[1pt]
    {\color{vsGrayText}von~Luxburg~(2007); Dhillon~(2001)}\\[1pt]
    \emph{normalized cut $\sim$ inflation $\chi_\mu$}};

\node[spore] (spd) at (\sx, \sy) {\textbf{Stochastic primal--dual}\\[1pt]
    {\color{vsGrayText}Chambolle~et~al.~(2018); Alacaoglu~et~al.~(2022); Combettes~\&~Pesquet~(2015)}\\[1pt]
    \emph{$1/p$ correction $\cong$ metric $H$}};
\node[spore] (ps) at (\sx,0) {\textbf{Prioritized sweeping}\\[1pt]
    {\color{vsGrayText}Moore~\&~Atkeson~(1993); Schaul~et~al.~(2016); Pham~\&~Dam~(2026)}\\[1pt]
    \emph{Bellman error $\cong$ block $\rho_a$}};
\node[spore] (ney) at (\sx,-\sy) {\textbf{Stratified sampling}\\[1pt]
    {\color{vsGrayText}Neyman~(1934)}\\[1pt]
    \emph{$\sum_h N_h^2S_h^2/n_h\cong F_w(\mu)$}};

\foreach \s/\q/\c/\p/\g in {lp/-0.55/step/0/\cong, dist/0/geom/0.14/\hookrightarrow,
                            spec/0.55/geom/-0.14/\sim}{
    \draw[link] ($(\s.east)+(0,\q)$) to[out=0,in=180] node[grade,pos=0.42] {$\g$}
        ($(\c.west)+(0,\p)$);
}
\foreach \s/\q/\c/\p/\g in {spd/-0.55/anal/0/\cong, ps/0/law/0.14/\hookrightarrow,
                            ney/0.55/law/-0.14/\cong}{
    \draw[link] ($(\s.west)+(0,\q)$) to[out=180,in=0] node[grade,pos=0.42] {$\g$}
        ($(\c.east)+(0,\p)$);
}
\end{tikzpicture}%
  \caption{Prior work as spores around \method.}
  \label{fig:hub-spore}
\end{figure}

\smallskip
We visualize our standing in modern first-order LP optimization using a hub-spoke topology.
\Cref{fig:hub-spore} links six areas of prior work to the four parts of \method, and \cref{tab:position}
compares both applied LP solvers and algorithmic primal--dual methods.

\medskip
On each edge in \cref{fig:hub-spore}, we lend the notions:
\begin{itemize}
    \item $\cong$ (isomorphism) means the same equations or objective \textbf{hold} and \pos{the proof transfers directly},
    \item $\hookrightarrow$ (embedding) means the method enters as a special parameter case or heuristic
    \nev{without its convergence proof transferring}, and
    \item $\sim$ (analogy) denotes a qualitative proxy to prior work.
\end{itemize}

\Cref{tab:bridges} in \cref{app:bridges} details the full credits, with the proper tag, among its rows.

\medskip
\subsection{Dynamic first-order LP steps}

\smallskip
PDHG~\citep{chambolle2011firstorder} with diagonal steps~\citep{pock2011diagonal} became practical
on large LPs, not only by its friendly gradient-plus-projection arithmetic, but also for the huge
engineering efforts in PDLP~\citep{applegate2021pdlp,applegate2025pdlp}, throughout scaling,
adaptive stepsizes, restarts, and infeasibility checks~\citep{applegate2024infeasibility}.
With restarts, LP sharpness gives a linear rate through a polyhedral Hoffman bound \citep{applegate2021restarts,lu2023geometry,xiongComputationalGuaranteesRestarted2026}.

On one GPU, this line led to cuPDLP.jl~\citep{lu2023cupdlp}, restarted
Halpern PDHG~\citep{luRestartedHalpernPDHG2024},
MPAX~\citep{lu2024mpax},
cuPDLPx~\citep{luCuPDLPxFurtherEnhanced2025},
HPR-LP~\citep{chenRelationshipsGPUAcceleratedFirstOrder2025,chenHPRLPImplementationHPR2026},
and H-PDLP~\citep{lu2026hpdlp}.
See the recent survey~\citep{luOverviewGPUbasedFirstOrder2025} for a full overview.
GALLOP~\citep{sul2026gallop} tunes step, history, and restart rules with RL \con{over full sweeps}.

When blocks are picked by their selection probabilities, random masked updates still maintain full-sweep
convergence. Random-sweep quasi-Fej\'er steps converge almost surely~\citep{combettes2015stochastic}, and
SPDHG~\citep{chambolle2018stochastic,alacaoglu2022convergence} added $O(1/T)$ gap bounds and linear rates
under metric subregularity. RB-PDA~\citep{hamedani2026rbpda} and DSPDHG~\citep{xiao2026dspdhg} then
brought block sampling to both primal and dual blocks.

\medskip
\paragraph{How we use it}
At $B=1$ (\cref{sec:graph}), the masked map $\mathcal T_e$ equals the full preconditioned PDHG step
$\mathcal T$ in \eqref{eq:shifted-map} ($\cong$), and LP sharpness enters \cref{thm:linear} as $\gamma_R$.
Within each scheduler version $\mu$ over meshes $e=(g,h)$ (\cref{sec:law}), the masked selector
$U_{e}=\diag(\mathbf 1_{J_g},\mathbf 1_{I_h})$ is diagonal, so its expectation
\[
\Pi := \E[U_{e}] = \diag\bigl(\diag_g(\pi_{\mathrm p,g} I_{|J_g|}),\,\diag_h(\pi_{\mathrm d,h} I_{|I_h|})\bigr)
\]
is diagonal too, targeting $x_g$ and $y_h$ respectively. The Lyapunov metric $H:=W\Pi^{-1}$
(\cref{sec:theory-descent}, \eqref{eq:lyapunov}) enforces $H\Pi=W$ to cancel unequal visit rates in expectation,
matching SPDHG as a direct isomorphism ($\cong$). On the shifted state \eqref{eq:shifted-map},
masked steps $\mathcal T_e$ \pos{keep the descent metric $M$} of \eqref{eq:map-descent}
and commute whenever neither step alters the other's input footprint (\cref{lem:commute}).

\medskip
\subsection{Prioritized sampling and flow}

Prioritized sweeping~\citep{moore1993prioritized,wingate2005prioritization} and asynchronous
dynamic programming~\citep{bertsekas1989parallel,sutton2018reinforcement} pick states with the largest Bellman or
temporal-difference error first instead of sweeping every state. Prioritized experience
replay~\citep{schaul2016prioritized} upgraded that deterministic queue into random draws
via a priority power and importance weights. GTA-PS~\citep{pham2026graph} then augments the
priority score with a graph-diffused potential across the transition graph using directed resolvents.

\medskip
In \method (\cref{sec:graph,sec:law}), block residuals $\rho$ act as Bellman errors ($\hookrightarrow$),
the coarse Green operator $\mathcal G_\phi$ in \eqref{eq:green} spreads them across clusters,
and $\eta$ in \eqref{eq:score} sets the priority power. Importance weights enter via $\Pi^{-1}$
to give $H=W\Pi^{-1}$. While online queues and global sweep tuners like GALLOP~\citep{sul2026gallop}
\con{adapt at every step}, \method solves the floored convex program \eqref{eq:law-program} for a \hlt{mesh-sampling law} once per epoch during warm-up and holds that law for the convergence analysis in \cref{sec:theory}.

\smallskip
Stratified sampling achieves least variance when each stratum is drawn in proportion to its size times
its standard deviation~\citep{neyman1934representative}. Once stratum spreads map to block weights
$w_a \ge 0$ and sample shares become marginals $\pi_a(\mu)$, Neyman's objective yields the
\pos{inverse-marginal energy $F_w(\mu)$} in \eqref{eq:energy} on both sides ($\cong$). Since each mesh
pairs one primal block with one dual block, matching Neyman's marginals on both sides to craft a joint
law $\mu$ is a bipartite transport problem.

\medskip
\paragraph{How we use it}
By \cref{prop:variance-optimal}, max-flow min-cut~\citep{ford1956maximal} checks if a feasible law exists,
and \eqref{eq:law-program} gives a \hlt{certified optimality ratio} for any fitted law.

\medskip
\subsection{Spectral coupling and cuts}

To address the problem of dynamic allocation of work, D-PDLP~\citep{li2026dpdlp} splits job across a 2D GPU
map by shuffled incidence, performs full sweeps via \texttt{AllReduce}. NVIDIA cuOpt~\citep{nvidia2026cuopt}
upgrades the trim with graph min-cuts, and ShardLP~\citep{deza2026shardlp} routes by row-support sums.

Because all three systems run \nev{full sweeps over every tile}, they do not use entry sizes to rank work.
At transport sharpness $\kappa=0$ (\cref{sec:graph}), the unweighted graph $\mathcal A_0$ \pos{matches D-PDLP's
nonzero balance} under our cluster budget ($\hookrightarrow$), while cut edges form the halo meshes and
two-hop access sets of \cref{sec:mesh}.

\medskip
In another approach, spectral co-clustering~\citep{dhillon2001coclustering} and spectral
clustering~\citep{vonluxburg2007clustering} use Laplacian eigenvectors to relax normalized cuts and pair linked
rows and columns. On an LP matrix, this packs dense primal--dual ties into diagonal core meshes and
keeps sparse links in off-diagonal halos.

\smallskip
\paragraph{How we use it}
Because normalized cut \nev{balances volumes only softly} and is blind to the two-hop access set of a PDHG step
($\sim$), \method runs \hlt{spectral clustering on $\mathcal A_\kappa$} under a hard nonzero cap per cluster
(\cref{sec:graph}). Thus \method prices step cost through the access inflation $\chi_\mu$ in \eqref{eq:inflation}.

\begin{table}[t]
  \centering\small\setlength{\tabcolsep}{5pt}
  \caption{Positioning of \method against sweep-based LP solvers, RL-tuned PDHG, and sampled methods,
  ordered by algorithmic lineage. PR abbreviates Peaceman--Rachford.}
  \label{tab:position}
  \begin{tabular}{@{}lllll@{}}
    \toprule
    Method & Updated per step & Sampling / control & Layout & Priced in \\
    \midrule
    \multicolumn{5}{@{}l}{\textit{Single-device solvers}} \\
    PDLP            & all blocks    & none / restarted PDHG     & one device & full sweeps \\
    cuPDLPx, H-PDLP & all blocks    & none / reflected Halpern  & one device & full sweeps \\
    HPR-LP          & all blocks    & none / Halpern PR         & one device & full sweeps \\
    GALLOP          & all blocks    & none / RL-tuned PDHG      & one device & full sweeps \\
    \arrayrulecolor{vsLine}\midrule[\cmidrulewidth]\arrayrulecolor{black}
    \multicolumn{5}{@{}l}{\textit{Distributed solvers}} \\
    D-PDLP, ShardLP & all blocks    & none / simultaneous sweep & 2D device grid    & full sweeps \\
    cuOpt           & all blocks    & none / simultaneous sweep & graph partition   & full sweeps \\
    \arrayrulecolor{vsLine}\midrule[\cmidrulewidth]\arrayrulecolor{black}
    \multicolumn{5}{@{}l}{\textit{Stochastic block methods}} \\
    Combettes--Pesquet  & activated blocks      & fixed law / masked map            & ---   & no rate \\
    SPDHG               & full $x$, dual blocks & fixed law / $1/p$ extrapolation   & ---   & iterations \\
    DSPDHG              & primal, dual blocks   & fixed law / $1/p$ extrapolation   & ---   & iterations \\
    RB-PDA              & one block per side    & uniform / gradient momentum       & ---   & oracle calls \\
    \arrayrulecolor{vsLine}\midrule[\cmidrulewidth]\arrayrulecolor{black}
    \rowcolor{vsBlue!10}\textbf{\hlt{\method}}  & masked PDHG   & fitted law / masked PDHG  & active 2D core/halo   & \# of nonzeros \\
    \bottomrule
  \end{tabular}
\end{table}

\section{The \texorpdfstring{\method}{SPD-PDHG} method}
\label{sec:method}

As our glimpses reveal, the next proposal will attach to these three under-explained knots of the cuOpt programme.
Of comfort, the joint must still preserve the established meta-structure, obey inheritance of established work
across four prior branch (\Cref{fig:hub-spore}).

Of our side, \method is positioned to rest on the seven principles, declared in \cref{tab:spine}. Five of them
force their component concrete, while spectral clustering and priority weights permit alternative realizations.
Since the first three hold for every law, they \pos{anchor all convergence guarantees}. The remaining four
\con{govern the efficiency constants}. Below, \cref{sec:graph} constructs the coupling graph and meshes,
\cref{sec:mesh} derives exact masked steps, and \cref{sec:law} formulates the priority law.

\smallskip
\begin{table}[h]
  \centering\small
  \caption{Deductive chain of \method. Correctness principles hold within every
  law with positive marginals, and efficiency principles expect the constants.}
  \label{tab:spine}
  \begin{tabular}{@{}llll@{}}
    \toprule
    Layer & Principle & Component & Where \\
    \midrule
    \pos{Correctness} & Destination invariance & masked map $\mathcal T_e$
      & \cref{eq:masked-map}, \cref{prop:mesh-realization} \\
    & Exactness at local cost & meshes and access sets $(J_e^+,I_e^+)$
      & \cref{sec:graph,sec:mesh} \\
    & Expected sweep & Lyapunov metric $H$
      & \cref{lem:increment,lem:descent} \\
    \addlinespace
    \hlt{Efficiency} & One price & inverse-marginal energy $F_w$
      & \cref{eq:law-program,eq:energy-start} \\
    & Observable proxy & weights, Green operator $\mathcal G_\phi$
      & \cref{eq:green,eq:score} \\
    & Proportional allocation & floored law program
      & \cref{rem:floor-price,prop:variance-optimal} \\
    & Accounting & access inflation $\chi_\mu$, break-even
      & \cref{eq:inflation,eq:break-even} \\
    \bottomrule
  \end{tabular}
\end{table}

\medskip
\subsection{Coupling graph and spectral-clustered meshes}
\label{sec:graph}

A LP program's constraint matrix embed raw constraint coefficients on its entries. They often reflect a
business unit of care, on a problem of context. We measure coupling through a post-scaled matrix $\widehat A$,
frozen at its setup scaling. Given a sharpener $\kappa\ge0$, the \hlt{bipartite coupling adjacency}
$\mathcal A_\kappa \in \Rp^{(n+m)\times(n+m)}$ (ordered primal then dual) raises every entry magnitude
to that power:
\begin{equation}
  \mathcal A_\kappa:=
  \begin{bmatrix}0&\bigl(|\widehat A|^{\kappa}\bigr)^\top\\
                 |\widehat A|^{\kappa}&0\end{bmatrix},
  \label{eq:coupling-graph}
\end{equation}
where $|\widehat A|^{\kappa}$ acts entrywise under the convention $0^0:=0$. At $\kappa=0$, $\mathcal A_0$
is the unweighted bipartite graph partitioned by cuOpt's cuts, and its degree counts \pos{reproduce the
nonzero load balance} of D-PDLP. As $\kappa$ increases, dominant multiplicative incidents govern the
topology while weakly connected constraints carry less weight.

\medskip
\paragraph{Meshes}
Let $N:=\nnz(A)$ be the total number of nonzeros. Because normalized-cut relaxation \nev{balances cluster volumes
only softly}, we enforce a capacity budget of roughly $N/B$ nonzeros per cluster on top of it. Under that budget,
bipartite spectral clustering on the normalized mixture $(1-\varsigma)\mathcal A_0 + \varsigma\mathcal A_\kappa$,
with a weight $\varsigma\in[0,1]$, yields $B$ clusters \citep{dhillon2001coclustering,vonluxburg2007clustering}.
Each cluster $b$ pairs a nonempty primal index set $J_b\neq\emptyset$ with a nonempty dual index set
$I_b\neq\emptyset$ (guarantee by bipartite-ness)

\medskip
\paragraph{Cores and Halos}
Getting a closer look, each cluster-mapped grid has high-abundance density, roughly-equal with one of others.
Their inter-connections, complementarily, stay detached. Their realizations would be ultra-sparse,
or even weightless. We coins the dense rectangular $e=(b,b)$ ``\pos{cores}'', and its communication band
-- sparse rectangular $e=(g,h)$ ($g\neq h$) ``\con{halos}''. The core--halo distinction echoes the interior--interface split of domain
decomposition and parallel sparse-matrix partitioning \citep{hendrickson2000partitioning,saad2003iterative}.
Formally.
\begin{equation}
  \mathcal E_{\mathrm{core}}:=\{(b,b):b\in\{1,\dots,B\}\},
  \qquad
  \mathcal E_{\mathrm{halo}}:=\{(g,h):g\neq h,\ A_{I_h,J_g}\neq0\}.
  \label{eq:core-halo}
\end{equation}
Weightless pair ($h\neq g$ with $A_{I_h,J_g}=0$) carries zero coupling and stays outside $\mathcal E$, so
$B\le\#\mathcal E\le B^2$. Because $\mathcal E_{\mathrm{core}}$ retains every diagonal block $(b,b)$ and
$\mathcal E_{\mathrm{halo}}$ collects every nonzero cut submatrix $A_{I_h,J_g}$, each nonzero entry of $A$
falls into a unique active mesh, and \pos{every primal and dual coordinate belongs to at least one mesh} in
$\mathcal E$. Thus $\mathcal E_{\mathrm{core}}$ anchors full coordinate coverage at uniform core mass $1/B$ per diagonal mesh
(\cref{sec:law}), while $\mathcal E_{\mathrm{halo}}$ carries inter-cluster coupling across
partition cuts.

\begin{center}\small
\begin{tabular}{@{}lll@{}}
\toprule
Mesh $e=(g,h)$ & Condition & Coupling \\
\midrule
\emph{core} & $g=h$ & dense, within one cluster \\
\emph{\emp{halo}} & $g\neq h$, $A_{I_h,J_g}\neq0$ & across two clusters \\
\emph{\muted{inactive}} & $g\neq h$, $A_{I_h,J_g}=0$ & none \\
\bottomrule
\end{tabular}
\end{center}
The $B$ cores and every halo make up the \hlt{active mesh set} $\mathcal E$.

\medskip
\paragraph{Coarse operator}
After the pixelation, we then define coupling of mesh-to-mesh scale. We term it the \hlt{\textbf{meso-graph}},
with the edge weight as sum of the entrywise edge coupling across the pair,
$(A_{\mathrm{crs}})_{hg}:=\sum_{h'\in I_h,\,g'\in J_g}|\widehat A_{h'g'}|^\kappa$.
Mini-batched projection of these meshes defines the $2B\times 2B$ coarse bipartite adjacency:
\[
 \mathcal A_{\mathrm{crs}}:=
 \begin{bmatrix}0&A_{\mathrm{crs}}^\top\\[2pt]
 A_{\mathrm{crs}}&0\end{bmatrix}
\]
on $2B$ supernodes indexed by $a\in\{(\mathrm p,g)\}_{g=1}^B\cup\{(\mathrm d,h)\}_{h=1}^B$.
Because each block is nonempty and $A$ has no zero row or column, every supernode degree
$(d_{\mathrm{crs}})_a$ of $d_{\mathrm{crs}}:=\mathcal A_{\mathrm{crs}}\mathbf 1$ is positive.
Again, entry unit is a raised concern. For such, we pose Markov normalization on the interaction.
This results in a row-stochastic random walk:
\[
\mathcal P_{\mathrm{crs}}:=\diag(d_{\mathrm{crs}})^{-1}\mathcal A_{\mathrm{crs}}
\]
It moves residual, one hop per application, bouncing between supply and demand space.
Since the spectral radius of $\mathcal P_{\mathrm{crs}}$ is one, summing all hop counts
with geometric weights converges for every $0\le\phi<1$ bring us the \pos{coarse Green operator}
\begin{equation}
  \mathcal G_\phi:=(1-\phi)\bigl(I-\phi \mathcal P_{\mathrm{crs}}\bigr)^{-1}
  =\sum_{j\ge0}(1-\phi)\phi^j \mathcal P_{\mathrm{crs}}^{j},\qquad 0\le\phi<1.
  \label{eq:green}
\end{equation}
This, of course, resemble \textbf{Reinforcement Learning} literature, specifically about its \emp{geometric
discount of reward} \citep{sutton2018reinforcement}. The operator is of this line, as $\phi$ is both a necessity
for non-singularity and a prior/bound of iterate trajectory (related to \cref{ass:bounded}). Because $\mathcal P_{\mathrm{crs}}$
is row-stochastic, $\mathcal G_\phi$ is entrywise nonnegative with unit row sums, thus also Markovian.

\subsection{Mesh adjacency and masked PDHG step}
\label{sec:mesh}

Given an active mesh $e=(g,h)\in\mathcal E$, write $\mathbf 1_{J_g}\in\{0,1\}^n$ and $\mathbf 1_{I_h}\in\{0,1\}^m$
for the block indicator vectors, and define the diagonal mesh projector
\[
  U_e := \diag(\mathbf 1_{J_g},\,\mathbf 1_{I_h})
  = \begin{bmatrix} \diag(\mathbf 1_{J_g}) & 0 \\ 0 & \diag(\mathbf 1_{I_h}) \end{bmatrix}
  = V_{\mathrm p,g} + V_{\mathrm d,h},
\]
where $V_{\mathrm p,g}:=\diag(\mathbf 1_{J_g},0)$ and $V_{\mathrm d,h}:=\diag(0,\mathbf 1_{I_h})$ project
onto single primal and dual blocks. Since $U_e$ selects $(J_g,I_h)$ while its complement $I-U_e$ keeps
every other coordinate unchanged, keeping outside entries at $z$ and committing the full shifted map
$\mathcal T z$ on $(J_g,I_h)$ produces $(I-U_e)z + U_e\mathcal T z = z + U_e(\mathcal T z - z)$,
yielding the \hlt{masked map}
\begin{equation}
  \mathcal T_e := I + U_e(\mathcal T - I).
  \label{eq:masked-map}
\end{equation}
In particular, $\mathcal T_e z - z = U_e(\mathcal T z - z)$, so any fixed point of $\mathcal T$ remains invariant
under every mesh update.

\begin{remark}[Krasnosel'skii--Mann relaxation]
  \label{rem:km}
  Introducing a Krasnosel'skii--Mann factor $\lambda_{\mathrm{km}}\in(0,2-\vartheta)$ generalizes \eqref{eq:masked-map} to $\mathcal T_e^{(\lambda_{\mathrm{km}})}:=I+\lambda_{\mathrm{km}}U_e(\mathcal T-I)$, linking \method to over-relaxed and reflected PDHG \citep{luRestartedHalpernPDHG2024,chenHPRLPImplementationHPR2026}.
  This relaxation preserves fixed points and \cref{lem:commute}, replacing $\|r^t\|_M^2$ in \cref{lem:descent} by $\lambda_{\mathrm{km}}\bigl(\|r^t\|_M^2+(1-\lambda_{\mathrm{km}})\|r^t\|_W^2\bigr)\ge\lambda_{\mathrm{km}}(2-\vartheta-\lambda_{\mathrm{km}})\|r^t\|_W^2$; we fix $\lambda_{\mathrm{km}}=1$ below to keep primal iterates in $X$.
\end{remark}

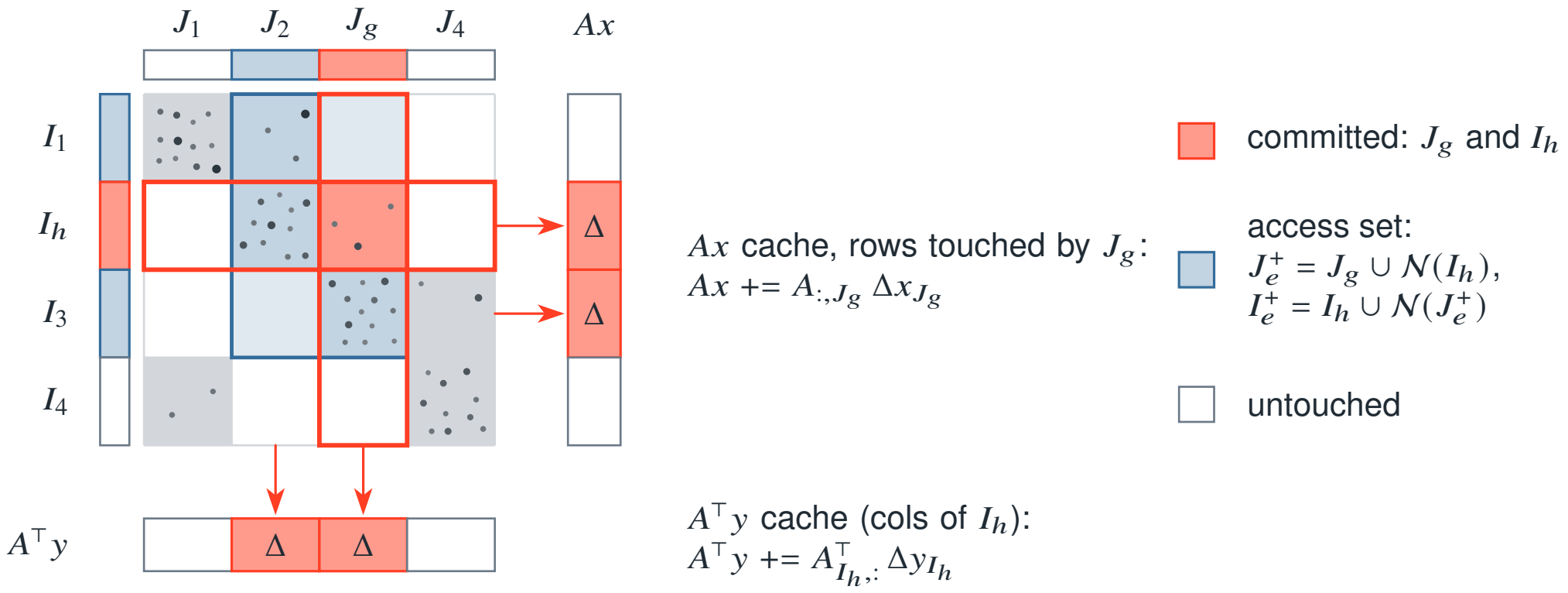
\begin{figure}[t]
  \centering\vsfigure
  \begin{tikzpicture}[vs/base,
    commit/.style={draw=vsOrange,fill=vsOrangeStrong,line width=0.6pt},
    access/.style={draw=vsBlue,fill=vsBlueMid,line width=0.6pt},
    idle/.style={draw=vsGray,fill=white,line width=0.5pt},
    note/.style={vs/small,anchor=west,align=left,text width=4.1cm}]
\def\s{0.75}

\foreach \r/\c in {1/1,1/2,2/2,2/3,3/3,3/4,4/1,4/4}{
    \fill[vsGrayMid] ({(\c-1)*\s},{-(\r-1)*\s}) rectangle ++(\s,-\s);}
\fill[vsBlueSoft] (\s,0) rectangle (3*\s,-3*\s);
\foreach \r/\c in {1/2,2/2,3/3}{
    \fill[vsBlueMid] ({(\c-1)*\s},{-(\r-1)*\s}) rectangle ++(\s,-\s);}
\fill[vsOrangeStrong] (2*\s,-\s) rectangle (3*\s,-2*\s);
\foreach \r/\c/\pts in {
    1/1/{0.14/0.15/0.026/70, 0.55/0.17/0.023/65, 0.28/0.18/0.030/80, 0.42/0.24/0.022/60,
         0.14/0.39/0.025/65, 0.29/0.40/0.036/90, 0.58/0.44/0.023/60, 0.42/0.45/0.025/65,
         0.27/0.55/0.023/60, 0.13/0.57/0.024/65, 0.45/0.62/0.029/75, 0.62/0.64/0.037/95},
    2/2/{0.41/0.11/0.022/60, 0.25/0.17/0.028/75, 0.64/0.18/0.032/80, 0.51/0.24/0.023/60,
         0.19/0.35/0.024/65, 0.34/0.37/0.034/85, 0.50/0.40/0.023/60, 0.27/0.52/0.024/65,
         0.10/0.54/0.032/80, 0.63/0.63/0.028/75, 0.48/0.64/0.025/65},
    3/3/{0.56/0.10/0.032/80, 0.37/0.11/0.022/60, 0.11/0.12/0.031/80, 0.24/0.25/0.027/70,
         0.47/0.26/0.028/70, 0.63/0.35/0.024/65, 0.36/0.36/0.023/60, 0.25/0.47/0.031/80,
         0.45/0.48/0.022/60, 0.64/0.61/0.022/60, 0.22/0.62/0.023/65, 0.39/0.62/0.023/60},
    4/4/{0.51/0.12/0.030/80, 0.18/0.13/0.022/60, 0.31/0.22/0.029/75, 0.59/0.36/0.024/65,
         0.14/0.39/0.029/75, 0.33/0.48/0.023/65, 0.54/0.51/0.027/70, 0.65/0.61/0.025/65,
         0.35/0.63/0.030/75, 0.21/0.63/0.024/65},
    1/2/{0.63/0.17/0.037/95, 0.31/0.31/0.025/65, 0.55/0.55/0.026/70},
    2/3/{0.61/0.21/0.025/65, 0.13/0.36/0.025/65, 0.33/0.55/0.032/85},
    3/4/{0.12/0.12/0.022/60, 0.61/0.24/0.032/80},
    4/1/{0.59/0.29/0.024/65, 0.24/0.49/0.025/65}}{
    \foreach \x/\y/\rad/\op in \pts{
        \fill[vs/dot=\op] ({(\c-1)*\s+\x},{-(\r-1)*\s-\y}) circle (\rad);}}
\begin{scope}[shift={(0,0)}]\draw[vsLine,line width=0.5pt] (0,0) grid[step=\s] (4*\s,-4*\s);\end{scope}
\draw[vsBlue,line width=0.9pt] (\s,0) rectangle (3*\s,-3*\s);
\draw[vsOrange,line width=1.1pt] (0,-\s) rectangle (4*\s,-2*\s);
\draw[vsOrange,line width=1.1pt] (2*\s,0) rectangle (3*\s,-4*\s);

\foreach \j/\st/\lab in {1/idle/J_1,2/access/J_2,3/commit/J_g,4/idle/J_4}{
    \node[\st,minimum width=\s cm,minimum height=0.25cm,inner sep=0pt]
        at ({(\j-0.5)*\s},0.25) {};
    \node[vs/small] at ({(\j-0.5)*\s},0.6) {$\lab$};
}
\foreach \i/\st/\lab in {1/access/I_1,2/commit/I_h,3/access/I_3,4/idle/I_4}{
    \node[\st,minimum height=\s cm,minimum width=0.25cm,inner sep=0pt]
        at (-0.25,{-(\i-0.5)*\s}) {};
    \node[vs/small,anchor=east] at (-0.5,{-(\i-0.5)*\s}) {$\lab$};
}

\foreach \i/\st in {1/idle,2/commit,3/commit,4/idle}{
    \node[\st,minimum height=\s cm,minimum width=0.45cm,inner sep=0pt]
        (ax\i) at (4*\s+0.85,{-(\i-0.5)*\s}) {};
    \node[\st,minimum width=\s cm,minimum height=0.45cm,inner sep=0pt]
        (aty\i) at ({(\i-0.5)*\s},-4*\s-0.85) {};
}
\foreach \i in {2,3}{
    \node[vs/small] at (ax\i) {$\Delta$};
    \node[vs/small] at (aty\i) {$\Delta$};
    \draw[vs/flow,draw=vsOrange] (4*\s,{-(\i-0.5)*\s}) -- (ax\i.west);
    \draw[vs/flow,draw=vsOrange] ({(\i-0.5)*\s},-4*\s) -- (aty\i.north);
}
\node[vs/small] at (4*\s+0.85,0.6) {$Ax$};
\node[vs/small,anchor=east] at (-0.5,-4*\s-0.85) {$A^{\top}y$};
\node[note] at (4*\s+1.5,-1.75*\s-0.2)
    {$Ax$ cache, rows touched by $J_g$:\\ $Ax \mathrel{+}= A_{:,J_g}\,\Delta x_{J_g}$};
\node[note] at (4*\s+1.5,-4*\s-0.85)
    {$A^{\top}y$ cache (cols of $I_h$):\\ $A^{\top}y \mathrel{+}= A_{I_h,:}^{\top}\,\Delta y_{I_h}$};

\foreach \st/\yy/\txt in {commit/-0.4/{committed: $J_g$ and $I_h$},
        access/-1.5/{access set:\\ $J_e^{+}=J_g\cup\mathcal N(I_h)$,\\ $I_e^{+}=I_h\cup\mathcal N(J_e^{+})$},
        idle/-2.65/{untouched}}{
    \node[\st,minimum size=0.3cm,inner sep=0pt] at (9.0,\yy) {};
    \node[vs/small,anchor=west,align=left] at (9.3,\yy) {\txt};
}
\end{tikzpicture}%
  \smallskip
  \caption{Algebraic encapsulation of one mesh step on pair $e=(g,h)$. Primal PDHG evaluates proximal shadows on the
  access set $(J_e^+, I_e^+)$, so the step commits strictly onto target mesh $e=(g,h)$, and block deltas
  maintain exact global product caches $Ax$ and $A^\top y$ across devices.}
  \label{fig:mesh-step}
\end{figure}

\medskip
Throughout, whenever a statement is symmetric across primal and dual blocks, subscript $a$ indexes the focal
block or side and subscript $s$ indexes the opposite side in context of $a$.
For any index set $S$ on a focal side $a$, write $\mathcal N(S)$ for its adjacent indices on the opposite side $s$ linked
by nonzeros of $A$. We can see the operation of $\mathcal Tz$ on $I_h$ as the primal projection on the shadow dual 
$\mathcal N(I_h)$, thus one graph hop. So, as ADMM is constituted of two accesses (one further from the dual back),
the PDHG operator is captured by the \pos{two-hop access set}
\begin{equation}
  J_e^+:=J_g\cup\mathcal N(I_h),\qquad I_e^+:=I_h\cup\mathcal N(J_e^+),
  \label{eq:closure}
\end{equation}
which touches $N_e:=\nnz(A_{:,J_e^+})$ nonzeros.

\medskip
\paragraph{Masked backup access and its Exactness}
On the access set $(J_e^+,I_e^+)$, the primal projection access only the cached product $(Ax)_{I_e^+}$, using such to
compute $(A^\top\bar y)_{J_e^+}$ directly, so they \pos{return the exact primal-shadowed values} (\cref{fig:mesh-step}).
Because the shifted dual $\widetilde y$ can exit the cone $Y$, each commit also records the dual-side projected
shadow $\bar y_{I_h}\in Y_{I_h}$.

Thus, the solver maintains a feasible \emph{held pair} $(x,y)\in X\times Y$ alongside a separate $A^\top y$ cache
used solely for cheap progress monitoring.

\begin{proposition}[Exact mesh realization]
  \label{prop:mesh-realization}
  Suppose the caches equal $Ax$ and $A^\top y$ for the held pair $(x,y)$.
  Then a step on mesh $e\in\mathcal E$ that accesses only $(J_e^+,I_e^+)$ and $(Ax)_{I_e^+}$ returns
  $\mathcal T_ez$ exactly, and the delta updates $A_{:,J_g}\Delta x_{J_g}$ and $A_{I_h,:}^\top\Delta y_{I_h}$
  keep both caches exact.
  Every $z$ satisfies $\mathcal T_ez=z$ for all $e\in\mathcal E$ if and only if $z\in Z^\star$.
\end{proposition}

Mesh scheduling therefore redirects work \pos{without altering the exact saddle points} of the original LP,
and setting $B=1$ recovers standard full sweeps identically.

\bigskip
\paragraph{Commuting draws}
Although a mesh step touches only its access set, each entry of the cached product $(Ax)_{I_e^+}$ pulls in $x$
one hop further out. Hence the committed blocks of mesh $e$ depend on $\widetilde y$ through $I_e^+$ and on
$x$ through the \hlt{\emph{input footprint}}
\begin{equation}
  J_e^{\mathrm{in}}:=J_g\cup\mathcal N(I_e^+).
  \label{eq:footprint}
\end{equation}

\begin{lemma}[Commuting mesh steps]
  \label{lem:commute}
  Let $e_1=(g_1,h_1)$ and $e_2=(g_2,h_2)$ be active meshes satisfying
  \[
    J_{g_1}\cap J_{e_2}^{\mathrm{in}}=\emptyset,\quad
    I_{h_1}\cap I_{e_2}^+=\emptyset,\qquad
    J_{g_2}\cap J_{e_1}^{\mathrm{in}}=\emptyset,\quad
    I_{h_2}\cap I_{e_1}^+=\emptyset.
  \]
  Then $\mathcal T_{e_1}\mathcal T_{e_2}=\mathcal T_{e_2}\mathcal T_{e_1}
  =I+(U_{e_1}+U_{e_2})(\mathcal T-I)$, and their cache deltas add.
  Any consecutive run of draws whose meshes pairwise satisfy these conditions
  thus can execute concurrently, and returns the exact state of the serial run.
\end{lemma}

Thus an executor can \pos{batch commuting draws} concurrently while staying on the serial chain analyzed in
\cref{sec:theory}. A batch closes whenever the next draw conflicts with an earlier mesh (including a repeated
mesh) or hits the checkpoint step of \cref{alg:spd}. While realized device occupancy depends on how often draws
commute in practice, batching keeps step arithmetic invariant, and \cref{sec:complexity} prices that cost
directly.

\begin{table}[ht]
  \centering\small\setlength{\tabcolsep}{4pt}
  \caption{Core notation of \method, ordered causally by section and contribution.}
  \label{tab:notation}
  \begin{tabular}{@{}lll@{}}
    \toprule
    Symbol & Role & Introduced \\
    \midrule
    $\Gamma,\ \Sigma,\ \vartheta,\ \widehat A$ & step matrices, scaled $A$, slack $\vartheta<1$ & \cref{eq:pdhg-std} \\ $z=(x,\widetilde y),\ \bar z=(\bar x,\bar y)$
      & shifted iterate and proximal shadow & \cref{eq:shifted-map} \\
    $\mathcal T,\ r=\mathcal Tz-z,\ W,\ M$
      & shifted map, residual, diagonal and PDHG metrics
      & \cref{eq:shifted-map,eq:map-descent} \\
    \midrule
    $\mathcal A_\kappa,\ \varsigma,\ B,\ \mathcal E$
      & $\kappa$-graph, mixture, clusters, meshes $e=(g,h)$
      & \cref{sec:graph} \\
    $\mathcal P_{\mathrm{crs}},\ \mathcal G_\phi$
      & coarse Markov walk and Green operator & \cref{eq:green} \\
    $a,\ s$
      & focal block or side and opposite side & \cref{sec:mesh} \\
    $U_e,\ V_{\mathrm p,g},\ V_{\mathrm d,h},\ \mathcal T_e$
      & mesh and block projectors, masked PDHG step & \cref{eq:masked-map} \\ $\lambda_{\mathrm{km}}$ & Krasnosel'skii--Mann relaxation factor & \cref{rem:km} \\
    $(J_e^+,I_e^+),\ J_e^{\mathrm{in}}$
      & two-hop access set and three-hop input footprint
      & \cref{eq:closure,eq:footprint} \\
    $\rho^k,\ \beta,\ \eta,\ w^k$
      & block residuals, Green gain, exponent, weights
      & \cref{sec:law,eq:score} \\
    $\pi_a,\ F_w(\mu),\ \xi,\ \mathcal S_\xi$
      & marginals, energy, anchor share, simplex
      & \cref{eq:energy,eq:law-program} \\
    $\mu^k,\ L,\ k_{\mathrm{warm}},\ T_k$
      & scheduler law, draw budget, warm-up, checkpoint
      & \cref{alg:spd} \\ $\varepsilon_{\mathrm{law}},\ C_{\mathrm{law}}$ & law tolerance and Frank--Wolfe refit cost & \cref{alg:spd,prop:law-cost} \\
    \midrule
    $\Pi,\ H=W\Pi^{-1},\ D_{t_0}$
      & marginal matrix, Lyapunov metric, initial $H$-distance
      & \cref{eq:lyapunov,eq:energy-start} \\
    $\gamma_R,\ \gamma_H$
      & global and law-weighted LP sharpness
      & \cref{thm:linear,prop:law-sharpness} \\
    $\chi_\mu,\ \chi_{\mathrm{core}},\ \chi_{\max}$
      & access inflation, core baseline, guard ceiling
      & \cref{eq:inflation} \\
    $k_\varepsilon,\ Q,\ T_\varepsilon$
      & pass epoch, clones, $\varepsilon$-budget
      & \cref{thm:work,cor:clones} \\ $D^W_{t_0},\ T^W_\varepsilon$ & full-sweep distance and $\varepsilon$-budget & \cref{eq:break-even} \\ $\alpha,\ B_{\mathrm{eff}}$ & tracking price and effective support & \cref{eq:beff,prop:win} \\
    \bottomrule
  \end{tabular}
\end{table}

\subsection{Residual-priority law}
\label{sec:law}

\paragraph{Scores}
Between PDHG steps, the algorithm internally compute the fixed-point residual $r^t:=\mathcal Tz^t-z^t$.
As $\mathcal T$ is nonexpansive, the residual converges as long as the iterate converges.

This derivation imply that the residual can reflect notion of gap-closing urgency. For an analogy, we take the
Dynamic programming's prowess of Dijkstra's. This algorithm employ the best-found distance minima, and now we can see,
is another form of urgency. As residual has both primal and dual tangency as confounder, we perform the projection
$\rho^k_a:=\|V_ar^t\|_W$, back to coordinate block $a$.

\medskip
Ideally the law would follow block errors, which stay \con{unobservable}. PDHG residuals are in term observable
and can bound LP error in \cref{sec:theory}. On a region where $\mathcal T$ acts affinely with linear part
$\mathcal T'$ and which contains a solution, the error solves $(I-\mathcal T')(z-z^\star)=-r$.
Thus the error is the Green response of the residual, and each block collects residual from every block that reaches it.

\bigskip
\paragraph{Graph-Topology-Augmented residual}
Much as a discounted resolvent turns a Bellman residual into a value error~\citep{dayan1993successor}, the coarse
Green operator $\mathcal G_\phi$ acts as a heuristic stand-in for this response on $2B$ supernodes.
Hence we craft the \hlt{priority weights} add its echo to the local residual,
\begin{equation}
  w^k:=\bigl(\rho^k+\beta\,\mathcal G_\phi\rho^k\bigr)^{\eta},
  \qquad\beta\ge0,\ \eta\ge0,
  \label{eq:score}
\end{equation}
with gain $\beta$ and concentration exponent $\eta$ applied entrywise.
Here $0^0:=1$ gives $w^k=\mathbf 1$ at $\eta=0$, whereas the coupling graph
\eqref{eq:coupling-graph} keeps the sparsity convention $0^0:=0$.
Since the guarantees of \cref{sec:theory} hold for any weights, the accuracy of
this estimate moves only their constants.

\bigskip
\paragraph{Distributional Replay Law}
Deterministic prioritized sweeping \citep{moore1993prioritized} picks one best arm from a greedy queue.
Because asynchronous convergence requires infinite visits per coordinate
\citep{bertsekas1989parallel,tsitsiklis1994asynchronous}, prioritized experience replay (PER)
\citep{schaul2016prioritized,anonymous2026scaling} lifts urgency into a positive Gibbs law $\mu$ over
$\mathcal E$.
This stochastic lift opens up commuting batches (\cref{lem:commute}) and parallel clone scaling
(\cref{cor:clones}).

\smallskip
With diffused block score $\tilde\rho^k:=\rho^k+\beta\,\mathcal G_\phi\rho^k$ as logit, we use PER to form
a \pos{log-residual Gibbs law},
\[
    \pi_a   = \frac{\exp\bigl(\eta\ln\tilde\rho^k_a\bigr)}{\sum_{a'}\exp\bigl(\eta\ln\tilde\rho^k_{a'}\bigr)}
            = \frac{(\tilde\rho^k_a)^\eta}{\sum_{a'}(\tilde\rho^k_{a'})^\eta}
            = \frac{w^k_a}{\sum_{a'} w^k_{a'}}.
\]
We call this base form our \hlt{Reactive sampling law}.
We adopt \eqref{eq:score} because it stays invariant to global residual scale across epochs.
It also spans uniform sweeps ($\eta=0$), linear score tracking ($\eta=1$), and best-arm sweeping
($\eta\to\infty$).

\medskip
We must still couple both sides into one joint measure.
Each univariate Gibbs rule sets one side alone, yet focal side $a$ and opposite side $s$ share every mesh.
We therefore lift $w^k$ into joint law $\mu$ over active meshes $\mathcal E$, giving block $a$ marginal
$\pi_a(\mu):=\sum_{e\ni a}\mu_e$.

\bigskip
\paragraph{Relaxed-MCMF joint allocation}
NVIDIA cuOpt \citep{nvidia2026cuopt} slices static cross-tile communication through balanced $k$-way min-cut \citep{karypis1998metis},
whose $s$--$t$ case is a Lagrangian program of optimal flow.
In our dynamic setting, we couple probability marginals $\pi_{\mathrm p}(\mu)$ and $\pi_{\mathrm d}(\mu)$
through one mesh law $\mu$.

Once relaxed with a second-order cutoff, that Lagrangian forms our \pos{inverse-marginal energy} objective.
It minimizes a $\chi^2$-divergence surrogate, interpreted as the Neyman sampling variance \eqref{eq:energy}
\citep{neyman1934representative} between weights and induced marginals. We can view this program as relaxed
macro-scale MCMF, or as discrete Benamou--Brenier coupling \citep{benamou2000computational}. With a soft
positive floor $\xi > 0$ (analogous to RL's $\varepsilon$-greedy exploration), we pose the \hlt{Law program}
\begin{equation}
  F_w(\mu) := \sum_a \frac{w_a^2}{\pi_a(\mu)},
  \label{eq:energy}
\end{equation}
and fit each law iterate $\mu^k$ over the admissible set $\mathcal S_\xi$:
\begin{equation}
  \begin{aligned}
    \min_{\mu \in \mathbb R_+^{\mathcal E}} \quad & F_{w^k}(\mu) \\
    \mathrm{s.t.} \quad & \sum_{e \in \mathcal E} \mu_e = 1; \qquad \mu_e \ge \frac{\xi}{B}\,\mathbb 1_{e \in \mathcal E_{\mathrm{core}}}, \qquad \forall\, e \in \mathcal E,
  \end{aligned}
  \label{eq:law-program}
\end{equation}
where $\pi_a(\mu) := \sum_{e \ni a}\mu_e$.

Because each mesh updates one primal block and one dual block, marginals on each side sum to one.
Cauchy--Schwarz bounds $F_w(\mu)$ from below,
\[
  F_w(\mu)\ge\|w_{\mathrm p}\|_1^2+\|w_{\mathrm d}\|_1^2.
\]
With the attainment at $\pi_a\propto w_a$ on each side. \pos{Neyman's allocation}
\citep{neyman1934representative} holds if and only if max-flow min-cut in \cref{sec:gap} holds.

\medskip
\begin{remark}[Price of the floor]
  \label{rem:floor-price}
  At a minimizer of \eqref{eq:law-program} with optimal energy $F_w^\star$,
  let $\lambda$ and $\theta_e\ge0$ be multipliers in Lagrangian
  $F_w(\mu)+\lambda\bigl(\sum_{e\in\mathcal E}\mu_e-1\bigr)
   -\sum_{e\in\mathcal E}\theta_e\bigl(\mu_e-\frac{\xi}{B}\mathbf 1_{e\in\mathcal E_{\mathrm{core}}}\bigr)$.
  Then 
  \[
  \lambda=F_w^\star+\frac{\xi}{B}\sum_{e\in\mathcal E_{\mathrm{core}}}\theta_e, \qquad \text{and}
  \qquad \frac{1}{B}\sum_{e\in\mathcal E_{\mathrm{core}}}\theta_e \text{ is a subgradient of } \xi\mapsto F_w^\star
  \]
\end{remark}
\vspace{-0.2cm}
Thus, simplex multiplier $\lambda$ splits into optimal energy and an \con{exploration premium} paid for the
anchor. Whenever every floor stays slack, $\theta_e=0$ for all $e$, and $\lambda$ equals optimal energy itself.

\begin{table}[t]
  \centering\small\renewcommand{\arraystretch}{1.26}
  \caption{Boundary cases of \method and the schemes they recover.}
  \label{tab:limits}
  \begin{tabular}{@{}llll@{}}
    \toprule
    Limit & Effect & Recovers \\
    \midrule
    $B=1$ & \makecell[l]{$\mathcal T_e=\mathcal T$, $\Pi=I$, $H=W$,\\
      zero sampling variance, $\chi_\mu=1$} & deterministic PDHG, D-PDLP sweeps \\
    $\kappa=0$ or $\varsigma=0$ & $\mathcal A_0$ counts nonzeros & D-PDLP balance, cuOpt cut \\
    $\beta=0$, $\eta=1$ & weights equal block residuals & residual-proportional sampling \\
    $\phi=0$ & $\mathcal G_\phi=I$, echo equals local residual & residual priority \\
    $\phi\to1^{-}$ & $\mathcal G_\phi\to$ component stationary law & component-constant echo \\
    $\eta=0$ & equal weights, uniform if feasible & stochastic block PDHG \\
    $\xi\to0$ & floor premium vanishes & Neyman allocation if feasible \\
    $\xi\to1$ & $\mu_e=\frac{1}{B}\mathbf 1_{e\in\mathcal E_{\mathrm{core}}}$ & uniform core sampling \\
    dense coupling & $\chi_\mu\to B$ & guard hands over to full sweeps \\
    \bottomrule
  \end{tabular}
\end{table}

\bigskip
\paragraph{Epochs and scheduler versions}
We will introduce some primitive logical design on the algorithm, highlighted. This would help a lot
for Section \ref{sec:impl}, posing concrete architectural building of the solver.

\smallskip
\begin{itemize}
    \item First, our \hlt{Scheduler Module} at version $k$ holds the of-care \hlt{scheduler law} $\mu^k\in\mathcal S_\xi$,
    so every block obeys $\pi_a(\mu^k)\ge\xi/B$ (\cref{sec:impl-sched}). Like minibatch sampling with replacement, it draws
    $L$ meshes satisfying \ref{lem:commute} before $t_k^{\mathrm{sched}}$. Those $L$ draws form an \hlt{Epoch Data},
    and each mesh is one \pos{datum}.
    
    \item Next, our \hlt{Data Module} at version $k$ consumes each \pos{datum} over $\ell=0,\dots,L-1$ (\cref{sec:impl-data}).
    This host the Inference -- retrieving caches cached $Ax$ and infer shadow $A^\top\bar y$ (1), and Learning -- commit the PDHG
    joint-map operator \eqref{eq:masked-map} with cache deltas. Continuous updates carry state to $t_k^{\mathrm{pdhg}}$.

    \item The derivatives go through the residual recomputation. This snapshot sweep evaluates full shadow $\bar z$
    by its KKT residual $r^{\mathrm{KKT}}(\bar z)$ (\cref{cor:shadow-kkt}). Because that sweep forms $A\bar x$ and
    $A^\top\bar y$, devices gather block residuals $\rho$ at a surplus $O(m+n)$ cost and join them on GPU. From
    those residuals, an asynchronous refit builds candidate law $\hat\mu$ at cost $C_{\mathrm{law}}$ (\cref{sec:work}).
    The program comfortably stays on GPU unless control flow branches. Whenever certificate \eqref{eq:certificate}
    stays within $1+\varepsilon_{\mathrm{law}}$ on new weights, the refit reuses $\mu^k$. Both modules and this refit
    constitute the next \hlt{Iterate Module} $(z^{(k+1)L},\mu^{k+1})$ in
    \cref{alg:spd}, starting the new epoch $k+1$.
\end{itemize}

\smallskip
Within \hlt{warm-up horizon} $k_{\mathrm{warm}}$, version $k+1$ adopts fresh fit $\mu^{k+1}:=\hat\mu$ once
$t_k^{\mathrm{sched}}\le t_k^{\mathrm{pdhg}}$. Late fits wait for the next boundary, so devices never stall
Adaptive restarts pause after epoch $k_{\mathrm{warm}}$ and from that our theory freezes $\mu:=\mu^{k_{\mathrm{warm}}}$.
In practice, it can adopt fresh fits across all epochs, and D-PDLP or cuOpt handles stop tests, overwrites, restarts,
and fallbacks (\cref{sec:impl-ctrl}).

\medskip
\paragraph{Boundary cases}
Under extreme parameter settings, \method \pos{recovers known PDHG schemes} (\cref{tab:limits}). At $B=1$,
sampling variance vanishes and our loop becomes deterministic D-PDLP sweeps. Every other knob governs
efficiency alone. For instance, $\kappa=0$ or $\varsigma=0$ restores unweighted nonzero balance, and
$\eta=0$ or $\xi\to1$ returns uniform block steps. As a final factor, When dense coupling drives $\chi_\mu$
toward $B$, the inflation guard switches back to full sweeps.

\section{Theoretical guarantees}
\label{sec:theory}

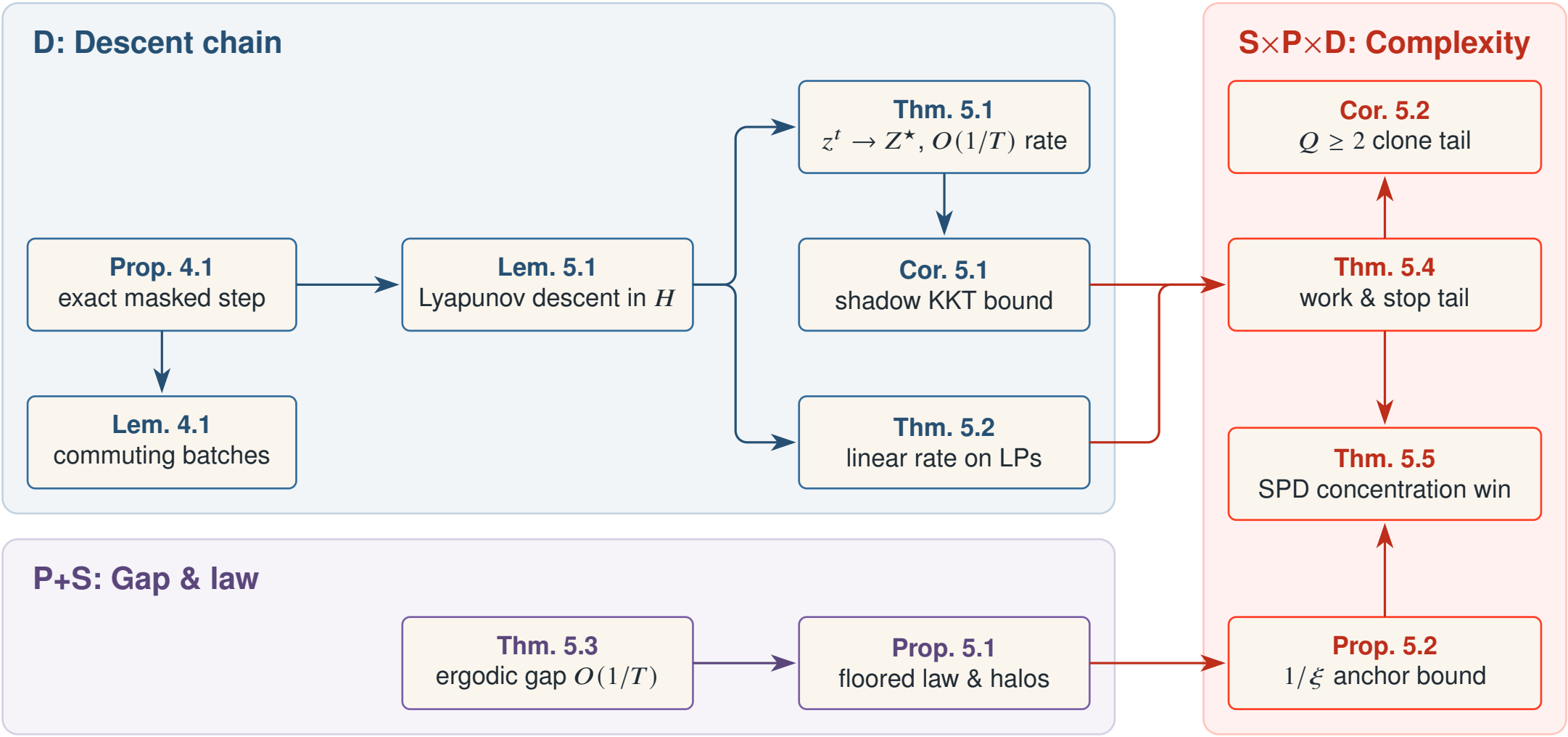
\begin{figure}[t]
  \centering\vsfigure
  \begin{tikzpicture}[vs/base,
    res/.style={vs/box=#1,minimum height=0.84cm,inner xsep=2.8pt,
        font=\sffamily\fontsize{6.5}{7.8}\selectfont},
    ca/.style={minimum width=2.45cm},
    cb/.style={minimum width=2.65cm},
    cc/.style={minimum width=2.65cm},
    cd/.style={minimum width=2.85cm},
    dep/.style={vs/flow,draw=#1Text,rounded corners=3pt},
    gtitle/.style={font=\sffamily\bfseries\fontsize{8}{9.6}\selectfont,anchor=north west}]
\def\g{0.95}    
\def\v{0.58}    
\def\gb{1.25}   
\def\gy{-3.45}  

\node[res=vsBlue,ca] (p1) at (0,0) {\vshead{Prop.~\ref{prop:mesh-realization}}\\ exact masked step};
\node[res=vsBlue,ca,below=\v of p1] (lc) {\vshead{Lem.~\ref{lem:commute}}\\ commuting batches};
\node[res=vsBlue,cb,right=\g of p1] (l2) {\vshead{Lem.~\ref{lem:descent}}\\ Lyapunov descent in $H$};
\node[res=vsBlue,cc,right=\g of l2] (ck) {\vshead{Cor.~\ref{cor:shadow-kkt}}\\ shadow KKT bound};
\node[res=vsBlue,cc,above=\v of ck] (tc) {\vshead{Thm.~\ref{thm:convergence}}\\ $z^t \to Z^\star$, $O(1/T)$ rate};
\node[res=vsBlue,cc,below=\v of ck] (tl) {\vshead{Thm.~\ref{thm:linear}}\\ linear rate on LPs};
\draw[dep=vsBlue] (p1) -- (lc);
\draw[dep=vsBlue] (p1) -- (l2);
\draw[dep=vsBlue] (tc) -- (ck);
\draw[dep=vsBlue] (l2.east) -- ++(0.38,0) |- (tc.west);
\draw[dep=vsBlue] (l2.east) -- ++(0.38,0) |- (tl.west);

\node[res=vsViolet,cb] (e2) at ($(l2)+(0,\gy)$) {\vshead{Thm.~\ref{thm:expected-gap}}\\ ergodic gap $O(1/T)$};
\node[res=vsViolet,cc] (e4) at ($(ck)+(0,\gy)$) {\vshead{Prop.~\ref{prop:variance-optimal}}\\ floored law \& halos};
\draw[dep=vsViolet] (e2) -- (e4);

\node[res=vsOrange,cd,right=\gb of ck] (w1) {\vshead{Thm.~\ref{thm:work}}\\ work \& stop tail};
\node[res=vsOrange,cd,above=\v of w1] (cl) {\vshead{Cor.~\ref{cor:clones}}\\ $Q\ge 2$ clone tail};
\node[res=vsOrange,cd] (w2) at ($(w1)+(0,0.5*\gy)$) {\vshead{Thm.~\ref{prop:win}}\\ SPD concentration win};
\node[res=vsOrange,cd] (bp) at ($(w1)+(0,\gy)$) {\vshead{Prop.~\ref{prop:bounded-price}}\\ $1/\xi$ anchor bound};
\draw[dep=vsOrange] (w1) -- (cl);
\draw[dep=vsOrange] (w1) -- (w2);
\draw[dep=vsOrange] (bp) -- (w2);

\coordinate (ch) at ($(ck.east)!0.5!(w1.west)$);
\draw[dep=vsOrange] (ck) -- (w1);
\draw[dep=vsOrange] (tl.east) -| (ch) -- (w1.west);
\draw[dep=vsOrange] (e4) -- (bp);

\coordinate (gtop-d) at ($(tc.north)+(0,0.48)$);
\coordinate (gtop-w) at ($(cl.north)+(0,0.48)$);
\coordinate (gleft-e) at (p1.west|-e2.north);
\coordinate (gtop-e) at ($(e2.north)+(0,0.48)$);
\begin{scope}[on background layer]
    \node[vs/group=vsBlue,fit=(p1)(lc)(tl)(tc)(gtop-d),inner sep=0.22cm] (G1) {};
    \node[vs/group=vsViolet,fit=(gleft-e)(e2)(e4)(gtop-e),inner sep=0.22cm] (G2) {};
    \node[vs/group=vsOrange,fit=(cl)(w1)(w2)(bp)(gtop-w),inner sep=0.22cm] (G3) {};
\end{scope}
\node[gtitle,text=vsBlueText] at ($(G1.north west)+(0.15,-0.12)$) {\textbf{D}: Descent chain};
\node[gtitle,text=vsVioletText] at ($(G2.north west)+(0.15,-0.12)$) {\textbf{P+S}: Gap \& law};
\node[gtitle,anchor=north,text=vsOrangeText] at ($(G3.north)+(0,-0.12)$) {\textbf{S$\times$P$\times$D}: Complexity};
\end{tikzpicture}%

  \medskip
  \caption{\small Dependency structure across our three SPD pillars. Blue (\textbf{D}) certifies masked
  descent and LP rates. Violet (\textbf{P+S}) links gap variance to the floored law and halo transport polytope.
  Orange (\textbf{S$\times$P$\times$D}) valuate the final ensemble, caps downside, and states when \method beats
  full sweeps.}
  \label{fig:theory}
\end{figure}

In \cref{sec:method}, modular contracts keep our three modules cleanly separated across \cref{alg:spd}. At first glance,
masked PDHG (\textbf{\hlt{D}}) and priority sampling (\textbf{\hlt{P}}) look like independent tools. Here we show how
\textbf{\hlt{S}}pectral structure binds them into one cost bound. We verify masked convergence for \pos{Data Module}
(\cref{sec:theory-descent}) and tie gap variance to \con{Scheduler Module} (\cref{sec:gap}). We then price \hlt{Iterate Module}
in sparse nonzeros to locate our SPD win (\cref{sec:work}), handing off directly to the epoch state machine in \cref{sec:impl}.
\Cref{fig:theory} traces this chain, while auxiliary lemmas and full proofs sit in \cref{app:proofs}.

As \cref{sec:method} dictates, for the sake of not exploding the analysis, we only consider the horizon from
$k_{\mathrm{warm}}$ onward. Law adaptability is not of our grasp, at least in the current version.

\begin{algorithm}[t]
  \caption{Pseudocode contract of \method.}
  \label{alg:spd}
  \footnotesize
  \begin{algorithmic}[1]
    \Require LP $(A,c,q,X,Y)$, cluster count $B$, transport sharpness $\kappa$,
      mixture $\varsigma$, discount $\phi$, gain $\beta$, concentration $\eta$,
      anchor share $\xi$, draw budget $L$, warm-up horizon $k_{\mathrm{warm}}$,
      tolerances $\varepsilon$ and $\varepsilon_{\mathrm{law}}$
    \Statex \textbf{Setup} \Comment{once at init, \cref{sec:graph}}
    \State $\mathcal A_{\varsigma,\kappa}\gets\Call{CouplingGraph}{A,\kappa,\varsigma}$
      \Comment{$(1-\varsigma)\mathcal A_0+\varsigma\mathcal A_\kappa$}
    \State $(\mathcal E,\{(J_e^+,I_e^+)\})\gets\Call{SpectralCluster}{\mathcal A_{\varsigma,\kappa},B}$
      \Comment{co-clustering \& access sets \eqref{eq:closure}}
    \State $\mathcal G_\phi\gets\Call{CoarseGreen}{\mathcal A_{\varsigma,\kappa},\mathcal E,\phi}$
      \Comment{coarse Green operator \eqref{eq:green}}
    \State Initialize feasible $z^0=(x^0,y^0)\in X\times Y$ ($\widetilde y^0=y^0$)
      and caches $Ax^0$, $A^\top y^0$ \Comment{$O(N)$}
    \State $\rho^0\gets$ block $W$-norms of $\mathcal Tz^0-z^0$;\quad
      $\mu^0\gets\Call{FitLaw}{\rho^0,\tfrac{1}{B}\mathbf 1_{\mathcal E_{\mathrm{core}}}}$ \Comment{snapshot sweep, init law}
    \For{$k=0,1,2,\dots$} \Comment{restarts and theoretical refits pause after $k_{\mathrm{warm}}$}
      \If{$1\le k\le k_{\mathrm{warm}}$}
        \State $\mu^k\gets\hat\mu$ \Comment{adopt newest fit, $O(|\mathcal E|)$; continuous in practice}
      \ElsIf{$k>k_{\mathrm{warm}}$}
        \State $\mu^k\gets\mu^{k-1}$ \Comment{held law for analysis}
      \EndIf
      \State Choose checkpoint $T_k\in\{kL,\dots,(k+1)L-1\}$
        \Comment{uniform for \cref{thm:work}(a)--(b)}
      \For{$t=kL,\dots,T_k-1$} \Comment{first half of epoch $k$}
        \State Draw $e_t\sim\mu^k$;\quad
          $z^{t+1}\gets\mathcal T_{e_t}z^t$ on access set \eqref{eq:closure} \Comment{$O(N_{e_t})$}
      \EndFor
      \State $\bar z\gets$ shadow of $z^{T_k}$;\quad
        $\rho\gets$ block $W$-norms of $r^{T_k}$ \Comment{checkpoint, \cref{cor:shadow-kkt}, $O(N)$}
      \State \textbf{if} $\|r^{\mathrm{KKT}}(\bar z)\|_W\le\varepsilon$ \textbf{then return} $\bar z$
        \Comment{$O(m+n)$}
      \State Launch async refit $\hat\mu\gets\Call{FitLaw}{\rho,\mu^k}$
        \Comment{$C_{\mathrm{law}}$, GPU join, \cref{sec:impl-ctrl}}
      \For{$t=T_k,\dots,(k+1)L-1$} \Comment{second half, concurrent with refit}
        \State Draw $e_t\sim\mu^k$;\quad
          $z^{t+1}\gets\mathcal T_{e_t}z^t$ on access set \eqref{eq:closure} \Comment{$O(N_{e_t})$}
      \EndFor
    \EndFor
    \Statex
    \Function{FitLaw}{$\rho,\mu_{\mathrm{cur}}$} \Comment{uses $\mathcal G_\phi,\beta,\eta,\xi,\varepsilon_{\mathrm{law}}$}
      \State Form priority weights $w$ from $\rho$ and $\mathcal G_\phi$ via \eqref{eq:score}
        \Comment{$O(B^2)$}
      \State \textbf{if} $\overline F_\xi(\mu_{\mathrm{cur}})\le(1+\varepsilon_{\mathrm{law}})F_w(\mu_{\mathrm{cur}})$ in \eqref{eq:certificate}
        \textbf{then return} $\mu_{\mathrm{cur}}$ \Comment{reuse active law}
      \State \Return approximate minimizer of \eqref{eq:law-program} in $\mathcal S_\xi$
        \Comment{$O(C_{\mathrm{law}})$}
    \EndFunction
  \end{algorithmic}
\end{algorithm}

\bigskip
\subsection{Dynamic masked descent and convergence}
\label{sec:theory-descent}

\medskip
\paragraph{Stationarity check.}
Once the iterate warm-up ends at epoch $k_{\mathrm{warm}}$, \cref{alg:spd} pauses adaptive restarts and
holds floored law $\mu:=\mu^{k_{\mathrm{warm}}}\in\mathcal S_\xi$ from step $t_0:=k_{\mathrm{warm}}L$
onward (\ref{alg:spd}, 13--20). For every step $t\ge t_0$, draw $e_t$ follows conditional law
$\Pr(e_t=e\mid\cdot)=\mu_e$ . We collect block marginals $\pi_a(\mu)$ into diagonal matrix $\Pi$
with floor $\pi_{\min}:=\min_a\pi_a(\mu)\ge\xi/B$, and re-calibrate state space by \pos{Lyapunov metric}.
\begin{equation}
  H:=W\Pi^{-1},\qquad
  W\preceq H\preceq\pi_{\min}^{-1}W\preceq(B/\xi)\,W.
  \label{eq:lyapunov}
\end{equation}

Under metric $H$, expected drift equals $\Pi r^t$ and expected squared step norm equals $\|r^t\|_W^2$ (\cref{lem:increment}), so inverse visit rates cancel uneven sampling. Writing initial distance
$D_{t_0}:=\dist_H^2(z^{t_0},Z^\star)$, we recover \hlt{inverse-marginal energy} \eqref{eq:energy}
at true starting error,
\begin{equation}
  D_{t_0}=\min_{z^\star\in Z^\star}F_{\omega(z^\star)}(\mu),\qquad
  \omega_a(z^\star):=\|V_a(z^{t_0}-z^\star)\|_W.
  \label{eq:energy-start}
\end{equation}

\medskip
\begin{lemma}[Descent contraction within a version]
  \label{lem:descent}
  For $t\ge t_0$ and every $z^\star\in Z^\star$ determined by the run through step $t$,
  \begin{equation}
    \E_t\|z^{t+1}-z^\star\|_H^2\le\|z^t-z^\star\|_H^2-\|r^t\|_M^2.
    \label{eq:descent}
  \end{equation}
\end{lemma}

Because $\Pi^{-1}$ cancels block selection weights in expectation, each masked step contracts
$\|z-z^\star\|_H^2$ as one full sweep contracts $\|z-z^\star\|_W^2$ in \eqref{eq:map-descent}.
By contrast, feeding partial primal extrapolations into local dual clamps \nev{loses Lyapunov
contraction}, even under uniform sampling (\cref{app:descent} builds an exponentially diverging
counterexample). It holds for every floored law, so \textbf{\hlt{D}} locks correctness and lets
\textbf{\hlt{S}} and \textbf{\hlt{P}} optimize work freely.

\medskip
\begin{theorem}[Convergence under a held law]
  \label{thm:convergence}
  Given the run up to $t_0$, the following hold.
  \begin{enumerate}[label=(\alph*),itemsep=2pt,topsep=3pt,parsep=0pt]
    \item Almost surely, $z^t\to z^\infty$ for a random $z^\infty\in Z^\star$, and the held pair converges to a saddle point of \eqref{eq:saddle}.
    \item For every $T\ge1$,
      $\min_{t_0\le t<t_0+T}\E_{t_0}\|r^t\|_M^2
       \le\frac1T\sum_{t=t_0}^{t_0+T-1}\E_{t_0}\|r^t\|_M^2
       \le D_{t_0}/T$.
  \end{enumerate}
\end{theorem}

\smallskip
The direct result is that:

\medskip
\begin{corollary}[Shadow KKT rate]
  \label{cor:shadow-kkt}
  Let $r^{\mathrm{KKT}}(z):=z-\proj_{X\times Y}(z-W^{-1}\Phi(z))$ denote projected KKT residual.
  Shadow $\bar z^t$ obeys $\|r^{\mathrm{KKT}}(\bar z^t)\|_W\le\|r^t\|_W$, giving
  $\frac1T\sum_{t=t_0}^{t_0+T-1}\E_{t_0}\|r^{\mathrm{KKT}}(\bar z^t)\|_W^2\le D_{t_0}/((1-\vartheta)T)$
  for every $T\ge1$.
\end{corollary}

\medskip
Because shifted dual $\widetilde y^t$ can exit cone $Y$, proximal shadow $\bar z^t\in X\times Y$
carries our finite-time KKT certificate. Held pair $(x,y)$ stitches shadows from distinct steps,
so it inherits only asymptotic convergence from \cref{thm:convergence}(a). Accordingly, lines 16--17
of \cref{alg:spd} evaluate shadow $\bar z^{T_k}$ at random checkpoint $T_k$ (\cref{sec:impl-ctrl}),
and any passing shadow certifies itself. On linear programs, polyhedral geometry lifts this $O(1/T)$
ergodic rate to linear decay along bounded runs.

\smallskip
\begin{assumption}[Bounded trajectory]
  \label{ass:bounded}
  Deterministic radius $R$ bounds $\|z^t\|_2$ for all $t\ge t_0$, almost surely given the run up to $t_0$.
\end{assumption}

\medskip
\begin{theorem}[Linear convergence on LPs]
  \label{thm:linear}
  For every radius $R$, there exists LP sharpness $\gamma_R\ge1$ satisfying $\dist_W(z,Z^\star)\le\gamma_R\|\mathcal Tz-z\|_M$ on radius-$R$ ball $\{z:\|z\|_2\le R\}$.
  With exit time $\tau_R$ and factor $\varrho_R:=1-\pi_{\min}/\gamma_R^2$, every step $t\ge t_0$ obeys
  \begin{align*}
    \E_{t_0}\bigl[\dist_H^2(z^t,Z^\star)\,\mathbf 1\{t<\tau_R\}\bigr]
      &\le\varrho_R^{\,t-t_0}D_{t_0},\\
    \E_{t_0}\bigl[\|r^{\mathrm{KKT}}(\bar z^t)\|_W^2\,\mathbf 1\{t<\tau_R\}\bigr]
      &\le\varrho_R^{\,t-t_0}D_{t_0}/(1-\vartheta).
  \end{align*}
  Under \cref{ass:bounded}, the indicator equals one.
\end{theorem}

Under uniform marginals, $B$ mesh steps contract by roughly $\exp(-1/\gamma_R^2)$, matching one full sweep
to first order. Akin under uneven laws, core anchor $\xi$ keeps $\varrho_R\le 1-\xi/(B\gamma_R^2)$, so
prioritization never stalls linear decay. When block LP sharpness varies across clusters, pricing LP sharpness
in metric $H$  tightens $\varrho_R$ to $1-\gamma_H^{-2}$ (\cref{prop:law-sharpness} in \cref{app:linear}).

\medskip
\subsection{Prioritized variance and certified law}
\label{sec:gap}

\medskip
We now bind \con{Scheduler Module} (\cref{sec:law,sec:impl-sched}) to ergodic convergence.

Averaging shadows $\bar z^T_{\mathrm{av}}:=\frac1T\sum_{t=t_0}^{t_0+T-1}\bar z^t$ lifts raw
residual decay $O(1/\sqrt T)$ to an $O(1/T)$ restricted duality gap over any compact set
$\mathcal D\subseteq X\times Y$ containing a saddle point. With anchor $v_0\in\mathcal D$,
fixed-metric radius $R_{\mathcal D}^W:=\sup_{v\in\mathcal D}\|v-v_0\|_W$, and initial distance 
$C_0:=\tfrac12\sup_{v\in\mathcal D}\|z^{t_0}-v\|_H^2$, we evaluate
\[
  G_{\mathcal D}(z):=\sup_{(x,y)\in\mathcal D}\bigl\{\mathcal L(z_x,y)-\mathcal L(x,z_y)\bigr\}.
\]

\begin{theorem}[Expected restricted gap]
  \label{thm:expected-gap}
  Write $\rho^t_a:=\|V_ar^t\|_W$ for block residual norms at step $t$.
  For every $T\ge1$,
  \begin{equation}
    \E_{t_0}\bigl[G_{\mathcal D}(\bar z^T_{\mathrm{av}})\bigr]
    \le\frac{C_0+R_{\mathcal D}^W\sqrt{\E_{t_0}[\mathcal V_T]}}{T},
    \label{eq:gap}
  \end{equation}
  where accumulated sampling variance
  \[
    \mathcal V_T
    :=\sum_{t=t_0}^{t_0+T-1}\|r^t\|_{W(\Pi^{-1}-I)}^2
    =\sum_{t=t_0}^{t_0+T-1}\bigl(F_{\rho^t}(\mu)-\|r^t\|_W^2\bigr)
  \]
  satisfies $\E_{t_0}[\mathcal V_T]\le(\pi_{\min}^{-1}-1)D_{t_0}/(1-\vartheta)$, yielding an $O(1/T)$ gap.
\end{theorem}

\medskip
At $B=1$ ($\Pi=I$), $\mathcal V_T$ vanishes and \eqref{eq:gap} recovers deterministic PDHG.
Markov's inequality also lifts \eqref{eq:gap} to a $1-\delta$ tail (\cref{prop:gap-variance}).
Because $R_{\mathcal D}^W$ uses fixed metric $W$ instead of law-dependent $H$, \eqref{eq:gap} ranks candidate laws purely through \hlt{inverse-marginal energy} $F_{\rho^t}(\mu)$.
It equals the second moment of unbiased rescaled step $\Pi^{-1}\Delta z^t$.

To certify any fitted law $\mu\in\mathcal S_\xi$ on weights $w\ge 0$, we compute negative slopes $\psi_e(\mu):=-\partial F_w/\partial\mu_e=\sum_{a\in e}w_a^2/\pi_a(\mu)^2$ and dual upper bound
\begin{equation}
  \overline F_\xi(\mu):=\frac{\xi}{B}\sum_{e\in\mathcal E_{\mathrm{core}}}\psi_e(\mu)
    +(1-\xi)\max_{e\in\mathcal E}\psi_e(\mu)
  \label{eq:certificate}
\end{equation}
in one $O(|\mathcal E|)$ pass.
Achieving exact Neyman marginals on both sides asks for a joint law solving the bipartite transport problem on active meshes $\mathcal E$,
\begin{equation}
  \mu_e\ge\frac{\xi}{B}\mathbf 1_{e\in\mathcal E_{\mathrm{core}}}\ \ (e\in\mathcal E),\qquad
  \pi_a(\mu)=\frac{w_a}{\|w_{\mathrm p}\|_1}\ \ (a\text{ primal}),\qquad
  \pi_a(\mu)=\frac{w_a}{\|w_{\mathrm d}\|_1}\ \ (a\text{ dual}).
  \label{eq:transport}
\end{equation}

\smallskip
\begin{proposition}[Variance-optimal mesh law]
  \label{prop:variance-optimal}
  Fix $t\ge t_0$ with $r^t\ne0$, let $\mu$ be the active law, and set $F:=F_w$ at block residuals $w_a=\rho^t_a$.
  
  \smallskip
  \begin{enumerate}[label=(\alph*),itemsep=2pt,topsep=3pt,parsep=0pt]
    \item $\E_t[\Pi^{-1}\Delta z^t]=r^t$ and $\E_t\|\Pi^{-1}\Delta z^t\|_W^2=\|r^t\|_H^2=F(\mu)$.
    \item On $\mathcal S_\xi$, $F$ is convex and attains minimum $F^\star_\xi\ge\|w_{\mathrm p}\|_1^2+\|w_{\mathrm d}\|_1^2$, with unique marginals on all blocks where $w_a>0$.
    \item Every $\mu\in\mathcal S_\xi$ obeys $F(\mu)^2/\overline F_\xi(\mu)\le F^\star_\xi\le F(\mu)\le\overline F_\xi(\mu)$, with $\overline F_\xi(\mu)=F(\mu)$ precisely at minimizers.
    \item For $\|w_{\mathrm p}\|_1,\|w_{\mathrm d}\|_1>0$, lower bound $\|w_{\mathrm p}\|_1^2+\|w_{\mathrm d}\|_1^2$ is attained on $\mathcal S_\xi$ if and only if transport problem \eqref{eq:transport} is feasible, which max-flow min-cut decides.
  \end{enumerate}

  \medskip
  Parts (b)--(d) hold for every nonzero nonnegative block vector $w$, including priority weights $w^k$ of \eqref{eq:score}.
\end{proposition}

\smallskip
Here \textbf{\hlt{S}} directly feeds \textbf{\hlt{P}}.
Without off-diagonal halo meshes $\mathcal E_{\mathrm{halo}}$ from spectral partitioning (\cref{sec:impl-clust}),
joint laws collapse onto diagonal cores and block \eqref{eq:transport} whenever primal and dual urgencies differ.
Active halos enlarge that polytope toward Neyman allocation. In tandem, part (c) gives \texttt{FitLaw}
(\cref{alg:spd} line 25) and \cref{sec:impl-sched} a \pos{zero-extra-cost stopping certificate}, stopping
once $\overline F_\xi/F\le 1+\varepsilon_{\mathrm{law}}$.

\medskip
Because $F_w$ is homogeneous of degree two in $w$, a fitted law tracks weight profile with some scale slips.
Under Hilbert's projective distance $\Theta(\rho,\rho'):=\ln\max_a(\rho'_a/\rho_a)-\ln\min_a(\rho'_a/\rho_a)$
\citep{birkhoff1957extensions,bushell1973hilbert}, residual drift inflates ratio $\overline F_\xi/F$ by at most
$e^{2\eta\Theta(\rho,\rho')}$ (\cref{prop:staleness} in \cref{app:law}).
Hence exponent $\eta$ acts as sensitivity gain, and \texttt{FitLaw} can reuse $\mu^k$ until profile drift pushes that ratio past $1+\varepsilon_{\mathrm{law}}$.

\bigskip
\subsection{Spectral arithmetic and SPD win}
\label{sec:complexity}
\label{sec:work}

\medskip
Iteration counts govern runtime only when in sparse nonzeros. With total nonzeros $N:=\nnz(A)$ and two-hop cost $N_e:=\nnz(A_{:,J_e^+})$
(\cref{sec:mesh}), \textbf{\hlt{S}}pectral partition quality enters our bounds through \hlt{access inflation},
\begin{equation}
  \chi_\mu:=\frac BN\sum_{e\in\mathcal E}\mu_e N_e,
  \label{eq:inflation}
\end{equation}
with uniform core baseline $\chi_{\mathrm{core}}:=\frac{1}{N}\sum_{e\in\mathcal E_{\mathrm{core}}}N_e$ and guard ceiling $\chi_{\max}$. Decoupled spectral partitions keep
$\chi_\mu$ near one, and dense linking constraints push it toward $B$.

\medskip
\begin{theorem}[Arithmetic complexity]
  \label{thm:work}
  Each mesh step on $e$ costs $O(N_e)$ operations and each checkpoint costs $O(N+m+n)$.
  Counting epochs from $k_{\mathrm{warm}}$, set $T_\varepsilon:=\max\{1,\lceil D_{t_0}/((1-\vartheta)\varepsilon^2)\rceil\}$ and one-epoch expected work $E_L:=L\chi_\mu N/B+N+m+n+B^2+C_{\mathrm{law}}$.
  
  \smallskip
  \begin{enumerate}[label=(\alph*),itemsep=2pt,topsep=3pt,parsep=0pt]
    \item Across first $\lceil T_\varepsilon/L\rceil$ epochs, a uniformly chosen checkpoint attains expected shadow KKT residual at most $\varepsilon$ at expected
      \begin{equation}
        O\!\left((T_\varepsilon+L)\Bigl[\chi_\mu\frac NB
          +\frac{N+m+n+B^2+C_{\mathrm{law}}}{L}\Bigr]\right).
        \label{eq:work}
      \end{equation}
    \item For every budget $K\ge1$, the chance that no checkpoint in first $K$ epochs satisfies $\|r^{\mathrm{KKT}}(\bar z^{T_k})\|_W\le\varepsilon$ is at most $D_{t_0}/((1-\vartheta)KL\varepsilon^2)$.
    \item Under \cref{ass:bounded}, take $\gamma_R>1$ when $B=1$ so $\bar\varrho:=\varrho_R^L\in(0,1)$.
      First passing epoch $k_\varepsilon$ obeys
      $\E_{t_0}[k_\varepsilon]\le\lceil\ln T_\varepsilon/\ln(1/\bar\varrho)\rceil+(1-\bar\varrho)^{-1}$
      at expected work $O((\E_{t_0}[k_\varepsilon]+1)E_L)$.
  \end{enumerate}
\end{theorem}

\smallskip
\Cref{thm:work} prices every line of \cref{alg:spd}, and \cref{prop:law-cost} (\cref{app:law}) bounds Frank--Wolfe refits explicitly by
$C_{\mathrm{law}}(\varepsilon_{\mathrm{law}})=O\bigl(|\mathcal E|(1-\xi)^2 B^3/(\xi^3\varepsilon_{\mathrm{law}})\bigr)$,
independent of $(m,n,N)$.
Because $A$ has no empty row or column ($m+n\le 2N$), we factor one-epoch work by two dimensionless ratios,
\begin{equation}
  E_L=\Theta\!\left(L\,\chi_\mu\frac{N}{B}\right)
    \Bigl(1+\underbrace{\frac{B}{\chi_\mu L}}_{\delta_{\mathrm{chk}}}
    +\underbrace{\frac{B(B^2+C_{\mathrm{law}})}{\chi_\mu L N}}_{\delta_{\mathrm{sched}}}\Bigr).
  \label{eq:scale-sep}
\end{equation}

In the \hlt{extreme-scale regime} ($\delta_{\mathrm{sched}}\ll 1$, hence $B^2+C_{\mathrm{law}}\ll N$, with
draw budget $L\ge B/\chi_\mu$ giving $\delta_{\mathrm{chk}}\le 1$), scheduler overhead vanishes and
amortized step work collapses to one leading term $\Theta(\chi_\mu N/B)$.
Every SPD pillar stays explicit at leading order: \textbf{\hlt{S}} governs $\chi_\mu$, \textbf{\hlt{P}} governs
$D_{t_0}$ inside $T_\varepsilon$, and \textbf{\hlt{D}} splits work by $N/B$ (\cref{tab:cost-compare}).
Starting warm-up contribute an $O(k_{\mathrm{warm}}E_L)$ exploratory investment.
In linear convergence, part (c) gives an $O(\ln(1/\varepsilon))$ expected wait, while outside it part (b)
carries a $1/K$ tail.

\begin{table}[t]
  \centering\footnotesize\setlength{\tabcolsep}{4pt}\renewcommand{\arraystretch}{1.5}
  \caption{\footnotesize Component-wise arithmetic complexity of \method against D-PDLP ($B=1$ limit). In the extreme-scale regime ($\delta_{\mathrm{sched}}\ll 1$, $L\ge B/\chi_\mu$), meso-scale costs are insubstantial, and all three \textbf{\hlt{S}--\hlt{P}--\hlt{D}} levers otherwise leads.}
  \label{tab:cost-compare}
  \everymath\expandafter{\the\everymath\displaystyle}
  \begin{tabular}{@{}llll@{}}
    \toprule
    Component & D-PDLP ($B=1$) & \method (explicit contract) & Asymptotic limit \\
    \midrule
    Init / partition & $O(N)$ 2D balance & spectral split + $O(B^3)$ Green & one-time setup (\textbf{\hlt{S}}) \\
    Step SpMV & $O(N)$ full sweep & $O(N_{e_t})$, mean $O(\chi_\mu N/B)$ & $\Theta(\chi_\mu N/B)$ (\textbf{\hlt{D}}+\textbf{\hlt{S}}) \\
    Scheduling / law & $0$ (static sweep) & $O(B^2)+O\biggl(|\mathcal E|\,\frac{(1-\xi)^2 B^3}{\xi^3\varepsilon_{\mathrm{law}}}\biggr)$ & $o(N)$/epoch (\textbf{\hlt{P}}) \\
    Checkpoint / stop & periodic $O(N)$ & $O(N)$ shadow $T_k$ per epoch & $\le O(1)\times$ mesh work (\textbf{\hlt{D}}) \\
    Ergodic $\varepsilon$-work & $O(T^W_\varepsilon N)$ & \eqref{eq:work} via $E_L$ & $O(T_\varepsilon \chi_\mu N/B)$ (\textbf{\hlt{SPD}}) \\
    Linear LP work & $O(\gamma_R^2 N\ln T^W_\varepsilon)$ & $O((\E_{t_0}[k_\varepsilon]+1)E_L)$ & $O\biggl(\frac{\chi_\mu N/B}{\ln(1/\varrho_R)}\ln T_\varepsilon\biggr)$ (\textbf{\hlt{SPD}}) \\
    \addlinespace[3pt]
    Worst-case floor & $1\times$ baseline & anchor $\xi$ + guard $\chi_\mu\le\chi_{\max}$ & $\le\frac{\chi_{\max}}{\xi\chi_{\mathrm{core}}}\times$ core; 0-copy fallback \\
    \bottomrule
  \end{tabular}
\end{table}

\smallskip
To cut that heavy tail outside the linear regime, heterogeneous sampling opens a second parallel scaling axis.
We replicate the \hlt{Iterate Module} $(z^{t_0},\mu)$ into $Q\ge 2$ independent \pos{clones} sharing static matrix $A$.
Distinct seeds generate distinct non-commuting mask trajectories, yet disjoint vector states at $O(Q(m+n))$ extra
memory let clones run with zero cross-clone state conflict (\cref{sec:impl-data}).

\medskip
\begin{corollary}[Clone tail]
  \label{cor:clones}
  Run $Q$ independent clones of one iterate module and stop at the first passing checkpoint across clones.
  No checkpoint in first $K$ epochs passes with probability at most $\bigl(T_\varepsilon/(KL)\bigr)^Q$.
  For $Q\ge2$, first passing epoch $k^Q_\varepsilon$ obeys
  $\E_{t_0}[k^Q_\varepsilon]\le\frac{Q}{Q-1}\frac{T_\varepsilon}{L}+1$,
  at expected work $O\bigl(Q(\E_{t_0}[k^Q_\varepsilon]+1)E_L\bigr)$.
\end{corollary}

In units of $T_\varepsilon E_L/L$, arithmetic work scales as $Q^2/(Q-1)$ and attains its minimum at $Q=2$.
Any \pos{$Q\ge 2$ clones} convert the tail into a finite expected wait while cutting failure probability as $(T_\varepsilon/(KL))^Q$.
Hardware runs can scale $Q\ge 2$ to keep devices busy under concentrated laws, limited only by $O(Q(m+n))$ memory and checkpoint sync under uncoupled per-clone refits.
Next we cap the worst-case downside of prioritization before stating our speedup criterion.

\medskip
\begin{proposition}[Bounded price of prioritization]
  \label{prop:bounded-price}
  Let $\mu\in\mathcal S_\xi$ be the law at $t_0$.
  \begin{enumerate}[label=(\alph*),itemsep=2pt,topsep=3pt,parsep=0pt]
    \footnotesize
    \item $D_{t_0}\le(B/\xi)\,D^W_{t_0}$ and $C_0\le\frac{B}{2\xi}\sup_{v\in\mathcal D}\|z^{t_0}-v\|_W^2$, with $R_{\mathcal D}^W$ independent of $\mu$ (uniform core sampling attains $D_{t_0}=BD^W_{t_0}$ and $C_0=\frac{B}{2}\sup_{v\in\mathcal D}\|z^{t_0}-v\|_W^2$).
    \item $\pi_{\min}\ge\xi/B$, keeping the linear factor of \cref{thm:linear} at most $1-\xi/(B\gamma_R^2)$.
    \item $\chi_\mu\le\xi\chi_{\mathrm{core}}+(1-\xi)B$.
  \end{enumerate}
  Up to rounding, count $T_\varepsilon$ and rate $\pi_{\min}/\gamma_R^2$ lose at most factor $1/\xi$ against uniform core sampling.

  Under guard $\chi_\mu\le\chi_{\max}$, leading work loses at most $\chi_{\max}/(\xi\chi_{\mathrm{core}})$.
\end{proposition}

\smallskip
\paragraph{Arithmetic break-even and concentration win}
Against full sweeps needing $T^W_\varepsilon:=\lceil D^W_{t_0}/((1-\vartheta)\varepsilon^2)\rceil$ steps of cost $O(N+m+n)$ (with $D^W_{t_0}:=\dist_W^2(z^{t_0},Z^\star)$), \cref{thm:work}(a) comes out ahead whenever
\begin{equation}
  D_{t_0}\,\chi_\mu\frac NB<D^W_{t_0}\,(N+m+n).
  \label{eq:break-even}
\end{equation}

Let $z^\star_W$ be a $W$-nearest solution to $z^{t_0}$ with block errors $\omega:=\omega(z^\star_W)$. We normalize
$\omega$ and the fitted weights $w$ per side into unit-sum shares $\hat\omega$ and $\hat w$, putting $\hat\omega:=0$
on an error-free side. We then measure error locality by the \hlt{effective support}, which spans $1$ (error on
one block per side) to $B$ (uniform spread).
\begin{equation}
  B_{\mathrm{eff}}:=\frac{\|\omega_{\mathrm p}\|_1^2
    +\|\omega_{\mathrm d}\|_1^2}{\|\omega\|_2^2}\in[1,B],
  \label{eq:beff}
\end{equation}

\begin{theorem}[Concentration win]
  \label{prop:win}
  Take $\mu\in\mathcal S_\xi$ at $t_0$ with $z^{t_0}\notin Z^\star$ and $\|w_{\mathrm{p}}\|_1,\|w_{\mathrm{d}}\|_1>0$, and suppose:
  
  \begin{enumerate}[label=(\roman*),itemsep=2pt,topsep=3pt,parsep=0pt]
    \footnotesize
    \item \emph{Tracking.} Factor $\alpha\ge1$ satisfies $\hat\omega_a\le\alpha\,\hat w_a$ for every block $a$.
    \item \emph{Realization.} Marginals obey $\pi_a(\mu)\ge(1-\xi)\,\hat w_a$ for every block $a$.
    \item \emph{Thin halos.} Held law $\mu$ passes inflation guard $\chi_\mu\le\chi_{\max}$.
  \end{enumerate}
  
  Then $D_{t_0}\le\alpha B_{\mathrm{eff}}D^W_{t_0}/(1-\xi)$, and
  \begin{equation}
    \underbrace{\frac{B}{B_{\mathrm{eff}}}}_{\text{error concentration}}
    >\underbrace{\frac{\alpha\,\chi_{\max}}{1-\xi}}_{\text{price of prioritization}}
    \quad\Longrightarrow\quad
    \underbrace{D_{t_0}\,\chi_\mu\frac NB}_{\text{\method work}}
    <\underbrace{D^W_{t_0}\,(N+m+n)}_{\text{full-sweep work}}.
    \label{eq:win}
  \end{equation}

  This inequality certifies a strict speedup in \eqref{eq:break-even} with work ratio at most price over concentration.
\end{theorem}

\Cref{eq:win} and \cref{tab:win} close our \textbf{\hlt{SPD}} loop, where all three pillars of ours pull together:
\begin{itemize}
    \item \textbf{\hlt{S}}pectral clustering localizes error ($B/B_{\mathrm{eff}}$) and keeps access sets thin ($\chi_{\max}\approx 1$).
    \item \textbf{\hlt{P}}rioritization tracks active blocks ($\alpha$ small, impossible under uniform $\eta=0$ where $\alpha\ge B/B_{\mathrm{eff}}$), and
    \item \textbf{\hlt{D}}ynamic masking commits each step at $O(N_e)$ cost.
\end{itemize}

In linear convergence, law-weighted LP sharpness yields $\gamma_H^2\chi_\mu<B(\gamma_R^2-1)$ (\cref{app:work}),
and missed blocks $\mathcal M$ add at most $(B/\xi)\|\omega_{\mathcal M}\|_2^2$ via \cref{prop:bounded-price}.
Our host can check (ii)--(iii) in one pass at each version start and trigger a \pos{zero-copy full-sweep fallback}
once $\chi_\mu>\chi_{\max}$, turning this bound into \cref{sec:impl}'s runtime control.

\section{Algorithms and system design}
\label{sec:impl}

\smallskip
As a successor of the distributed-optimization campaign, our solution project D-PDLP and cuOpt's general layout,
specifically about device communication and the \texttt{AllReduce} operation.

\smallskip
In a broad blueprint, we modify D-PDLP and cuOpt only at the partitioner, the batch scheduler, and the masked state update.
Baseline solvers stay intact. Any presolve, Ruiz scaling, and FP64 stopping rules stay untouched. \Cref{fig:runtime-ecb}
casts \cref{alg:spd} as a self-looping epoch state machine across three entity--contract-- boundary modules.
They separate stateless \hlt{clustering} (\cref{sec:impl-clust}), an instantaneous \hlt{scheduler} (\cref{sec:impl-sched}
at $t_k^{\mathrm{sched}}$), and a live \hlt{data plane} (\cref{sec:impl-data} at $t_k^{\mathrm{pdhg}}$).
\Cref{tab:exec} lists each stage with its data flow, cost, and time. Within this loop, an asynchronous GPU arrow
joins block residuals for routine refits, while host control wakes only on optimal, fallback, or ray exits
(\cref{sec:impl-ctrl,sec:infeasibility}).

\begin{table}[t]
  \centering\small
  \caption{Elasticity of \cref{prop:win} margin $\ln(B/B_{\mathrm{eff}})-\ln(\alpha\chi_{\max}/(1-\xi))$ across \textbf{\hlt{S}pectral}, \textbf{\hlt{P}rioritized}, and \textbf{\hlt{D}ynamic} pillars. Arrows show margin direction at unit elasticity unless weighted; daggers mark empirical targets.}
  \label{tab:win}
  \begin{tabular}{@{}lllll@{}}
    \toprule
    Factor & Set by & Elasticity & Helps & Hurts \\
    \midrule
    $B$ & \textbf{\hlt{S}} & $\uparrow$ & more clusters & thicker halos via $\chi_{\max}$\dag \\
    $B_{\mathrm{eff}}$ & start, \textbf{\hlt{S}} & $\downarrow$ & localized, accurate start
      & dense coupling\dag \\
    $\alpha$ & \textbf{\hlt{P}} & $\downarrow$ & weights that broadcast error
      & uniform weights, $\eta=0$ \\
    $\chi_{\max}$ & \textbf{\hlt{S}}, \textbf{\hlt{D}} & $\downarrow$ & coupling-aligned cuts\dag
      & dense coupling \\
    $\xi$ & \textbf{\hlt{P}} & $\downarrow\bigl(\xi/(1-\xi)\bigr)$ & small anchor share
      & missed blocks pay $B/\xi$ \\
    \bottomrule
  \end{tabular}
\end{table}

\medskip
\subsection{Clustering procedure}
\label{sec:impl-clust}

We co-cluster $\widehat A$ \emph{\emp{once}} on the mixture transport $(1-\varsigma)\mathcal A_0 + \varsigma\mathcal A_\kappa$
under budget $\nnz(A)/B$ (\cref{sec:graph}). This statelessly emits a single block label per row and column, permuting $\widehat A$
into contiguous CSR and CSC slices on the devices.

\smallskip
From those labels, our host settles the active meshes $\mathcal E$ along with  coordinates $(J_e^+,I_e^+)$ and footprints 
$J_e^{\mathrm{in}}$. It also forms walk $\mathcal P_{\mathrm{crs}}$ and Green matrix $\mathcal G_\phi$ of \eqref{eq:green}.
Because the blocks are contiguous, every list head and list elements compresses into an $O(B)$-bit mask, so all tables fit
in $O(B^2)$ memory beside $O(N)$ storage of $A$.

\smallskip
At the solver boundary, our host permutation replaces D-PDLP's tile borders \citep{li2026dpdlp}, while our row and column
labels replace cuOpt's partition \citep{nvidia2026cuopt}.

\medskip
\subsection{Lightweight scheduling and lean communication}
\label{sec:impl-sched}

\begin{figure}[t]
  \centering\vsfigure
  \begin{tikzpicture}[vs/base,
    sbox/.style={vs/box=#1,rounded corners=3pt,inner xsep=4pt,inner ysep=3.5pt,
        font=\sffamily\fontsize{7.2}{8.6}\selectfont},
    dec/.style={diamond,draw=#1,line width=0.65pt,fill=white,
        minimum width=0.64cm,minimum height=0.64cm,inner sep=0pt},
    gpu/.style={rounded corners=2.5pt,line width=0.6pt,minimum width=1.46cm,
        minimum height=0.88cm,inner sep=2pt,align=center,
        font=\sffamily\fontsize{7.2}{8.6}\selectfont},
    elbl/.style={font=\sffamily\fontsize{6.8}{8.0}\selectfont,text=vsInk},
    eedge/.style={vs/flow,rounded corners=2.5pt,line width=0.65pt},
    nvlink/.style={{Stealth[length=1.8mm,width=1.25mm]}-{Stealth[length=1.8mm,width=1.25mm]},
        line width=0.7pt,line cap=round}]

\draw[vs/panel] (0,0) rectangle (9.80,6.50);
\node[font=\sffamily\bfseries\fontsize{8.5}{10}\selectfont,text=vsInk,anchor=west]
    at (0.28,6.16) {Epoch state machine};

\draw[draw=vsBlueMid,line width=0.55pt,fill=vsBlueWash,rounded corners=4pt]
    (10.90,0) rectangle (15.80,6.50);
\node[font=\sffamily\bfseries\fontsize{8.5}{10}\selectfont,text=vsBlueText,anchor=west]
    at (11.18,6.16) {4-GPU data boundary};

\node[circle,fill=vsInk,minimum size=0.34cm,inner sep=0pt] (start) at (1.20,5.34) {};

\node[sbox=vsGreen,minimum width=1.92cm,minimum height=0.92cm] (setup) at (1.20,3.78) {%
    \vshead{Cluster}\\[1pt]
    labels, masks, $\mathcal G_\phi$};

\node[sbox=vsOrange,fill=vsOrangeWash,line width=0.8pt,
      minimum width=2.48cm,minimum height=1.18cm] (active) at (4.86,3.78) {%
    \vshead{Active epoch $k$}\\[2pt]
    \texttt{if} + mask $\to \mathcal B$};

\node[sbox=vsViolet,minimum width=2.30cm,minimum height=0.92cm] (refit) at (8.36,5.18) {%
    \vshead{GPU refit}\\[1pt]
    $\rho \to \hat\mu$, sync cache};

\node[dec=vsVioletText] (d_adopt) at (8.36,3.98) {};

\node[sbox=vsGreen,minimum width=1.96cm,minimum height=0.82cm] (opt) at (1.42,1.62) {%
    \vshead{Optimal}\\[1pt]
    emit $\bar z^{T_k}$};
\node[circle,draw=vsInk,line width=0.7pt,minimum size=0.38cm,inner sep=0pt] (end_opt) at (1.42,0.52) {};
\fill[vsInk] (1.42,0.52) circle (0.12cm);

\node[dec=vsOrangeText] (d_guard) at (4.86,2.04) {};
\node[sbox=vsBlue,minimum width=2.06cm,minimum height=0.82cm] (full) at (4.86,0.72) {%
    \vshead{Full-mask}\\[1pt]
    $U_e = I$ sweep};

\node[dec=vsGrayText] (d_ray) at (6.72,2.04) {};
\node[sbox=vsGray,minimum width=1.78cm,minimum height=0.82cm] (inf) at (8.62,2.04) {%
    \vshead{Infeasible}\\[1pt]
    Farkas ray};
\node[circle,draw=vsInk,line width=0.7pt,minimum size=0.38cm,inner sep=0pt] (end_inf) at (8.62,0.72) {};
\fill[vsInk] (8.62,0.72) circle (0.12cm);

\draw[eedge] (start.south) -- (setup.north);
\node[elbl,anchor=west] at (1.34,4.74) {init $\widehat A$};

\draw[eedge] (setup.east) -- (active.west);
\node[elbl,anchor=south] at (2.89,3.86) {$\mu^0$};
\node[elbl,anchor=north,text=vsGrayText] at (2.89,3.68) {$\pi_a\!\ge\!\xi/B$};

\draw[eedge,draw=vsOrangeText]
    ($(active.north)+(-0.62,0)$) -- ++(0,0.58) -- ++(1.24,0) -- ($(active.north)+(0.62,0)$);
\node[elbl,text=vsOrangeText,anchor=south] at (4.86,5.00) {next $\mathcal B$};

\draw[eedge,draw=vsVioletText]
    ($(active.north)+(0.92,0)$) |- (refit.west);
\node[elbl,text=vsVioletText,anchor=south] at (6.46,5.24) {at $T_k$};

\draw[eedge,draw=vsVioletText] (refit.south) -- (d_adopt.north);
\node[elbl,anchor=west] at (8.50,4.51) {ready?};

\draw[eedge,draw=vsVioletText] (d_adopt.west) -- (active.east |- d_adopt.west);
\node[elbl,anchor=south] at (7.06,4.04) {adopt $\hat\mu$};

\draw[eedge,draw=vsGrayText] (d_adopt.south) -- (8.36,3.34) -- (active.east |- 0,3.34);
\node[elbl,text=vsGrayText,anchor=north] at (7.22,3.28) {keep $\mu^k$};

\draw[eedge,draw=vsGreenText]
    ($(active.south)+(-1.02,0)$) |- (opt.east);
\node[elbl,anchor=east] at (3.72,2.24) {KKT $\le \varepsilon$};
\draw[eedge] (opt.south) -- (end_opt.north);

\draw[eedge,draw=vsOrangeText] (active.south) -- (d_guard.north);
\node[elbl,anchor=west] at (4.96,2.58) {$\chi_\mu\!>\!\chi_{\max}$};
\draw[eedge,draw=vsBlueText] (d_guard.south) -- (full.north);
\node[elbl,anchor=east] at (4.74,1.44) {yes};

\draw[eedge] ($(active.south)+(0.86,0)$) -- ++(0,-0.22) -| (d_ray.north);
\draw[eedge,draw=vsBlueText] (full.east) -| (d_ray.south);
\node[elbl,text=vsGrayText,anchor=west] at (6.84,1.24) {ray};

\draw[eedge] (d_ray.east) -- (inf.west);
\node[elbl,anchor=south] at (7.38,2.10) {yes};
\draw[eedge] (inf.south) -- (end_inf.north);

\draw[eedge,draw=vsOrangeText,line width=0.85pt] (9.80,3.45) -- (10.90,3.45);
\node[elbl,text=vsOrangeText,anchor=south] at (10.35,3.52) {batch $\mathcal B$};

\draw[eedge,draw=vsVioletText,densely dashed,line width=0.85pt] (10.90,5.18) -- (9.80,5.18);
\node[elbl,text=vsVioletText,anchor=south] at (10.35,5.25) {async $\rho$};

\node[gpu,draw=vsOrange,fill=vsOrangeSoft] (g0) at (12.20,4.72) {\textbf{GPU 0}\\active $e_1$};
\node[gpu,draw=vsGray,fill=white]          (g1) at (14.50,4.72) {\textbf{GPU 1}\\halo};
\node[gpu,draw=vsGray,fill=white]          (g2) at (12.20,2.42) {\textbf{GPU 2}\\halo};
\node[gpu,draw=vsOrange,fill=vsOrangeSoft] (g3) at (14.50,2.42) {\textbf{GPU 3}\\active $e_2$};

\draw[nvlink,draw=vsBlueText]   (g0.east)  -- (g1.west);
\draw[nvlink,draw=vsBlueText]   (g2.east)  -- (g3.west);
\draw[nvlink,draw=vsVioletText] (g0.south) -- (g2.north);
\draw[nvlink,draw=vsVioletText] (g1.south) -- (g3.north);

\node[font=\sffamily\fontsize{6.6}{7.6}\selectfont,text=vsBlueText]   at (13.35,4.96) {$A\Delta x$};
\node[font=\sffamily\fontsize{6.6}{7.6}\selectfont,text=vsBlueText]   at (13.35,2.16) {$A\Delta x$};
\node[font=\sffamily\fontsize{6.4}{7.4}\selectfont,text=vsVioletText,anchor=east] at (12.06,3.57) {$A^\top\!\Delta y$};
\node[font=\sffamily\fontsize{6.4}{7.4}\selectfont,text=vsVioletText,anchor=west] at (14.64,3.57) {$A^\top\!\Delta y$};

\node[font=\sffamily\fontsize{6.5}{7.8}\selectfont,text=vsGrayText,align=center]
    at (13.35,3.57) {NVLink P2P\\AllReduce};

\draw[vsBlueMid,line width=0.4pt] (11.25,1.45) -- (15.45,1.45);
\node[font=\sffamily\fontsize{6.8}{8.6}\selectfont,text=vsGrayText,align=center]
    at (13.35,0.74) {Resident $x,\,y,\,\widetilde y,\,Ax,\,A^\top y$\\zero-copy $U_e=I$ $\cdot$ flush at $T_k$};
\end{tikzpicture}%
  \smallskip
  \captionsetup{singlelinecheck=off}
  \caption[
  \scriptsize
  Epoch state machine of \method]{Epoch state machine with a \con{4-GPU topology mock} of \method.
  \begin{itemize}
        \footnotesize
        \item Left: clustering and epoch iteration. Law refit, Mask, KKT certificate and Farkas trace are the Iteration Model's ``\emp{tools}''.
        \item Right: across the ring contract channel, a \hlt{$2\times 2$ NVLink P2P grid} mock mesh usage and cache deltas exchange.
  \end{itemize}
  }
  \label{fig:runtime-ecb}
\end{figure}
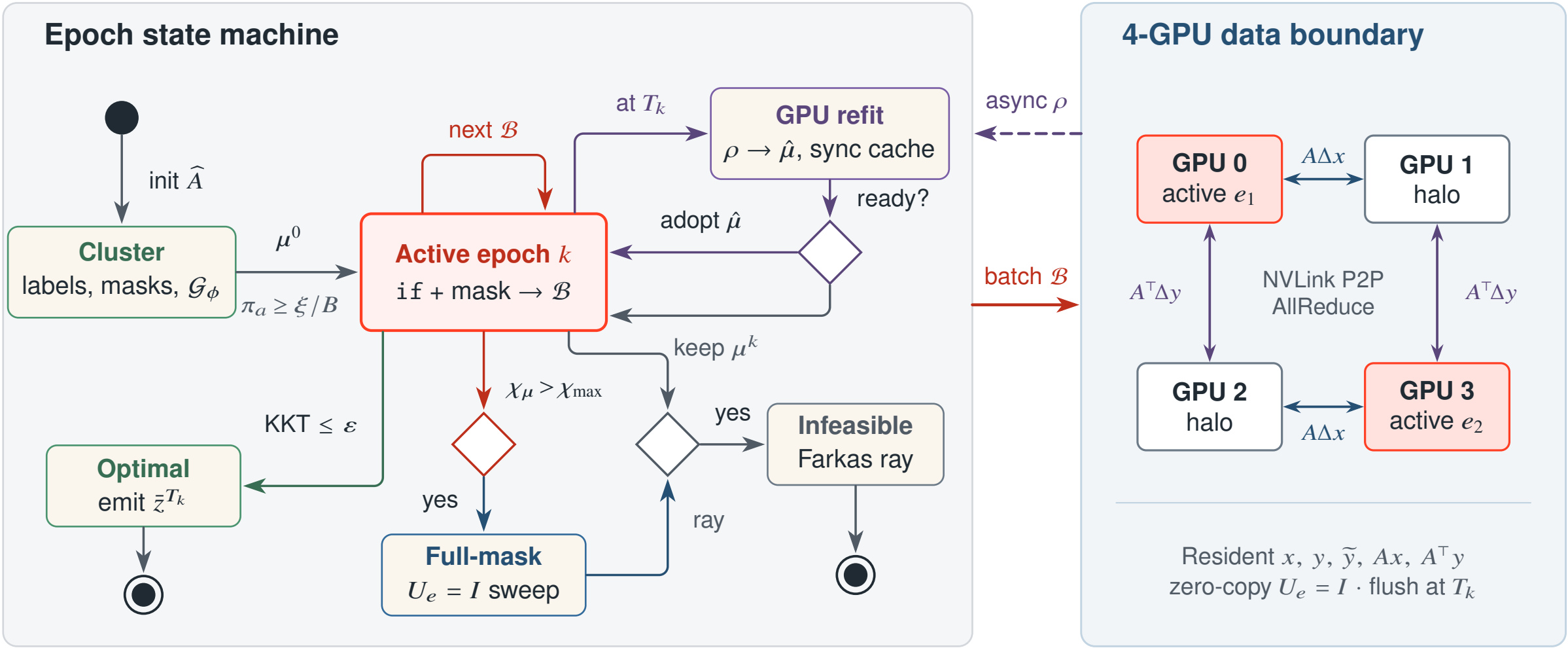

Once the static masks settle on the devices, epoch scheduling stays near-vacuous so GPUs run without stalling
(\cref{fig:runtime-ecb}). At checkpoint $T_k$, devices join $2B$ block residuals $\rho$ on GPU and launch
asynchronous \texttt{FitLaw} (\cref{alg:spd}, lines 18 and 23--27) concurrently with the second half of epoch $k$.

\medskip
Inside \texttt{FitLaw}, an $O(B^2)$ pass forms weights $w^k$ via \eqref{eq:score} and immediately evaluates
certificate \eqref{eq:certificate}. Whenever $\overline F_\xi(\mu^k)\le(1+\varepsilon_{\mathrm{law}})F_{w^k}(\mu^k)$,
the scheduler reuses $\mu^k$ and skips the convex solve; by \cref{prop:staleness}, refits fire only when
residual profile shape shifts, never as global norm decays.

When a refit runs, scale separation \eqref{eq:scale-sep} ($\delta_{\mathrm{sched}}\ll 1$) reflects the fact that
$O(C_{\mathrm{law}})$ costs reducing beside $O(N)$ SpMV, and an alias table turns every mesh draw $e_t\sim\mu^k$
into an $O(1)$ lookup. At epoch boundary $k+1$, the consumer adopts the newest ready fit $\hat\mu$ whenever
$t_k^{\mathrm{sched}}\le t_k^{\mathrm{pdhg}}$, or retains $\mu^k$ without waiting, logging adopted version IDs
for exact replay.

\medskip
For an active epoch, scheduling composes of an \texttt{if} guard and one $O(B)$-bit mask check before the inner loop.
In draw order, the Scheduler Module packs Epoch Data into each \hlt{commuting batch} $\mathcal B$. With such, a candidate
datum enters only when its commit mask $(J_g,I_h)$ misses every queued footprint mask $(J_e^{\mathrm{in}},I_e^+)$ and
vice versa (\cref{lem:commute}).

This bitwise test enforces three-hop write--access disjointness rather than mere mask commutativity. Diagonal projectors
$U_e$ always commute, plus a repeated mesh $e_1=e_2$ commutes with itself also, yet it can writes into its own footprint.
This triggers a halt, which that, each batch closes on conflict, repeat, or checkpoint $T_k$. We reject lock-free Hogwild
updates on purpose: stale cache entries break the shifted-dual cancellation of \cref{lem:descent}, whereas our bitwise
check preserves \pos{exact serial-chain equivalence} at negligible drag.

\medskip
\subsection{Dynamic representation}
\label{sec:impl-data}

With $O(1)$ scheduling, \hlt{cache access and delta traffic} dominate step time.
Unlike full-sweep collectives in D-PDLP \citep{li2026dpdlp} and cuOpt \citep{nvidia2026cuopt}, we reuse that
NVLink fabric for sparse P2P transfers across the commuting batches (\cref{fig:runtime-ecb}).
We keep D-PDLP's resident layout untouched. On the grid, GPUs store $(x,y)\in X\times Y$ and the shift $\widetilde y-y$
(\cref{sec:theory-descent}) beside exact caches $Ax$ and $A^\top y$.
With certified diagonals $\Gamma,\Sigma$ (\cref{sec:prelim}), a single FP64 kernel runs both masked steps
and full sweeps ($U_e=I$).

On that grid, $Q\ge 2$ clones duplicate $O(Q(m+n))$ vectors over shared $A$ and pack without cross-clone conflict.
Scaling $Q$ keeps devices busy when concentrated laws narrow single-clone batches, limited only by vector memory and collective sync across uncoupled clones (\cref{cor:clones}).

Inside each batch, an Inference accesses $(Ax)_{I_e^+}$ for dual shadows on $e=(g,h)$, with Learning
multiplies $N_e$ nonzeros to commit $(x_{J_g},\widetilde y_{I_h})$ via $U_e$ in \eqref{eq:masked-map}.
Each commit broadcasts $A_{:,J_g}\Delta x_{J_g}$ across rows and $A_{I_h,:}^\top\Delta y_{I_h}$
across columns (\cref{prop:mesh-realization}).
NCCL trees can sum exact deltas in any order, yet FP64 inevitably drift accrues across chains.
Checkpoints $T_k$ flush both caches.

\medskip
\subsection{Checkpoints, restarts, and fallback}
\label{sec:impl-ctrl}

Because $(x,y)$ stitches shadows across steps (\cref{thm:convergence}(a)), lines 16--17 of \cref{alg:spd} run a snapshot $O(N)$ sweep at $T_k$.
It builds the shadow $\bar z^{T_k}$, joins $2B$ residuals on GPU, and tests our $W$-norm KKT bound (\cref{cor:shadow-kkt,thm:work}) with PDLP stopping rules.
Between checkpoints, an $O(m+n)$ monitor tracks $(x,y)$.
When we gate sweeps on it, we \con{trade the waiting-time bound for fewer $O(N)$ sweeps}, yet every accepted certificate holds.

At checkpoints through warm-up $k_{\mathrm{warm}}$, restarts and refits run freely, harden later in $\mu:=\mu^{k_{\mathrm{warm}}}$.
In practice, we can keep adopting $\hat\mu$, and each restart resets $\widetilde y\gets y$ with the step sizes and anchor
as a fresh $t_0$. After each refit, our host checks $\chi_\mu$ in \eqref{eq:inflation} in $O(|\mathcal E|)$ time and emits
full-mask batches ($U_e=I$) for D-PDLP with \pos{zero state conversion} once $\chi_\mu>\chi_{\max}$ (\cref{prop:win}).

\medskip
\subsection{Infeasibility detection}
\label{sec:infeasibility}

At checkpoint $T_k$, the shadow step $(\bar x-x,\bar y-y)$ runs the PDHG Farkas test \citep{applegate2024infeasibility} for two scratch products
against the LP data. We retain the Farkas default, with \pos{accepted certificates hold under every law}.
One reminder: bounds condition on $t_0$. So, we also open with full-mask batches over the initial ray window.

Without a saddle point, piecewise-affine $\mathcal T-I$ has a closed range, so $\|r^{T_k}\|_W$ stays above a
positive floor at fixed step sizes. Once we require a fixed drop per window, a stalled run \pos{trips the guard
in finite time} after $k_{\mathrm{warm}}$ and switches via $U_e=I$. Baseline sweeps recover proven detection \citep{applegate2024infeasibility}. Our nonstationary sweep is otherwise \con{unproven under mesh steps}).

\begin{table}[H]
  \centering\small\setlength{\tabcolsep}{4pt}\renewcommand{\arraystretch}{1.3}
  \caption{Execution stages of \method on the D-PDLP device grid. Arrow runs from a stage's input to its output.}
  \label{tab:exec}
  \begin{tabularx}{\linewidth}{@{}l>{\raggedright\arraybackslash}Xlll@{}}
    \toprule
    Stage & Action & Data flow & Cost & Time \\
    \midrule
    Host setup & co-cluster, then build access sets and diffusion
      & $\widehat A \to (J_e^+,I_e^+),\,J_e^{\mathrm{in}},\,\mathcal G_\phi$ & -- & $t=0$ \\
    Law fit & fit a certified law on GPU, adopt it once ready
      & $\rho \to \hat\mu$ & $O(C_{\mathrm{law}})$ & $t\in[T_k,(k{+}1)L]$ \\
    Commuting batch & step disjoint meshes, ship deltas over NVLink
      & $(J_e^+,I_e^+) \to (x_{J_g},\widetilde y_{I_h})$ & $O(N_e)$ & $t\in[kL,(k{+}1)L)$ \\
    Random checkpoint & sweep a snapshot, test stops and rays, flush caches
      & $(x,y) \to (\bar z^{T_k},\rho)$ & $O(N+m+n)$ & $t=T_k$ \\
    Inflation guard & check inflation, run full sweeps above its cap
      & $\chi_\mu \to U_e$ & $O(|\mathcal E|)$ & $t=(k{+}1)L$ \\
    \bottomrule
  \end{tabularx}
\end{table}

\newpage
\section{Conclusion}
\label{sec:conclusion}

\medskip
\subsection*{Core results}

\smallskip
We introduced \hlt{\method}, a \hlt{s}pectral-\hlt{p}rioritized-\hlt{d}ynamic PDHG framework that replaces
uniform full sweeps on extreme-scale LPs with exact selective mesh updates. We lift the step-scaled constraint
matrix into a sharpened bipartite graph $\mathcal A_\kappa$, pairing masked two-hop steps (\cref{sec:mesh})
with a Green-diffused sampling law (\cref{sec:graph,sec:law}). We establish two complementary sets of results.

\medskip
\begin{description}

\item[Theoretical guarantees] Grounding from the shifted dual $\widetilde y$ diagonalizes our Lyapunov metric
$H=W\Pi^{-1}$, we derive that any core-anchored law held after warm-up $k_{\mathrm{warm}}$ preserves convergence
(\cref{sec:theory-descent}). Under that distribution, \cref{sec:theory} proves almost-sure convergence and an
$O(1/T)$ expected gap, plus linear KKT decay sharpened to $\gamma_H$
(\cref{thm:convergence,thm:expected-gap,thm:linear,prop:law-sharpness}). The mechanism also yields a certified
optimality ratio, projective staleness bounds (\cref{prop:variance-optimal,prop:staleness}), and $(m,n,N)$-free
law fitting via scale separation \eqref{eq:scale-sep}. With a $1/\xi$ anchor floor capping worst-case overhead
(\cref{prop:bounded-price}), $Q\ge 2$ clones turn stopping tails into an expected wait (\cref{thm:work,cor:clones}),
while \cref{prop:win} sets an honest break-even contract.

\smallskip
\item[Architectural insights] \Cref{sec:impl} realizes this model on the D-PDLP device grid and cuPDLPx FP64
kernels with an asynchronous GPU law producer and epoch-boundary adoption (\cref{fig:runtime-ecb}). To
prevent cache races, an $O(B)$-bitmask three-hop check packs commuting batches with exact serial-chain
equivalence, while checkpoints flush FP64 drift. Iterate Module $(z^{kL},\mu^k)$ governs those epoch draws
and $Q\ge 2$ parallel clones. Setting $U_e=I$ restores baseline D-PDLP/cuOpt sweeps with \pos{zero state conversion}.

\end{description}

\medskip
\subsection*{Limitations and Future work}

\medskip
\subsubsection*{Limitations}
Dissecting from the failure modes on each S-P-D axis, plus the arithmetic ensemble, we prospect three limitations as:

\begin{itemize}
\item First, \cref{prop:win} certifies an arithmetic concentration win in $(B_{\mathrm{eff}},\alpha,\chi_{\max})$.
On the opposite side, dense connective constraints push $\chi_\mu$ toward $B$ and trigger a fallback at
$\chi_{\max}$. Empirical benchmarks are still needed to verify this measure in practice. Evaluation will profile
realized residual concentration, batch occupancy, and inter-component latency (\cref{sec:complexity}).

\item Second, our convergence proofs pause restarts and hold $\mu$ after $k_{\mathrm{warm}}$ under
\cref{ass:bounded}. We have not yet analyzed continuous post-warm-up refits and PDLP stopping tolerances
with time-varying, topology-dependent Lyapunov tools. Those tools can fail on infeasible LPs,
which lack a masked ray limit. Establishing how checkpoints and Farkas ray detection behave under a moving
distribution will complete our infeasibility theory (\cref{sec:infeasibility}).

\item Third, \cref{rem:km} integrates scalar relaxation $\lambda_{\mathrm{km}}$, yet adapting per-sweep
Halpern anchoring and extrapolation to masked draws requires separate analysis even as \eqref{eq:masked-map}
preserves fixed points. Quantifying how much Green diffusion ($\beta>0$) lowers $D^W_{t_0}$ and tracking error
$\alpha$ on coupled LPs is an equally rich next step.
\end{itemize}

\medskip
\subsubsection*{Future work}
These gaps, anatomized above, point directly to four extensions that we deemed the most urgent.

\begin{itemize}
\item On the empirical side, one will deploy the batched executor over D-PDLP and cuPDLPx on MIPLIB 2017
and Mittelmann LPs \citep{gleixner2021miplib,mittelmann2005decision}. Those runs will directly determine
$(B_{\mathrm{eff}},\alpha,\chi_\mu)$ alongside $\overline F_\xi/F$; also they will reveal the commuting economy
with the new clone scaling $Q\ge 2$ and its attributing in wall-clock speedups under multiscale latency.

\item On the theoretical side, future work can estimate unknown blockwise LP sharpness $\gamma_a$ in
\cref{prop:law-sharpness} from epoch residuals to sharpen linear rates under uneven conditioning.
Extending our analysis to continuous post-warm-up refits, per-mesh Halpern restarts, and Green-driven
bounds on $D^W_{t_0}$ will close the remaining proof gaps.

\item Some applications produce instances with globally dense, connective constraints such as network models.
There, decoupling high-density linking rows-columns, from sparse block cores, can be invested via
bordered block-diagonal. Which upgrade can promise to keep $\chi_\mu$ low where pure clustering falls back.

\item Finally, learned priority estimators and RL-based mesh schedulers from the Learning-to-Optimize literature
can act as scheduler version producers, alongside global parameter policies such as GALLOP \citep{sul2026gallop}.
Paired with mesoscopic schemes such as checkpointed Anderson acceleration, they damp slow modes on nearly converged
iterates and can target the constraints' persistent hardness directly.
\end{itemize}

\newpage

\bibliographystyle{plainnat}
\bibliography{references}

\clearpage
\appendix

\section*{Appendix contents}
\begin{center}\small
  \renewcommand{\arraystretch}{1.2}
  \begin{tabular}{@{}p{0.84\linewidth}r@{}}
    \toprule
    \hyperref[app:proofs]{A\quad Proofs}\dotfill &
      \hyperref[app:proofs]{\pageref*{app:proofs}} \\
    \hyperref[app:clarification]{B\quad Design clarifications and preflight}\dotfill &
      \hyperref[app:clarification]{\pageref*{app:clarification}} \\
    \hyperref[app:ledger]{C\quad Ledger and additional discussion}\dotfill &
      \hyperref[app:ledger]{\pageref*{app:ledger}} \\
    \bottomrule
  \end{tabular}
\end{center}
\medskip

\section{Proofs}
\label{app:proofs}

\smallskip
\paragraph{Road map}
Every guarantee of \cref{sec:theory} follows from one inequality for the
shifted map, so we prove that inequality first.
From there, each later proof adds one ingredient: the mesh access set, the
sampling metric, a polyhedral error bound, a martingale estimate, or a count
of nonzeros.
Throughout, main-text results keep their section numbering, while auxiliary
statements proved here carry appendix numbers.

\medskip
\subsection{Conventions and the basic inequality}
\label{app:basic}

\smallskip
Throughout the appendix, a state is a pair $z=(x,\widetilde y)$, and a saddle
point $(x^\star,y^\star)$ is identified with the state whose shifted dual
equals $y^\star$.
Under this identification, $Z^\star$ is a closed convex subset of the state
space, and $X\times Y$ is the set of states whose two blocks are feasible.
For $t\ge t_0$, the symbol $\E_t$ denotes the conditional expectation given
the run through the formation of $z^t$, so the draw $e_t$ has conditional law
$\mu:=\mu^{k_{\mathrm{warm}}}$ given that history.

\smallskip
Because $\mathcal E$ contains every core, each block belongs to an active
mesh, and by the standing assumption of \cref{sec:prelim} the matrix $A$ has
no empty row or column.
Also, \cref{lem:descent} gives
$\E_{t_0}\|z^t-z^\star\|_H^2\le\|z^{t_0}-z^\star\|_H^2$ by induction, and
\eqref{eq:map-descent} gives $\|r^t\|_W\le2\|z^t-z^\star\|_W$.
Hence the increments, $\nu_{t+1}$, and $\zeta_{t+1}$ are square integrable,
and all expectations below are finite.

\vspace{0.3cm}
\begin{lemma}[Basic inequality]
  \label{lem:basic}
  Let $z$ be any state with shadow $\bar z=(\bar x,\bar y)$ and residual
  $r=\mathcal Tz-z$.
  Then every $v\in X\times Y$ satisfies
  \begin{equation}
    \mathcal H(\bar z,v)\le\tfrac12\|z-v\|_W^2-\tfrac12\|\mathcal Tz-v\|_W^2
      -\tfrac12\|r\|_M^2,
    \label{eq:basic}
  \end{equation}
  with $\mathcal H$ as in \cref{lem:ergodic-certificate}.
  Also, $(1-\vartheta)\|r\|_W^2\le\|r\|_M^2\le(1+\vartheta)\|r\|_W^2$, the
  fixed points of $\mathcal T$ are exactly the states of $Z^\star$, and
  \eqref{eq:map-descent} holds.
\end{lemma}

\begin{proof}
  Because $X$ and $Y$ are products of intervals and the step matrices are
  diagonal, each clamp is also the projection in the metric $\Gamma^{-1}$ or
  $\Sigma^{-1}$.
  Applying the variational characterization of a projection to $\bar y$ and
  to $\bar x$ in \eqref{eq:shifted-map} with $v=(v_x,v_y)\in X\times Y$ gives
  \begin{equation}
    \langle\widetilde y-\bar y,v_y-\bar y\rangle_{\Sigma^{-1}}
      \le\langle Ax-q,v_y-\bar y\rangle,
    \qquad
    \langle x-\bar x,v_x-\bar x\rangle_{\Gamma^{-1}}
      \le\langle c-A^\top\bar y,v_x-\bar x\rangle.
    \label{eq:two-projections}
  \end{equation}

  Because $\mathcal L$ is affine in each argument, expanding
  $\mathcal H(\bar z,v)=\mathcal L(\bar x,v_y)-\mathcal L(v_x,\bar y)$ yields
  the identity
  \[
    \langle c-A^\top\bar y,v_x-\bar x\rangle+\langle Ax-q,v_y-\bar y\rangle
    =-\mathcal H(\bar z,v)+\langle\bar y-v_y,A(\bar x-x)\rangle.
  \]
  With $\widetilde y^{+}:=\bar y-\Sigma A(\bar x-x)$ denoting the dual block of
  $\mathcal Tz$, the last term equals
  $\langle\bar y-v_y,\bar y-\widetilde y^{+}\rangle_{\Sigma^{-1}}$.
  We add the two inequalities of \eqref{eq:two-projections} and move that
  term to the left, giving
  \[
    \langle x-\bar x,v_x-\bar x\rangle_{\Gamma^{-1}}
    +\langle\widetilde y-\widetilde y^{+},v_y-\bar y\rangle_{\Sigma^{-1}}
    \le-\mathcal H(\bar z,v).
  \]

  With $r=(r_x,r_y)=(\bar x-x,\widetilde y^{+}-\widetilde y)$, substituting
  $v_y-\bar y=(v_y-\widetilde y^{+})-\Sigma Ar_x$ gives
  \begin{equation}
    \langle z-\mathcal Tz,v-\mathcal Tz\rangle_W+\langle r_y,Ar_x\rangle
    \le-\mathcal H(\bar z,v).
    \label{eq:basic-inner}
  \end{equation}
  By the three-point identity,
  $2\langle z-\mathcal Tz,v-\mathcal Tz\rangle_W
   =\|r\|_W^2+\|\mathcal Tz-v\|_W^2-\|z-v\|_W^2$, while the definition of $M$
  gives $\|r\|_M^2=\|r\|_W^2+2\langle r_y,Ar_x\rangle$.
  Inserting both into \eqref{eq:basic-inner} proves \eqref{eq:basic}.

  For the bounds on $M$, the Cauchy--Schwarz inequality and
  $\|\widehat A\|_2\le\vartheta$ give
  \[
    2|\langle r_y,Ar_x\rangle|
    =2|\langle\Sigma^{-1/2}r_y,\widehat A\,\Gamma^{-1/2}r_x\rangle|
    \le2\vartheta\|r_y\|_{\Sigma^{-1}}\|r_x\|_{\Gamma^{-1}}
    \le\vartheta\|r\|_W^2.
  \]

  For the fixed points, suppose $\mathcal Tz=z$.
  Then $\bar x=x$, and the dual block gives $\bar y=\widetilde y$, so
  \eqref{eq:shifted-map} establishes
  $\widetilde y=\proj_Y(\widetilde y+\Sigma(q-Ax))$ and
  $x=\proj_X(x-\Gamma(c-A^\top\widetilde y))$.
  These two equations state $A^\top\widetilde y-c\in \operatorname{nc}_X(x)$ and
  $q-Ax\in \operatorname{nc}_Y(\widetilde y)$, giving $0\in\Phi(z)+\operatorname{nc}_{X\times Y}(z)$.
  Conversely, the same equivalence shows that every saddle point is fixed.

  Finally, let $v=z^\star\in Z^\star$.
  Because $\bar z\in X\times Y$, the saddle property yields
  $\mathcal H(\bar z,z^\star)
   =\mathcal L(\bar x,y^\star)-\mathcal L(x^\star,\bar y)\ge0$, and
  \eqref{eq:basic} reduces to \eqref{eq:map-descent}.
\end{proof}

\subsection{Exact mesh step}
\label{app:mesh}

\smallskip
\paragraph{Which entries move}
Because the masked map commits coordinates of the full map, its proof only
tracks which entries each commit accesses.

\medskip
\begin{proof}[Proof of \cref{prop:mesh-realization}]
  Fix $e=(g,h)\in\mathcal E$ and a state $z=(x,\widetilde y)$ whose cache
  holds $Ax$.
  For each $h'\in I_e^+$, the entry
$\bar y_{h'}=\proj_{Y_{h'}}(\widetilde y_{h'}+\Sigma_{h'h'}(q_{h'}-(Ax)_{h'}))$ accesses only
the stored $\widetilde y_{h'}$ and the cache.
For each $g'\in J_e^+$, the entry $\bar x_{g'}$ reaches
$(A^\top\bar y)_{g'}=\sum_{h'\in\mathcal N(g')}A_{h'g'}\bar y_{h'}$, and
$\mathcal N(g')\subseteq\mathcal N(J_e^+)\subseteq I_e^+$ by
  \eqref{eq:closure}.
  For each $h'\in I_h$, the dual block of $\mathcal Tz$ receives
$(A(\bar x-x))_{h'}=\sum_{g'\in\mathcal N(h')}A_{h'g'}(\bar x_{g'}-x_{g'})$, and
$\mathcal N(h')\subseteq\mathcal N(I_h)\subseteq J_e^+$.
  Hence the step obtains $(\mathcal Tz)_{J_g}$ and $(\mathcal Tz)_{I_h}$
  exactly from the access set, and committing them alone is
  $z+U_e(\mathcal Tz-z)=\mathcal T_ez$.

  Because the step changes $x$ only on $J_g$ and the held dual only on $I_h$,
  linearity gives $A(x+\Delta x)=Ax+A_{:,J_g}\Delta x_{J_g}$ and
  $A^\top(y+\Delta y)=A^\top y+A_{I_h,:}^\top\Delta y_{I_h}$, so both caches
  stay exact.

  For the fixed points, $\mathcal T_ez=z$ holds for all $e\in\mathcal E$ if
  and only if $U_e(\mathcal Tz-z)=0$ for all $e\in\mathcal E$.
  Because every block belongs to an active mesh, the projectors $U_e$ cover
  every coordinate, so this condition is $\mathcal Tz=z$.
  By \cref{lem:basic}, that is $z\in Z^\star$.
\end{proof}

\medskip
\begin{proof}[Proof of \cref{lem:commute}]
  By the three stages of the previous proof, the committed blocks
  $(\mathcal Tz)_{J_g}$ and $(\mathcal Tz)_{I_h}$ are functions of
  $\widetilde y$ on $I_e^+$, of $x$ on $J_e^+$, and of the cache entries
  $(Ax)_{h'}$ with $h'\in I_e^+$.
  Because $(Ax)_{h'}=\sum_{g'\in\mathcal N(h')}A_{h'g'}x_{g'}$, these entries access $x$ on
  $\mathcal N(I_e^+)$, which contains $\mathcal N(I_h)$.
  Hence $U_e(\mathcal Tz-z)$ depends on $x$ only through
  $J_e^{\mathrm{in}}$ and on $\widetilde y$ only through $I_e^+$.

  Now $\mathcal T_{e_1}$ changes the state only on $J_{g_1}$ and $I_{h_1}$,
  which miss $J_{e_2}^{\mathrm{in}}$ and $I_{e_2}^+$ by hypothesis.
  The same holds for the held dual that $\mathcal T_{e_2}$ registers, because
  $\bar y_{I_{h_2}}$ accesses only $\widetilde y$ and $Ax$ on $I_{h_2}$.
  Therefore $U_{e_2}(\mathcal T-I)\mathcal T_{e_1}z=U_{e_2}(\mathcal T-I)z$, and
  \[
    \mathcal T_{e_2}\mathcal T_{e_1}z
    =\mathcal T_{e_1}z+U_{e_2}(\mathcal T-I)\mathcal T_{e_1}z
    =z+U_{e_1}(\mathcal T-I)z+U_{e_2}(\mathcal T-I)z.
  \]
  By symmetry, $\mathcal T_{e_1}\mathcal T_{e_2}z$ equals the same state.
  Because $J_{g_2}\subseteq J_{e_2}^{\mathrm{in}}$ and
  $I_{h_2}\subseteq I_{e_2}^+$, the two commit sets are disjoint, and the caches
  are linear in the held pair, so the two cache deltas add.

  Finally, let $e_1,\dots,e_k$ be consecutive draws whose meshes pairwise
  satisfy the conditions.
  Because each step changes the state only outside the inputs of every other
  mesh of the run, induction gives
  $\mathcal T_{e_k}\cdots\mathcal T_{e_1}z
   =z+\sum_iU_{e_i}(\mathcal T-I)z$.
  Because every summand is evaluated at the starting state, these $k$ steps can run
  concurrently.
  Any repeated mesh violates the conditions because its nonempty commit set
  lies inside its own inputs, $J_g\subseteq J_e^{\mathrm{in}}$ and
  $I_h\subseteq I_e^+$.
\end{proof}

\bigskip
\subsection{Descent and convergence}
\label{app:descent}

\smallskip
\paragraph{A new metric}
Under the held law $\mu$, the proofs below replace the metric $W$ of one full sweep
by the fixed metric $H=W\Pi^{-1}$ of one random mesh step.

\vspace{0.3cm}
\begin{lemma}[Increment and noise identities]
  \label{lem:increment}
  For $t\ge t_0$, the increment $\Delta z^t:=z^{t+1}-z^t$ and the centered
  increment $\nu_{t+1}:=\Delta z^t-\Pi r^t$ satisfy
  \begin{gather*}
    \E_t[\Delta z^t]=\Pi r^t,\qquad
    \E_t\|\Delta z^t\|_H^2=\|r^t\|_W^2,\\
    \E_t\|\nu_{t+1}\|_H^2=\|r^t\|_{W(I-\Pi)}^2\le(1-\pi_{\min})\|r^t\|_W^2,
  \end{gather*}
  so $\nu_{t+1}$ has mean zero.
\end{lemma}

\begin{proof}[Proof of \cref{lem:increment}]
  By \eqref{eq:masked-map}, $\Delta z^t=U_{e_t}r^t$, and $r^t$ is determined
  by $z^t$.
  Because block $a$ is committed exactly when the drawn mesh contains it,
  $\E_t[U_{e_t}]=\Pi$, which gives $\E_t[\Delta z^t]=\Pi r^t$.
  Because $U_e$ is a diagonal projector that commutes with $H$,
  \[
    \E_t\|\Delta z^t\|_H^2=\E_t\langle r^t,HU_{e_t}r^t\rangle
    =\langle r^t,H\Pi r^t\rangle=\|r^t\|_W^2.
  \]
  For the centered increment, $\E_t[\nu_{t+1}]=0$ and
  $\|\Pi r^t\|_H^2=\langle r^t,W\Pi r^t\rangle$, so we obtain
  $\E_t\|\nu_{t+1}\|_H^2=\E_t\|\Delta z^t\|_H^2-\|\Pi r^t\|_H^2
   =\|r^t\|_{W(I-\Pi)}^2$.
  From $I-\Pi\preceq(1-\pi_{\min})I$, we can establish the stated bound.
\end{proof}

\medskip
\begin{proof}[Proof of \cref{lem:descent}]
  Let $v$ be any state determined by the run through step $t$.
  Expanding the square and using \cref{lem:increment} together with
  $\langle\Pi r^t,z^t-v\rangle_H=\langle r^t,z^t-v\rangle_W$ gives
  \begin{equation}
    \E_t\|z^{t+1}-v\|_H^2
    =\|z^t-v\|_H^2+2\langle r^t,z^t-v\rangle_W+\|r^t\|_W^2
    =\|z^t-v\|_H^2+\|\mathcal Tz^t-v\|_W^2-\|z^t-v\|_W^2.
    \label{eq:exchange}
  \end{equation}
  At $v=z^\star\in Z^\star$, the bound \eqref{eq:map-descent} turns the last
  two terms into at most $-\|r^t\|_M^2$.
\end{proof}

\smallskip
\begin{proof}[Proof of \cref{rem:km}] Extending that identity, write $\lambda:=\lambda_{\mathrm{km}}\in(0,2-\vartheta)$ for brevity, so $\Delta z^t=\lambda U_{e_t}r^t$. By \cref{lem:increment} scaled by $\lambda$, we have $\E_t[\Delta z^t]=\lambda\Pi r^t$ and $\E_t\|\Delta z^t\|_H^2=\lambda^2\|r^t\|_W^2$. At any $z^\star\in Z^\star$, expanding the squared $H$-norm with $\langle\Pi r^t,z^t-z^\star\rangle_H=\langle r^t,z^t-z^\star\rangle_W$ gives \[ \E_t\|z^{t+1}-z^\star\|_H^2 = \|z^t-z^\star\|_H^2 + \lambda\bigl(2\langle r^t,z^t-z^\star\rangle_W+\|r^t\|_W^2\bigr) - \lambda(1-\lambda)\|r^t\|_W^2. \] By \eqref{eq:exchange} and \eqref{eq:map-descent}, the parenthesized bracket equals $\|\mathcal Tz^t-z^\star\|_W^2-\|z^t-z^\star\|_W^2\le-\|r^t\|_M^2$. Combining that bound with $\|r^t\|_M^2\ge(1-\vartheta)\|r^t\|_W^2$ from \cref{lem:basic} yields \[ \E_t\|z^{t+1}-z^\star\|_H^2 \le \|z^t-z^\star\|_H^2 - \lambda\bigl(\|r^t\|_M^2+(1-\lambda)\|r^t\|_W^2\bigr) \le \|z^t-z^\star\|_H^2 - \lambda(2-\vartheta-\lambda)\|r^t\|_W^2, \] which remains strictly contractive for every $\lambda\in(0,2-\vartheta)$. \end{proof} \medskip \paragraph{Unmasked partial extrapolation}
Consider the bilinear saddle:
\[
\min_{x\in\R^2}\max_{y\in\R^2}(-y^\top Ax), \qquad A=\bigl[\begin{smallmatrix}0&1\\1&0\end{smallmatrix}\bigr] \text{ and } \Gamma=\Sigma=\tau I
\]
for any $0<\tau<1$ (so $\|\widehat A\|_2=\tau<1$ and $Z^\star=\{(0,0)\}$), and uniform core draws $\Pr(b=1)=\Pr(b=2)=\tfrac12$.

Each unmasked local update on block $b$ forms
$x_b^+=x_b+\tau(A^\top y)_b$, partially extrapolates
$\tilde x_b=2x_b^+-x_b$ with $\tilde x_{-b}=x_{-b}$, and sets
$y_b^+=y_b-\tau(A\tilde x)_b$ (dual-first updates give the identical map).
Here $x_1^+=x_1+\tau y_2$, $y_1^+=y_1-\tau x_2$, and symmetrically for $b=2$.
Averaging the two draws cancels all cross terms identically, giving
\[
  \E_t\|z^{t+1}\|_2^2=\Bigl(1+\frac{\tau^2}{2}\Bigr)\|z^t\|_2^2
\]
for every $z^t\in\R^4$.
Thus $\E\|z^t\|_2^2=(1+\tau^2/2)^t\|z^0\|_2^2\to\infty$ for every $z^0\ne0$, ruling out any
positive-definite quadratic Lyapunov contraction $\E_t\|z^{t+1}\|_P^2\le\|z^t\|_P^2$ ($P\succ0$).
By continuity of the second-moment map, the same divergence persists with nonzero diagonal cores
where $\tilde x_b$ enters $(A\tilde x)_b$ directly (for instance,
$\displaystyle A_\delta=\bigl[\begin{smallmatrix}\delta&1\\1&-\delta\end{smallmatrix}\bigr]$
at $\delta=\tau=\tfrac12$ has $\|\widehat A_\delta\|_2=\sqrt{5}/4<1$ and
$\E_t\|z^{t+1}\|_2^2\ge1.02\|z^t\|_2^2$).

\medskip
\begin{thmproof}[Proof of \cref{thm:convergence}]
  \emph{Supermartingale.}
  Fix $v\in Z^\star$, and let $L_t(v):=\|z^t-v\|_H^2$.
  By \cref{lem:descent}, $\E_tL_{t+1}(v)\le L_t(v)-\|r^t\|_M^2$ for every
  $t\ge t_0$. Hence $L_t(v)$ is a nonnegative supermartingale with decrement
  $\|r^t\|_M^2$.

  \emph{Part (b).}
  We take $\E_{t_0}$ and sum over $t_0\le t<t_0+T$ to obtain
  $\sum_t\E_{t_0}\|r^t\|_M^2\le\|z^{t_0}-v\|_H^2$.
  We pick $v$ as the $H$-projection of $z^{t_0}$ onto $Z^\star$, making the
  right side $D_{t_0}$ and giving the bound, and the minimum is at most the
  average.

  \emph{Part (a).}
  From that summable bound, let $\widehat Z$ be a countable dense subset of $Z^\star$.
  By the Robbins--Siegmund theorem \citep{robbins1971convergence}, there is
  an event of probability one on which $L_t(\hat z)$ converges for every
  $\hat z\in\widehat Z$ and $\sum_t\|r^t\|_M^2<\infty$.
  On that event, $r^t\to0$, and $\|z^t-\hat z\|_H$ converges for every
  $\hat z\in\widehat Z$.
  Because $W\preceq H\preceq(B/\xi)W$,
  \[
    \bigl|\|z^t-z^\star\|_H-\|z^t-\hat z\|_H\bigr|
    \le(B/\xi)^{1/2}\|z^\star-\hat z\|_W
  \]
  uniformly in $t$, so density extends the convergence of
  $\|z^t-z^\star\|_H$ to every $z^\star\in Z^\star$, and $(z^t)$ stays bounded.
  Let $z^\infty$ be a cluster point of $(z^t)$.
  Because $\mathcal T$ is continuous and $r^t\to0$, we get
  $\mathcal Tz^\infty=z^\infty$, hence $z^\infty\in Z^\star$ by
  \cref{lem:basic}.
  Then $\|z^t-z^\infty\|_H$ converges and vanishes along a subsequence, and
  $H\succeq W$ gives $z^t\to z^\infty$.

  For the held pair, write $z^\infty=(x^\infty,y^\infty)$.
  Its primal block is the primal block of $z^t$, which converges to
  $x^\infty$.
  On dual block $I_h$, it stores the shadow $\bar y_{I_h}$ evaluated at the
  last step $\sigma_h(t)\le t$ whose mesh contained $h$.
  Because $\pi_h(\mu)\ge\xi/B$, given the run through step $t$, the next $j$
  draws all miss $h$ with probability at most $(1-\xi/B)^j$.
  Hence $\sigma_h(t)\to\infty$ almost surely.
  Because the shadow is a continuous function of the state and equals
  $y^\infty$ at $z^\infty$, the held dual converges to $y^\infty$.
\end{thmproof}

\smallskip
Continuing with the direct translation
\begin{proof}[Proof of \cref{cor:shadow-kkt}]
  From those limits, drop the index $t$ and recall that each clamp is nonexpansive in its
  diagonal metric.
  For the primal block, $\bar x=\proj_X(x-\Gamma(c-A^\top\bar y))$, so
  \[
    \bigl\|\bar x-\proj_X\bigl(\bar x-\Gamma(c-A^\top\bar y)\bigr)
    \bigr\|_{\Gamma^{-1}}\le\|x-\bar x\|_{\Gamma^{-1}}=\|r_x\|_{\Gamma^{-1}}.
  \]
  For the dual block, $\bar y=\proj_Y(\widetilde y+\Sigma(q-Ax))$, and the
  two projected arguments differ by
  $\widetilde y-\bar y+\Sigma A(\bar x-x)=-r_y$, so
  \[
    \bigl\|\bar y-\proj_Y\bigl(\bar y-\Sigma(A\bar x-q)\bigr)
    \bigr\|_{\Sigma^{-1}}\le\|r_y\|_{\Sigma^{-1}}.
  \]
  We square and add both bounds to get
  $\|r^{\mathrm{KKT}}(\bar z)\|_W\le\|r\|_W$.
  The rate then follows from $\|r\|_W^2\le\|r\|_M^2/(1-\vartheta)$ and
  \cref{thm:convergence}(b).
\end{proof}

\bigskip
\subsection{Linear convergence}
\label{app:linear}

\smallskip
\paragraph{Why Hoffman}
On a linear program, the residual map is piecewise affine, so Hoffman's
lemma can bound distance to the solution set by the residual on every ball.

\medskip
\begin{thmproof}[Proof of \cref{thm:linear}]
  \smallskip
  \emph{Error bound.}
  Under linear assumptions, residual map $r(z):=\mathcal Tz-z$ composes affine maps with
  coordinatewise clamps.
  Hence finitely many polyhedra $\Omega_p$ cover the state space, and
  $r(\cdot)$ is affine on each of them.
  Let $\mathbb B_R$ be the Euclidean ball of radius $R$, and set
  $d_R:=R+\dist_2(0,Z^\star)$, which bounds $\dist_2(z,Z^\star)$ on
  $\mathbb B_R$.

  On a piece with $Z^\star\cap\Omega_p\neq\emptyset$, this intersection is
  the solution set of the affine system $r(z)=0$ inside $\Omega_p$.
  Thus Hoffman's lemma \citep{hoffman1952approximate} supplies $\gamma_p$ with
  $\dist_2(z,Z^\star)\le\gamma_p\|r(z)\|_2$ for all $z\in\Omega_p$.
  On a piece with $Z^\star\cap\Omega_p=\emptyset$ that meets $\mathbb B_R$,
  the continuous function $\|r(\cdot)\|_2$ is positive on the compact set
  $\Omega_p\cap\mathbb B_R$, and its minimum $\underline r_p>0$ gives
  $\dist_2(z,Z^\star)\le(d_R/\underline r_p)\|r(z)\|_2$.
  We take the largest constant over the pieces and convert norms through
  the extreme diagonal entries of $W$ and $\|r\|_M^2\ge(1-\vartheta)\|r\|_W^2$,
  which yields a finite $\gamma_R\ge1$ with
  $\dist_W(z,Z^\star)\le\gamma_R\|\mathcal Tz-z\|_M$ on $\mathbb B_R$.

  \smallskip
  \emph{Contraction.}
  We combine that error bound with descent, setting $\tau_R:=\inf\{t\ge t_0:\|z^t\|_2>R\}$ and $p^t$ as the
  $H$-projection of $z^t$ onto $Z^\star$.
  By \cref{lem:descent},
  $\E_t\dist_H^2(z^{t+1},Z^\star)\le\E_t\|z^{t+1}-p^t\|_H^2
   \le\dist_H^2(z^t,Z^\star)-\|r^t\|_M^2$.
  On the event $\{t<\tau_R\}$, the error bound and
  $\dist_H^2\le\pi_{\min}^{-1}\dist_W^2$ give
  $\|r^t\|_M^2\ge(\pi_{\min}/\gamma_R^2)\dist_H^2(z^t,Z^\star)$.
  Because this event is determined by the run through step $t$ and
  $\mathbf 1\{t+1<\tau_R\}\le\mathbf 1\{t<\tau_R\}$,
  \[
    \E_t\bigl[\dist_H^2(z^{t+1},Z^\star)\mathbf 1\{t+1<\tau_R\}\bigr]
    \le\Bigl(1-\frac{\pi_{\min}}{\gamma_R^2}\Bigr)
       \dist_H^2(z^t,Z^\star)\mathbf 1\{t<\tau_R\}.
  \]
  We take $\E_{t_0}$ and apply induction from $t_0$ to obtain the stated rate.

  \smallskip
  \emph{Shadow.}
  Because the left side of \eqref{eq:map-descent} is nonnegative,
  $\|r^t\|_M^2\le\dist_W^2(z^t,Z^\star)\le\dist_H^2(z^t,Z^\star)$.
  With \cref{cor:shadow-kkt}, this gives
  $\|r^{\mathrm{KKT}}(\bar z^t)\|_W^2
   \le\dist_H^2(z^t,Z^\star)/(1-\vartheta)$, and the localized bound above
  gives the stated shadow rate.
  Under \cref{ass:bounded}, $\tau_R=\infty$ almost surely, and the indicator
  equals one.
\end{thmproof}

\medskip
\paragraph{The toolbox}
And then, the main warehouse of the appendix A, where we host the arsenal of surgical tools:

\smallskip
\begin{proposition}[Law-weighted LP sharpness]
  \label{prop:law-sharpness}
  Fix a radius $R$, let $\gamma_R$ be the least constant of \cref{thm:linear},
  and let $\gamma_H$ be the least constant with
  $\dist_H(z,Z^\star)\le\gamma_H\|\mathcal Tz-z\|_M$ on the ball of radius $R$.
  \begin{enumerate}[label=(\alph*)]
    \item $\gamma_R\le\gamma_H\le\gamma_R/\sqrt{\pi_{\min}}$.
    \item \Cref{thm:linear} holds with rate $1-\gamma_H^{-2}$ in place of
      $1-\pi_{\min}/\gamma_R^2$, and \cref{thm:work}(c) holds with that factor after
      enlarging $\gamma_H$ above one if needed.
    \item Suppose block LP sharpness constants $\gamma_a>0$ give every $z$ in
      the ball some $z^\star\in Z^\star$ with
      $\sum_a\gamma_a^{-2}\|V_a(z-z^\star)\|_W^2\le\|\mathcal Tz-z\|_M^2$.
      If $\mu$ obeys $\pi_a\ge(1-\xi)\gamma_a^2/\|\gamma_{\mathrm p}\|_2^2$
      on primal blocks and $\pi_a\ge(1-\xi)\gamma_a^2/\|\gamma_{\mathrm d}\|_2^2$
      on dual blocks, then
      $\gamma_H^2\le\max\{\|\gamma_{\mathrm p}\|_2^2,\|\gamma_{\mathrm d}\|_2^2\}/(1-\xi)$.
    \item If $Z^\star=\{z^\star\}$ with $\|z^\star\|_2<R$, then
      $\gamma_H^2\ge1/\pi_{\min}$.
  \end{enumerate}
\end{proposition}

\begin{proof}[Proof of \cref{prop:law-sharpness}]
  \emph{Part (a).}
  By \eqref{eq:lyapunov}, $W\preceq H\preceq\pi_{\min}^{-1}W$, so
  $\dist_W\le\dist_H\le\pi_{\min}^{-1/2}\dist_W$.
  We take suprema of $\dist_H(z,Z^\star)/\|\mathcal Tz-z\|_M$ over the ball
  of radius $R$ to get $\gamma_R\le\gamma_H\le\gamma_R/\sqrt{\pi_{\min}}$.

  \emph{Part (b).}
  In the contraction step of the proof of \cref{thm:linear}, the definition of
  $\gamma_H$ gives $\|r^t\|_M^2\ge\gamma_H^{-2}\dist_H^2(z^t,Z^\star)$ on
  $\{t<\tau_R\}$ directly, and the shadow bound stays unchanged.
  The proof of \cref{thm:work}(c) enters through the geometric factor alone.

  \emph{Part (c).}
  For any $z$ in the ball and the matching solution $z^\star$, marginals $\pi_a$
  of $\mu$ obey
  \[
    \dist_H^2(z,Z^\star)\le\sum_a\frac{\|V_a(z-z^\star)\|_W^2}{\pi_a}
    \le\max_a\frac{\gamma_a^2}{\pi_a}
      \sum_a\frac{\|V_a(z-z^\star)\|_W^2}{\gamma_a^2}
    \le\max_a\frac{\gamma_a^2}{\pi_a}\,\|\mathcal Tz-z\|_M^2,
  \]
  and inserting the proportional lower bounds caps the maximum at
  $\max\{\|\gamma_{\mathrm p}\|_2^2,\|\gamma_{\mathrm d}\|_2^2\}/(1-\xi)$.

  \emph{Part (d).}
  Inside that norm ratio, let block $a$ attain $\pi_{\min}$, choose $u\ne0$ supported on block $a$,
  and set $z=z^\star+\delta u$ with $\delta>0$ small enough that $\|z\|_2\le R$.
  Then $\dist_H^2(z,Z^\star)=\delta^2\|u\|_W^2/\pi_{\min}$, while
  \eqref{eq:map-descent} yields $\|\mathcal Tz-z\|_M^2\le\delta^2\|u\|_W^2$,
  so $\gamma_H^2\ge1/\pi_{\min}$.
\end{proof}

\bigskip
\subsection{Expected gap}
\label{app:gap}

\medskip
\paragraph{Split off noise}
For the gap, we hold \cref{lem:basic} at a general test point $v$ and separate
the sampling noise into a martingale that no longer depends on $v$.

\vspace{0.15cm}
\begin{lemma}[Ergodic certificate]
  \label{lem:ergodic-certificate}
  Let $\mathcal H(z,v):=\mathcal L(z_x,v_y)-\mathcal L(v_x,z_y)$.
  There are scalars $\zeta_{t+1}$ with $\E_t[\zeta_{t+1}]=0$ such that, for
  every $v\in X\times Y$ and $t\ge t_0$,
  \[
    \mathcal H(\bar z^t,v)\le\tfrac12\|z^t-v\|_H^2-\tfrac12\|z^{t+1}-v\|_H^2
      -\langle\nu_{t+1},v-v_0\rangle_H+\zeta_{t+1}
      -\tfrac12\|r^t\|_M^2.
  \]
\end{lemma}

\smallskip
\begin{proof}[Proof of \cref{lem:ergodic-certificate}]
  At any test state $v\in X\times Y$, write $\Delta z^t=\Pi r^t+\nu_{t+1}$.
  Expanding both squares, with
  $\langle\Pi r^t,z^t-v\rangle_H=\langle r^t,z^t-v\rangle_W$, gives
  \begin{align*}
    \tfrac12\|z^t-v\|_W^2-\tfrac12\|\mathcal Tz^t-v\|_W^2
      &=-\langle r^t,z^t-v\rangle_W-\tfrac12\|r^t\|_W^2,\\
    \tfrac12\|z^t-v\|_H^2-\tfrac12\|z^{t+1}-v\|_H^2
      &=-\langle r^t,z^t-v\rangle_W-\langle\nu_{t+1},z^t-v\rangle_H
        -\tfrac12\|\Delta z^t\|_H^2.
  \end{align*}
  We subtract and split $z^t-v=(z^t-v_0)-(v-v_0)$, so the first
  line equals
  \[
    \tfrac12\|z^t-v\|_H^2-\tfrac12\|z^{t+1}-v\|_H^2
    -\langle\nu_{t+1},v-v_0\rangle_H+\zeta_{t+1},
    \qquad
    \zeta_{t+1}:=\langle\nu_{t+1},z^t-v_0\rangle_H
      +\tfrac12\bigl(\|\Delta z^t\|_H^2-\|r^t\|_W^2\bigr).
  \]
  Because $\zeta_{t+1}$ is free of $v$, \cref{lem:increment} gives
  $\E_t[\zeta_{t+1}]=0$.
  Inserting this expression into \eqref{eq:basic} at $z=z^t$ proves the
  claim.
\end{proof}

From this landmark, we pose:
\begin{thmproof}[Proof of \cref{thm:expected-gap}]
  By convexity, the average $\bar z^T_{\mathrm{av}}:=\frac1T\sum_{t=t_0}^{t_0+T-1}\bar z^t$ lies in $X\times Y$.
  Affinity of $\mathcal H(\cdot,v)$ gives
  $T\mathcal H(\bar z^T_{\mathrm{av}},v)=\sum_{t=t_0}^{t_0+T-1}\mathcal H(\bar z^t,v)$.
  We rewrite the cross term of \cref{lem:ergodic-certificate} in the fixed metric
  $W$ as $\langle\nu_{t+1},v-v_0\rangle_H=\langle\Pi^{-1}\nu_{t+1},v-v_0\rangle_W$,
  and sum over $t_0\le t<t_0+T$.
  Telescoping and dropping nonpositive terms gives, for every $v\in\mathcal D$,
  \[
    T\,\mathcal H(\bar z^T_{\mathrm{av}},v)
    \le\tfrac12\|z^{t_0}-v\|_H^2
      -\Bigl\langle\sum_t m_{t+1},v-v_0\Bigr\rangle_W
      +\sum_t\zeta_{t+1},
  \]
  where $m_{t+1}:=\Pi^{-1}\nu_{t+1}$.

  We take the supremum over $v\in\mathcal D$ and apply the Cauchy--Schwarz
  inequality in $W$ to get
  \[
    T\,G_{\mathcal D}(\bar z^T_{\mathrm{av}})
    \le C_0+R_{\mathcal D}^W\Bigl\|\sum_t m_{t+1}\Bigr\|_W
      +\sum_t\zeta_{t+1}.
  \]
  We take $\E_{t_0}$ to remove the last sum because $\E_t[\zeta_{t+1}]=0$.
  Likewise $\E_t[m_{t+1}]=0$, so the martingale differences $m_{t+1}$ are
  orthogonal in the fixed inner product $W$.
  Because $\Delta z^t=U_{e_t}r^t$ and all matrices are diagonal,
  \cref{lem:increment} gives, with block residual norms $\rho^t_a:=\|V_ar^t\|_W$,
  \[
    \E_t\|m_{t+1}\|_W^2
    =\E_t\|\Pi^{-1}\Delta z^t\|_W^2-\|r^t\|_W^2
    =\|r^t\|_{W(\Pi^{-1}-I)}^2
    =F_{\rho^t}(\mu)-\|r^t\|_W^2.
  \]
  Jensen's inequality therefore yields
  $\E_{t_0}\bigl\|\sum_t m_{t+1}\bigr\|_W
   \le\bigl(\sum_t\E_{t_0}\|m_{t+1}\|_W^2\bigr)^{1/2}
   =\sqrt{\E_{t_0}[\mathcal V_T]}$,
  and dividing by $T$ gives \eqref{eq:gap}.
  Finally, $\Pi^{-1}-I\preceq(\pi_{\min}^{-1}-1)I$ and
  $\|r^t\|_W^2\le\|r^t\|_M^2/(1-\vartheta)$ combine with the supermartingale
  bound $\sum_t\E_{t_0}\|r^t\|_M^2\le D_{t_0}$ from the proof of
  \cref{thm:convergence}(b) to give
  $\E_{t_0}[\mathcal V_T]\le(\pi_{\min}^{-1}-1)D_{t_0}/(1-\vartheta)$.
\end{thmproof}

\medskip
\paragraph{Variance valuation}
With such we declare the second appendix proposition:
\begin{proposition}[Variance-sensitive gap bound]
  \label{prop:gap-variance}
  The bound \eqref{eq:gap} also holds with probability at least $1-\delta$
  after dividing its right side by $\delta$, for every $0<\delta<1$.
  Its variance term weighs each block's residual energy by $\pi_a^{-1}-1$,
  so step $t$ contributes $F_{\rho^t}(\mu)-\|r^t\|_W^2$.
\end{proposition}

\begin{proof}[Proof of \cref{prop:gap-variance}]
  Under that expectation bound, let $z^\star\in\mathcal D$ be a saddle point.
  Because $\bar z^T_{\mathrm{av}}\in X\times Y$ by convexity,
  $G_{\mathcal D}(\bar z^T_{\mathrm{av}})
   \ge\mathcal H(\bar z^T_{\mathrm{av}},z^\star)\ge0$.
  Markov's inequality applied to this nonnegative variable and to
  \eqref{eq:gap} gives the tail bound.
  For the second statement, the definition of $\Pi$ gives
  $\|r^t\|_{W(\Pi^{-1}-I)}^2=\sum_a(\pi_a^{-1}-1)\|V_ar^t\|_W^2
   =F_{\rho^t}(\mu)-\|r^t\|_W^2$.
\end{proof}

\bigskip
\subsection{Mesh law}
\label{app:law}

\medskip
\paragraph{Convexity objectives and Neyman effectiveness}
For the law, every statement reduces to convexity of $w^2/\pi$ in $\pi$ and
to the fact that each mesh holds one primal and one dual block.
Throughout, $\psi_e$, the certificate \eqref{eq:certificate}, and the
transportation problem \eqref{eq:transport} are those stated before
\cref{prop:variance-optimal}.
Because parts (b) to (d) never use that $w$ comes from a residual, $F$ can be
the energy of any nonzero nonnegative block vector.

\medskip
\begin{proof}[Proof of \cref{prop:variance-optimal}]
  \emph{Part (a).}
  \Cref{lem:increment} gives $\E_t[\Pi^{-1}\Delta z^t]=r^t$.
  Because $\Delta z^t=U_{e_t}r^t$ and all matrices are diagonal,
  $\E_t\|\Pi^{-1}\Delta z^t\|_W^2
   =\langle r^t,W\Pi^{-2}\Pi r^t\rangle=\|r^t\|_H^2$.
  Splitting this norm over blocks yields $\sum_aw_a^2/\pi_a=F(\mu)$.

  \emph{Part (b).}
  Each marginal $\pi_a$ is linear in $\mu$, and $\pi\mapsto w_a^2/\pi$ is
  convex on $\pi>0$. Hence $F$ is convex.
  On $\mathcal S_\xi$, every marginal is at least $\xi/B$, and hence $F$ is
  continuous on a compact set and attains its minimum.
  Because each mesh holds exactly one primal block, the primal marginals sum
  to one, and the Cauchy--Schwarz inequality gives
  \[
    \|w_{\mathrm p}\|_1^2
    =\Bigl(\sum_{a\text{ primal}}\frac{w_a}{\sqrt{\pi_a}}\sqrt{\pi_a}\Bigr)^2
    \le\sum_{a\text{ primal}}\frac{w_a^2}{\pi_a}.
  \]
  We can add the same bound on the dual side to prove
  $\|w_{\mathrm p}\|_1^2+\|w_{\mathrm d}\|_1^2\le F(\mu)$ for every law.
  If two minimizers differed in the marginal of a block with $w_a>0$, strict
  convexity of $\pi\mapsto w_a^2/\pi$ would put their midpoint strictly below
  both, so all minimizers share that marginal.

  \emph{Part (c).}
  Because $F$ is homogeneous of degree $-1$, Euler's identity gives
  $F(\mu)=\sum_e\mu_e\psi_e(\mu)$.
  We maximize the linear map $\mu'\mapsto\sum_e\mu'_e\psi_e(\mu)$ over
  $\mathcal S_\xi$ by placing the floor $\xi/B$ on every core mesh
  $e\in\mathcal E_{\mathrm{core}}$ and the free mass $1-\xi$ on a largest
  $\psi_e$, so its maximum is $\overline F_\xi(\mu)$ and
  $F(\mu)\le\overline F_\xi(\mu)$.

  For the lower bound, fix $\mu'\in\mathcal S_\xi$ and a scale $s>0$.
  By convexity of $\pi\mapsto w_a^2/\pi$, its tangent at $s\pi_a(\mu)$ lies
  below the curve, so
  \[
    \frac{w_a^2}{\pi_a(\mu')}
    \ge\frac{2w_a^2}{s\pi_a(\mu)}
      -\frac{w_a^2\,\pi_a(\mu')}{s^2\pi_a(\mu)^2}.
  \]
  We sum over blocks and regroup the last term over meshes to get
  \[
    F(\mu')\ge\frac2s F(\mu)-\frac1{s^2}\sum_e\mu'_e\psi_e(\mu)
    \ge\frac2s F(\mu)-\frac1{s^2}\overline F_\xi(\mu).
  \]
  We choose $s=\overline F_\xi(\mu)/F(\mu)$ and minimize over $\mu'$,
  which yields $F^\star_\xi\ge F(\mu)^2/\overline F_\xi(\mu)$.
  Finally, $\overline F_\xi(\mu)=F(\mu)$ holds exactly when $\mu$ maximizes
  that linear function over $\mathcal S_\xi$, which is the first-order
  condition $\langle\nabla F(\mu),\mu'-\mu\rangle\ge0$ characterizing
  minimizers of convex $F$.

  \emph{Part (d).}
  From those optimality conditions, if $\mu$ solves \eqref{eq:transport}, then $\mu\in\mathcal S_\xi$ and
  $F(\mu)=\|w_{\mathrm p}\|_1\sum_{a\text{ primal}}w_a
   +\|w_{\mathrm d}\|_1\sum_{a\text{ dual}}w_a
   =\|w_{\mathrm p}\|_1^2+\|w_{\mathrm d}\|_1^2$.
  Conversely, if some $\mu\in\mathcal S_\xi$ attains the bound, both
  Cauchy--Schwarz inequalities of part (b) are tight, forcing $\pi_a\propto w_a$
  on each side and fixing the constants to \eqref{eq:transport}.

  To decide feasibility, substitute $\mu_e=\frac{\xi}{B}\mathbf 1_{e\in\mathcal E_{\mathrm{core}}}+f_e$ with
  $f_e\ge0$, and recall that the floor adds $\xi/B$ to every block marginal.
  The marginal constraints then ask for a nonnegative flow on the bipartite
  graph $\mathcal E$ that ships the supply
  $w_g/\|w_{\mathrm p}\|_1-\xi/B$ out of each primal block and the demand
  $w_h/\|w_{\mathrm d}\|_1-\xi/B$ into each dual block, both totaling $1-\xi$.
  By the max-flow min-cut theorem \citep{ford1956maximal}, such a flow exists
  if and only if all supplies and demands are nonnegative and no set of
  primal blocks supplies more than its neighbors in $\mathcal E$ demand.
\end{proof}

\smallskip
\begin{proof}[Proof of \cref{rem:floor-price}]
  Because the constraints of \eqref{eq:law-program} are linear, a minimizer
  $\mu$ admits multipliers $\lambda$ and $\theta_e\ge0$ with
  $\partial_eF_w(\mu)+\lambda-\theta_e=0$ and
  $\theta_e\bigl(\mu_e-\frac{\xi}{B}\mathbf 1_{e\in\mathcal E_{\mathrm{core}}}\bigr)=0$ for every mesh.
  We multiply stationarity by $\mu_e$, sum over meshes, and apply Euler's identity
  $\langle\nabla F_w(\mu),\mu\rangle=-F_w(\mu)$ with $\sum_e\mu_e=1$ to get
  $\lambda=F_w^\star+\frac{\xi}{B}\sum_{e\in\mathcal E_{\mathrm{core}}}\theta_e$.
  For the subgradient, let $\mu'$ be feasible at another anchor share $\xi'$.
  Convexity, stationarity, equal total mass, and complementary slackness give
  \[
    F_w(\mu')\ge F_w(\mu)+\sum_e(\theta_e-\lambda)(\mu'_e-\mu_e)
    =F_w(\mu)+\sum_e\theta_e\Bigl(\mu'_e-\frac{\xi}{B}\mathbf 1_{e\in\mathcal E_{\mathrm{core}}}\Bigr)
    \ge F_w(\mu)+\frac{\xi'-\xi}{B}\sum_{e\in\mathcal E_{\mathrm{core}}}\theta_e.
  \]
  We minimize over $\mu'$ to see that $\frac{1}{B}\sum_{e\in\mathcal E_{\mathrm{core}}}\theta_e$ is a
  subgradient of $\xi\mapsto F_w^\star$ at $\xi$.
\end{proof}

\medskip
\paragraph{Stale laws}
Over the whole system of the proposition, we derive the key characteristic of the iterate version
\begin{proposition}[Staleness of a held version]
  \label{prop:staleness}
  Let $w$ and $w'$ be positive block vectors, and let
  $\Theta(w,w'):=\ln\max_a(w'_a/w_a)-\ln\min_a(w'_a/w_a)$ be Hilbert's
  projective distance \citep{birkhoff1957extensions,bushell1973hilbert}, and let
  $F^\star_\xi(w)$ denote the minimum of $F_w$ over $\mathcal S_\xi$.
  \begin{enumerate}[label=(\alph*)]
    \item Every $\mu\in\mathcal S_\xi$ obeys
      $F_{w'}(\mu)/F^\star_\xi(w')
      \le e^{2\Theta(w,w')}\,F_w(\mu)/F^\star_\xi(w)$, and the certified
      ratio $\overline F_\xi/F$ of \eqref{eq:certificate} grows from $w$ to
      $w'$ by at most the same factor.
    \item Weights \eqref{eq:score} built from positive residual vectors
      $\rho$ and $\rho'$ obey $\Theta(w,w')\le\eta\,\Theta(\rho,\rho')$.
    \item Two laws $\mu$ and $\mu'$ whose marginals are proportional to $w$ and to $w'$ on
      each side satisfy $\max_a\pi_a(\mu)/\pi_a(\mu')\le e^{\Theta(w,w')}$.
  \end{enumerate}
\end{proposition}

\smallskip
\begin{proof}[Proof of \cref{prop:staleness}]
  For positive vectors $w$ and $w'$, let $\underline\Theta$ and
  $\overline\Theta$ be the smallest and the largest of the log-ratios
  $\ln(w'_a/w_a)$.
  Then $e^{\underline\Theta}w\le w'\le e^{\overline\Theta}w$ entrywise, and
  $\Theta(w,w')=\overline\Theta-\underline\Theta$.

  \emph{Part (a).}
  Every law gives
  $e^{2\underline\Theta}F_w(\mu)\le F_{w'}(\mu)\le e^{2\overline\Theta}F_w(\mu)$.
  We minimize the left inequality over $\mathcal S_\xi$ to yield
  $F^\star_\xi(w')\ge e^{2\underline\Theta}F^\star_\xi(w)$, and dividing the
  right inequality by this bound gives the first claim.
  Each $\psi_e$ of \eqref{eq:certificate} scales with $w_a^2$ as well, so
  $\overline F_\xi$ obeys the same two bounds, and the certified ratio grows
  by at most $e^{2\Theta(w,w')}$.

  \emph{Part (b).}
  With $(\rho,\rho')$ in place of $(w,w')$, entrywise nonnegativity of
  $\mathcal G_\phi$ carries
  $e^{\underline\Theta}\rho\le\rho'\le e^{\overline\Theta}\rho$ over to
  $\tilde\rho:=\rho+\beta\,\mathcal G_\phi\rho$ and its counterpart
  $\tilde\rho'$, which gives $\Theta(\tilde\rho,\tilde\rho')\le\Theta(\rho,\rho')$.
  The entrywise power then multiplies every log-ratio by $\eta$.

  \emph{Part (c).}
  On the primal side, marginals equal
  $\pi_a=w_a/\|w_{\mathrm p}\|_1$ and $\pi'_a=w'_a/\|w'_{\mathrm p}\|_1$.
  Hence
  $\pi_a/\pi'_a=(w_a/w'_a)\,\|w'_{\mathrm p}\|_1/\|w_{\mathrm p}\|_1
  \le e^{\overline\Theta-\underline\Theta}$, and the reverse ratio and the
  dual side obey the same bound.
\end{proof}

\medskip
\paragraph{Beware of max-flow hurt}
One important note, of people who have suffered MCMF algorithms, is that the time complexity of such
solvers (i.e. Ford-Fulkerson, Edmonds–Karp) has like cubic scale over the state population.
This ties deeply into the joint measure formalism and complexity of matrix optimization.
We will pose why in this proposition:

\smallskip
\begin{proposition}[Law-fit arithmetic complexity]
  \label{prop:law-cost}
  For any nonzero $w\in\Rp^{2B}$, anchor $\xi\in(0,1)$, and tolerance
  $\varepsilon_{\mathrm{law}}>0$, Frank--Wolfe on \eqref{eq:law-program} over
  $\mathcal S_\xi$ attains $\overline F_\xi(\mu)\le(1+\varepsilon_{\mathrm{law}})F_w(\mu)$
  at total arithmetic cost
  \[
    C_{\mathrm{law}}(\varepsilon_{\mathrm{law}})
    =O\!\left(|\mathcal E|\,\frac{(1-\xi)^2 B^3}{\xi^3\varepsilon_{\mathrm{law}}}\right),
  \]
  independent of LP dimensions $(m,n,N)$ and of the scale of $w$.
\end{proposition}

\medskip
\begin{proof}[Proof of \cref{prop:law-cost}]
  Because $F_w$ is homogeneous of degree $-1$, Euler's identity gives
  $\langle -\nabla F_w(\mu),\mu\rangle=F_w(\mu)$, while \eqref{eq:certificate}
  yields $\max_{\mu'\in\mathcal S_\xi}\langle -\nabla F_w(\mu),\mu'\rangle=\overline F_\xi(\mu)$.
  The Frank--Wolfe duality gap therefore satisfies
  $g_{\mathrm{FW}}(\mu):=\max_{\mu'\in\mathcal S_\xi}\langle -\nabla F_w(\mu),\mu'-\mu\rangle
   =\overline F_\xi(\mu)-F_w(\mu)$.
  Because $F_w(\mu)\ge F^\star_\xi$, hitting $g_{\mathrm{FW}}(\mu)\le\varepsilon_{\mathrm{law}}F^\star_\xi$
  certifies $\overline F_\xi(\mu)\le(1+\varepsilon_{\mathrm{law}})F_w(\mu)$.

  For any $\tilde\mu,\mu,\mu'\in\mathcal S_\xi$ and $d:=\mu'-\mu$, every block obeys
  $\pi_a(\tilde\mu)\ge\xi/B$ and $|\Delta\pi_a|:=|\pi_a(\mu')-\pi_a(\mu)|\le 1-\xi$.
  By Taylor's theorem over convex $\mathcal S_\xi$, the curvature constant $C_F$ of $F_w$
  satisfies
  \begin{align*}
    C_F&\le\sup_{\tilde\mu,\mu,\mu'\in\mathcal S_\xi}d^\top\nabla^2 F_w(\tilde\mu)d
      =\sup_{\tilde\mu,\mu,\mu'\in\mathcal S_\xi}\sum_a\frac{2w_a^2}{\pi_a(\tilde\mu)^3}(\Delta\pi_a)^2\\
    &\le\frac{2(1-\xi)^2 B^3}{\xi^3}\|w\|_2^2
      \le\frac{2(1-\xi)^2 B^3}{\xi^3}F^\star_\xi,
  \end{align*}
  as $\|w\|_2^2\le\|w_{\mathrm p}\|_1^2+\|w_{\mathrm d}\|_1^2\le F^\star_\xi$ by
  \cref{prop:variance-optimal}(b).
  Standard Frank--Wolfe guarantees $\min_{0\le j\le J}g_{\mathrm{FW}}(\mu^{(j)})=O(C_F/J)$.
  Canceling $F^\star_\xi$ yields $J=O\bigl((1-\xi)^2 B^3/(\xi^3\varepsilon_{\mathrm{law}})\bigr)$
  iterations, each costing one $O(|\mathcal E|)$ pass to evaluate slopes and $\overline F_\xi$.
\end{proof}

\bigskip
\subsection{Arithmetic complexity}
\label{app:work}

\vspace{0.2cm}
\paragraph{Residency cost}
For the work bound, we charge each stage of a mesh step to nonzeros of the
columns in its access set.
In turn, random checkpoints convert averages over steps into statements about
tested iterates.

\medskip
\begin{thmproof}[Proof of \cref{thm:work}]
  \emph{Cost of a step.}
  Follow the three stages in the proof of \cref{prop:mesh-realization} for $e=(g,h)$.
  Forming $\bar y$ on $I_e^+$ costs $O(|I_e^+|)$, forming $\bar x$ on $J_e^+$
  costs $O(\nnz(A_{:,J_e^+}))=O(N_e)$, and forming the dual block on $I_h$
  and the two cache deltas costs $O(\nnz(A_{:,J_g})+\nnz(A_{I_h,:}))$.
  Because $\mathcal N(I_h)\subseteq J_e^+$ and $J_g\subseteq J_e^+$,
  every nonzero of $A_{I_h,:}$ and $A_{:,J_g}$ lies in $A_{:,J_e^+}$,
  and nonempty rows and columns give $|I_e^+|,|J_e^+|\le N_e$.

  \smallskip
  Hence one mesh step costs exactly $O(N_e)$, and an alias table of size $|\mathcal E|\le B^2$
  can draw each mesh in constant time. Each checkpoint evaluates the whole shadow and its
  KKT residual in $O(N+m+n)$ operations. Given the run up to the start of an epoch,
  its draws follow the version of that epoch, so one epoch of $L$ steps, one checkpoint,
  and one law fit have expected work $O(E_L)$.

  \medskip
  Throughout this proof, index epochs from $k_{\mathrm{warm}}$ by offsets $j=0,1,\dots$, with
  $T_{(j)}:=T_{k_{\mathrm{warm}}+j}$ denoting the uniform checkpoint on steps $t_0+jL\le t<t_0+(j+1)L$.
  Because $T_{(j)}$ is uniform on that window and independent of the run through epoch $j$,
  \begin{equation}
    \E_{t_0}\|r^{\mathrm{KKT}}(\bar z^{T_{(j)}})\|_W^2
    =\frac1L\sum_{t=t_0+jL}^{t_0+(j+1)L-1}
      \E_{t_0}\|r^{\mathrm{KKT}}(\bar z^t)\|_W^2.
    \label{eq:checkpoint-average}
  \end{equation}

  \emph{Part (a).}
  Set $K:=\lceil T_\varepsilon/L\rceil$, and choose an offset $j$ uniformly
  from $\{0,\dots,K-1\}$, independently of the run.
  Because each $T_{(j)}$ is uniform on its epoch, the combined checkpoint step
  $\widetilde T$ is uniform on $KL\ge T_\varepsilon$ steps, so Jensen's inequality
  and \cref{cor:shadow-kkt} give
  \[
    \E_{t_0}\|r^{\mathrm{KKT}}(\bar z^{\widetilde T})\|_W
    \le\Bigl(\frac1{KL}\sum_{t=t_0}^{t_0+KL-1}
      \E_{t_0}\|r^{\mathrm{KKT}}(\bar z^t)\|_W^2\Bigr)^{1/2}
    \le\Bigl(\frac{D_{t_0}}{(1-\vartheta)KL}\Bigr)^{1/2}
    \le\varepsilon.
  \]
  These $K\le(T_\varepsilon+L)/L$ epochs cost $O(KE_L)$ in expectation,
  which gives \eqref{eq:work}.

  \smallskip
  \emph{Part (b).}
  The minimum of $K$ numbers is at most their mean, so
  \eqref{eq:checkpoint-average} and \cref{cor:shadow-kkt} give
  \[
    \E_{t_0}\Bigl[\min_{0\le j<K}
      \|r^{\mathrm{KKT}}(\bar z^{T_{(j)}})\|_W^2\Bigr]
    \le\frac1{KL}\sum_{t=t_0}^{t_0+KL-1}
      \E_{t_0}\|r^{\mathrm{KKT}}(\bar z^t)\|_W^2
    \le\frac{D_{t_0}}{(1-\vartheta)KL}.
  \]
  No checkpoint of the first $K$ epochs from $k_{\mathrm{warm}}$ passes exactly
  when this minimum exceeds $\varepsilon^2$, and Markov's inequality bounds that
  probability as stated.

  \smallskip
  \emph{Part (c).}
  Under \cref{ass:bounded}, \cref{thm:linear} gives
  $\E_{t_0}\|r^{\mathrm{KKT}}(\bar z^t)\|_W^2
   \le(1-\pi_{\min}/\gamma_R^2)^{\,t-t_0}D_{t_0}/(1-\vartheta)$ on epoch $j$.
  Because every step of epoch $j$ satisfies $t-t_0\ge jL$, the
  average \eqref{eq:checkpoint-average}, with $q_L:=(1-\pi_{\min}/\gamma_R^2)^L\in(0,1)$, is at most
  $q_L^{\,j}D_{t_0}/(1-\vartheta)$.
  By Markov's inequality and
  $D_{t_0}/((1-\vartheta)\varepsilon^2)\le T_\varepsilon$, the checkpoint at
  offset $j$ fails with probability at most
  $\min\{1,T_\varepsilon q_L^{\,j}\}$.

  Because $k_\varepsilon>j$ requires that checkpoint to fail, summing tails with
  $j^\ast:=\lceil\ln T_\varepsilon/\ln(1/q_L)\rceil$, for which
  $T_\varepsilon q_L^{\,j^\ast}\le1$, gives
  \[
    \E_{t_0}[k_\varepsilon]=\sum_{j\ge0}\Pr(k_\varepsilon>j)
    \le j^\ast+\sum_{j\ge j^\ast}T_\varepsilon q_L^{\,j}
    \le j^\ast+\frac1{1-q_L}.
  \]
  For the work, epoch $j$ runs when $k_\varepsilon\ge j$, an event determined
  by earlier draws and checkpoints.
  Given the run up to the start of epoch $j$, that event is fixed and the
  epoch has expected work $O(E_L)$, so its contribution is at most
  $O(E_L)\Pr(k_\varepsilon\ge j)$.
  Summing over $j$ gives $O(E_L(\E_{t_0}[k_\varepsilon]+1))$.
\end{thmproof}

\smallskip
\begin{proof}[Proof of \cref{cor:clones}]
  Given the run up to $t_0$, the clones draw independent meshes and checkpoint
  steps under the held law $\mu$.
  Hence the events that clone $u$ passes no checkpoint of its first $K$ epochs
  are conditionally independent, and \cref{thm:work}(b) bounds each by
  $D_{t_0}/((1-\vartheta)KL\varepsilon^2)\le T_\varepsilon/(KL)$.
  Their product gives the tail.
  With $a:=T_\varepsilon/L$, the event $k^Q_\varepsilon\ge K$ requires
  every clone to fail its first $K$ epochs, so
  \[
    \E_{t_0}[k^Q_\varepsilon]=\sum_{K\ge1}\Pr(k^Q_\varepsilon\ge K)
    \le\sum_{K\ge1}\min\{1,(a/K)^Q\}
    \le a+1+\int_a^\infty(a/x)^Q\,dx=\frac{Q}{Q-1}\,a+1.
  \]
  Each epoch runs $Q$ clones, and the work argument of part (c) of
  \cref{thm:work} gives the stated work.
\end{proof}

\smallskip
And stepping up to the second proposition:
\begin{proof}[Proof of \cref{prop:bounded-price}]
  Because $\mu_e\ge\frac{\xi}{B}\mathbf 1_{e\in\mathcal E_{\mathrm{core}}}$ and each block
  belongs to one core mesh, every marginal satisfies $\pi_a\ge\xi/B$, which is
  part~(b).
  Thus $H=W\Pi^{-1}\preceq(B/\xi)W$, while uniform core sampling
  gives $\Pi=\frac{1}{B}I$ and metric $BW$.
  Because $D_{t_0}$ and $C_0$ are a minimum and a supremum of squared
  $H$-norms, they satisfy $D_{t_0}\le(B/\xi)D^W_{t_0}$ and
  $C_0\le\frac{B}{2\xi}\sup_{v\in\mathcal D}\|z^{t_0}-v\|_W^2$ (at most $1/\xi$
  times their uniform core values $BD^W_{t_0}$ and
  $\frac{B}{2}\sup_{v\in\mathcal D}\|z^{t_0}-v\|_W^2$), while $R_{\mathcal D}^W$
  uses the fixed metric $W$.
  For part~(c), if $\xi=1$ then $\mu_e=\frac{1}{B}\mathbf 1_{e\in\mathcal E_{\mathrm{core}}}$
  and $\chi_\mu=\chi_{\mathrm{core}}$ trivially; for $\xi<1$,
  $\mu'_e:=\bigl(\mu_e-\frac{\xi}{B}\mathbf 1_{e\in\mathcal E_{\mathrm{core}}}\bigr)/(1-\xi)$
  is a law on $\mathcal E$.
  Because \eqref{eq:inflation} is linear in the law and $N_e\le N$ gives
  $\chi_{\mu'}\le B$, we obtain
  $\chi_\mu=\xi\chi_{\mathrm{core}}+(1-\xi)\chi_{\mu'}
   \le\xi\chi_{\mathrm{core}}+(1-\xi)B$.

  \smallskip
  For the closing claims, $T_\varepsilon$ is
  $D_{t_0}/((1-\vartheta)\varepsilon^2)$ rounded up, and the coefficient
  $\pi_{\min}/\gamma_R^2$ is at least $\xi$ times its uniform core value
  $1/(B\gamma_R^2)$.
  Writing $T_{\mathrm{core},\varepsilon}:=\max\{1,\lceil BD^W_{t_0}/((1-\vartheta)\varepsilon^2)\rceil\}$
  for the uniform core count, the guard gives leading work
  $T_\varepsilon\chi_\mu N/B
   \le(T_{\mathrm{core},\varepsilon}/\xi)\,\chi_{\max}N/B$ up to rounding, which is
  $\chi_{\max}/(\xi\chi_{\mathrm{core}})$ times the uniform core baseline
  $T_{\mathrm{core},\varepsilon}\chi_{\mathrm{core}}N/B$.
\end{proof}

\medskip
Finally we certify our \hlt{winning condition} by the proof of the break-even theorem:
\begin{thmproof}[Proof of \cref{prop:win}]
  Because $W$ is diagonal and the blocks partition the coordinates,
  $\|\omega\|_2^2=\|z^{t_0}-z^\star_W\|_W^2=D^W_{t_0}>0$.
  On each side, the Cauchy--Schwarz inequality over its $B$ blocks gives
  $\|\omega_{\mathrm p}\|_2^2\le\|\omega_{\mathrm p}\|_1^2
   \le B\|\omega_{\mathrm p}\|_2^2$, and likewise on the dual side, so
  $B_{\mathrm{eff}}\in[1,B]$.
  Because \eqref{eq:energy-start} minimizes over $Z^\star$, its value at
  $z^\star_W$ bounds it, and
  $D_{t_0}\le F_\omega(\mu)=\sum_a\omega_a^2/\pi_a(\mu)$.

  Fix a primal block $a$ with $\omega_a>0$.
  Realization and tracking give
  $\pi_a(\mu)\ge(1-\xi)\hat w_a
   \ge(1-\xi)\,\omega_a/(\alpha\|\omega_{\mathrm p}\|_1)$, hence
  $\omega_a^2/\pi_a(\mu)\le\alpha\,\omega_a\|\omega_{\mathrm p}\|_1/(1-\xi)$.
  Summing over the primal blocks bounds their energy by
  $\alpha\|\omega_{\mathrm p}\|_1^2/(1-\xi)$, and the dual side follows in
  the same way.
  Adding both sides and inserting \eqref{eq:beff} gives
  $D_{t_0}\le\alpha B_{\mathrm{eff}}D^W_{t_0}/(1-\xi)$.

  For the work, multiplying this bound by $\chi_\mu N/B\le\chi_{\max}N/B$ gives
\[
D_{t_0}\,\chi_\mu\frac NB
\le\frac{\alpha\chi_{\max}}{1-\xi}\cdot\frac{B_{\mathrm{eff}}}{B}
      \cdot\frac{N}{N+m+n}\cdot D^W_{t_0}(N+m+n).
  \]
  The product of the first two factors is the price over the concentration,
  and the third factor is at most one.
  Hence the premise of \eqref{eq:win} puts the left side below
  $D^W_{t_0}(N+m+n)$, with the stated ratio.

  Finally, let tracking fail on a block set $\mathcal M$.
  By \cref{prop:bounded-price}(b), $\pi_a(\mu)\ge\xi/B$ on these blocks, so
  they add at most $(B/\xi)\|\omega_{\mathcal M}\|_2^2$ to $F_\omega(\mu)$,
  while the other blocks keep the bound above.
\end{thmproof}

\bigskip
\subsection*{Remark}

\medskip
\paragraph{Linear-regime comparison}
To leading order in $\ln T_\varepsilon$, part (c) certifies
$\ln T_\varepsilon/\ln(1/(1-\pi_{\min}/\gamma_R^2))$ mesh steps, and at $B=1$ the same
formula counts $\ln T^W_\varepsilon/\ln(1/(1-1/\gamma_R^2))$ full sweeps.
Because $x\mapsto-\ln(1-x)$ is convex and vanishes at zero,
$\ln(1/(1-\pi_{\min}/\gamma_R^2))\le\pi_{\min}\ln(1/(1-1/\gamma_R^2))$.
For the cost of a step, $J_g\subseteq J_e^+$ gives
$N_e\ge\nnz(A_{:,J_g})$, and the primal blocks partition the columns, so
\[
  \chi_\mu\ge\frac BN\sum_g\pi_g\,\nnz(A_{:,J_g})\ge B\pi_{\min}.
\]
Multiplying the step count by the expected step cost $\chi_\mu N/B$
therefore gives at least
$N\ln T_\varepsilon/\ln(1/(1-1/\gamma_R^2))$ nonzeros.
Because $D_{t_0}\ge D^W_{t_0}$ implies $T_\varepsilon\ge T^W_\varepsilon$,
this is at least the nonzero work of the certified sweeps, which is the
coarse parity statement of \cref{sec:complexity}.
Replacing $1-\pi_{\min}/\gamma_R^2$ by $1-\gamma_H^{-2}$ from
\cref{prop:law-sharpness} instead gives leading nonzero ratio
$(\chi_\mu/B)\cdot(\ln(1/(1-\gamma_R^{-2}))/\ln(1/(1-\gamma_H^{-2})))\cdot(\ln T_\varepsilon/\ln T^W_\varepsilon)$.
Because $x\le-\ln(1-x)\le x/(1-x)$ on $(0,1)$, this ratio is at most
$(\chi_\mu/B)\cdot(\gamma_H^2/(\gamma_R^2-1))\cdot(\ln T_\varepsilon/\ln T^W_\varepsilon)$,
which drops below one whenever $\gamma_H^2\chi_\mu<B(\gamma_R^2-1)$ up to the
logarithmic factor.

\medskip
\paragraph{Constants of the break-even}
At $B=1$, the single mesh has $\Pi=I$ and $N_e=N$, so part (a) of
\cref{thm:work} returns
$\lceil D^W_{t_0}/((1-\vartheta)\varepsilon^2)\rceil$ full sweeps of
cost $O(N+m+n)$.
Under uniform block marginals, $H=BW$ and hence $D_{t_0}=BD^W_{t_0}$.
For a general law, \eqref{eq:energy-start} holds because $H$ equals
$\pi_a^{-1}W$ on block $a$.
Because part (b) of \cref{prop:variance-optimal} holds for any block vector,
applying it to the block errors $\omega(z^\star)$ bounds $D_{t_0}$ below by
$\min_{z^\star}\bigl(\|\omega_{\mathrm p}\|_1^2
+\|\omega_{\mathrm d}\|_1^2\bigr)$.
Because each side has $B$ blocks, every $z^\star$ satisfies
$\|\omega\|_2^2\le\|\omega_{\mathrm p}\|_1^2+\|\omega_{\mathrm d}\|_1^2
\le B\|\omega\|_2^2$.
Minimizing over $z^\star$ therefore places that value between $D^W_{t_0}$
and $BD^W_{t_0}$, the range quoted in \cref{sec:complexity}.

\clearpage
\section{Design clarifications and preflight}
\label{app:clarification}

\smallskip
Across our contribution, \cref{sec:theory} establishes asymptotic convergence while \cref{sec:impl}
specifies the GPU state machine. Turning those guarantees into fast runs requires navigating hidden tradeoffs along the
\textbf{\hlt{S}}--\textbf{\hlt{P}}--\textbf{\hlt{D}} spine. Because those tradeoffs span the partition geometry, the sampling laws,
and the batch scheduler, they form a logical preflight for experimentalists. Each choice carries an operational check.

\medskip
\subsection{Choices along the SPD spine}
\label{app:clarification-rationales}

Along that spine, we trace every architectural decision back to a method pillar in \cref{sec:method} and its runtime module in \cref{sec:impl}. Each design choice maps cleanly to one execution stage.

\medskip
\paragraph{Spectral clusters}
For \textbf{\hlt{S}} (\cref{sec:graph,sec:impl-clust}), we keep transport sharpness $\kappa$ inside both the mixed coupling graph and the walk $\mathcal P_{\mathrm{crs}}$. When the coarse matrix sums $|\widehat A|^\kappa$ across blocks, a single exponent aligns the Green echoes with strong couplings inside the cores. As such, the coarse walk mirrors active paths. On the host, our partitioner stays stateless, with post-shuffling for residence locality. Stateless cuts protect NVLink bandwidth.

\smallskip
Without edge weighting ($\kappa=0$), spectral clustering cuts unweighted nonzeros, while the coarse walk $\mathcal P_{\mathrm{crs}}$ still weights strong couplings through $\kappa$.

\medskip
\paragraph{Dynamic masks}
Across that clustered layout (\cref{sec:mesh,sec:theory-descent,sec:impl-data}), standard PDHG \eqref{eq:pdhg-std} couples
$x$ and $y$ inside $M$, which blocks diagonal coordinate masking. Once we fold extrapolation into the shifted dual
$\widetilde y:=y-\Sigma A(x-x^{\mathrm{prev}})$, the Lyapunov metric $W=\diag(\Gamma^{-1},\Sigma^{-1})$ diagonalizes,
and the projector $U_e$ commutes with $H=W\Pi^{-1}$ (\cref{lem:increment,lem:descent}). By contrast, partial primal extrapolation
with a block clamp breaks contraction. Because the shifted dual can exit cone $Y$, we maintain a held feasible pair
$(x,y)\in X\times Y$ and compute exact shadows at checkpoints.

\smallskip
Those masked steps still demand safe concurrency across every epoch. Lock-free updates corrupt the primal cache $(Ax)_{I_e^+}$ and break shifted-dual cancellation. Because overlaps trigger data races, we pack draws into commuting batches $\mathcal B$ via the three-hop footprint $J_e^{\mathrm{in}}=J_g\cup\mathcal N(I_e^+)$ of \eqref{eq:footprint} and an $O(B)$-bit test (\cref{lem:commute}). Repeated draws always close a batch.

\medskip
\paragraph{Prioritized laws}
Over those commuting batches (\cref{sec:law,sec:gap,sec:impl-sched}), a flat floor $\mu_e\ge\xi/|\mathcal E|$ wastes draws on sparse halos and drags $\pi_{\min}$ toward $\xi/B^2$. Anchoring share $\xi/B$ on the diagonal cores instead guarantees $\pi_a(\mu)\ge\xi/B$ independently of $|\mathcal E|$, even when dense halos dominate edges (\cref{prop:bounded-price}). Every block stays within $1/\xi$ of uniform core sampling. The remaining $1-\xi$ mass flows through halos wherever coupling requires it.

\smallskip
By contrast, online priority queues mutate metric $H$ at every draw, so they break \cref{thm:convergence} and block alias-table batching. Holding one law $\mu^k$ per epoch amortizes the Frank--Wolfe fit behind step arithmetic. The certificate \eqref{eq:certificate} also skips refits when residuals preserve shape (\cref{prop:staleness}).

\medskip
\paragraph{Epoch clones}
Under that held law (\cref{sec:work,sec:impl-ctrl}), a single iterate clone faces a $1/K$ stopping tail (\cref{thm:work}(b)), giving an infinite expected wait for any epoch length $L$. We can run $Q\ge 2$ independent clones over matrix $A$ to compress that tail to $(T_\varepsilon/(KL))^Q$, while expected total work scales smoothly as $Q^2/(Q-1)$ (\cref{cor:clones}). At $Q=2$, total work hits its minimum.

\smallskip
Those extra clones also pack cross-clone commuting batches when sharp laws shrink single-clone GPU occupancy.

\medskip
\subsection{Notes about cost}
\label{app:clarification-cost}

Once those choices fix the runtime architecture, \cref{tab:exec} records stage costs across \cref{sec:work,sec:impl}. Practical speedups still turn on three operational cost rules.

\medskip
\paragraph{Access cost}
First, across \cref{sec:mesh,sec:impl-data}, a masked step pays $O(N_e)$ nonzeros over the full slice $J_e^+$ rather than a single tile. Forming the primal shadow on slice $J_e^+$ pulls every column of the neighbor set $\mathcal N(I_h)$ into the slice. Those cache updates touch both the active column block $J_g$ and the row block $I_h$ (\cref{prop:mesh-realization}). Because the operator $\mathcal T_e$ accesses $(Ax)_{I_e^+}$ alone, the dual cache serves strictly the $O(m+n)$ monitor.

\bigskip
\paragraph{Epoch overlap}
From that step cost, scale separation \eqref{eq:scale-sep} (\cref{sec:work,sec:impl-sched}) splits overhead into the checkpoint ratio $\delta_{\mathrm{chk}}=B/(\chi_\mu L)$ and the scheduler ratio $\delta_{\mathrm{sched}}=B(B^2+C_{\mathrm{law}})/(\chi_\mu L N)$. At each checkpoint, the solver sweeps $O(N+m+n)$ entries, tests Farkas rays, and flushes FP64 drift from both caches. Setting $L<B/\chi_\mu$ pushes $\delta_{\mathrm{chk}}$ above one. Checkpoints then dominate mesh work.

\smallskip
To overlap cleanly, hiding \texttt{FitLaw} behind the second half of an epoch requires $C_{\mathrm{law}}\le\tfrac{1}{2}L\chi_\mu N/B$, keeping slow law fits away from the step pipeline. Otherwise, $t_k^{\mathrm{sched}}>t_k^{\mathrm{pdhg}}$ stalls law adoption.

\medskip
\paragraph{Solver curvature}
Inside that scheduler budget (\cref{sec:law,sec:work}), Frank--Wolfe convergence on $F_w$ obeys \cref{prop:law-cost},
\[
  C_{\mathrm{law}}(\varepsilon_{\mathrm{law}})
  =O\!\left(|\mathcal E|\,\frac{(1-\xi)^2 B^3}{\xi^3\varepsilon_{\mathrm{law}}}\right).
\]
Through those inverse $\xi^3$ and $B^3$ terms, raising $B$ while shrinking $\xi$ and $\varepsilon_{\mathrm{law}}$ can spike $C_{\mathrm{law}}$ independently of $N$. We therefore keep $\xi$ moderate, and we use the certificate $\overline F_\xi(\mu^k)\le(1+\varepsilon_{\mathrm{law}})F_{w^k}(\mu^k)$ to skip full refits when the global scale decays.

\bigskip
\subsection{Preflight gates}
From those three cost rules, we assemble four preflight gates in \cref{tab:preflight}. Experimentalists can check every gate from the setup tables (\cref{sec:impl-clust}) or from warm-up epochs (\cref{sec:impl-sched,sec:impl-ctrl}). Together, these checks catch configuration errors before benchmarking starts.

\smallskip
\begin{table}[!htbp]
  \centering\footnotesize\setlength{\tabcolsep}{4pt}
  \caption{Four-gate logical preflight mapped to \cref{sec:impl} before full-scale evaluations.}
  \label{tab:preflight}
  \begin{tabular}{@{}*{1}{>{\raggedright\arraybackslash}p{0.18\linewidth}}*{1}{>{\raggedright\arraybackslash}p{0.24\linewidth}}*{1}{>{\raggedright\arraybackslash}p{0.24\linewidth}}*{1}{>{\raggedright\arraybackslash}p{0.26\linewidth}}@{}}
    \toprule
    Stage (Sec.) & Observable check & Safe regime & Action on breach \\
    \midrule
    Setup (\cref{sec:impl-clust}) & $\chi_{\mathrm{core}}$ and $\max_e N_e$ & $\chi_{\mathrm{core}}\ll\chi_{\max}$ & lower $B$, split dense rows, or set $U_e=I$ \\
    Epoch (\cref{sec:impl-sched,sec:impl-ctrl}) & $\delta_{\mathrm{chk}}=B/(\chi_\mu L)$, $t_k^{\mathrm{sched}}/t_k^{\mathrm{pdhg}}$ & $L\ge B/\chi_\mu$, ratio $\le 1$ & increase $L$, relax $\varepsilon_{\mathrm{law}}$, or raise $\xi$ \\
    Law (\cref{sec:gap}) & $\overline F_\xi/F$ and $\min_a\pi_a/\hat w_a$ & $\overline F_\xi/F\le 1+\varepsilon_{\mathrm{law}}$, share $\ge 1-\xi$ & add halos or reduce $\eta$ \\
    Batch (\cref{sec:impl-sched,sec:impl-data}) & mean $|\mathcal B|$ under $\mu^k$ & enough active tiles per launch & scale clones $Q\ge 2$ or lower $\eta$ \\
    \bottomrule
  \end{tabular}
\end{table}

\bigskip
\subsection{Failure modes}
\label{app:clarification-failure-modes}

Whenever any preflight gate fails, the breach exposes one of seven failure modes ordered along the \textbf{\hlt{S}}--\textbf{\hlt{P}}--\textbf{\hlt{D}} pillars and the system controller (\cref{sec:method,sec:theory,sec:impl}). Each mode traces a measurable root cause back to a design assumption.

\medskip
\subsubsection{Dense rows and thin access sets}
At setup under the \textbf{\hlt{S}} pillar (\cref{sec:graph,sec:impl-clust}), dense linking rows in block $I_h$ expand the neighbor set $\mathcal N(I_h)$ and slice $J_e^+$ across nearly every column. Even when a tile looks sparse, the step count $N_e$ climbs toward $N$, pushing $\chi_\mu$ toward $B$. Every step then pays full-sweep arithmetic while keeping sampling variance.

\smallskip
Because setup already fixes $N_e$ and the baseline $\chi_{\mathrm{core}}$, preflight catches that breach before step one. We apply guard $\chi_\mu>\chi_{\max}$ to switch cleanly to full sweeps ($U_e=I$) with zero conversion.

\medskip
\subsubsection{Sparse halos and blocked flow}
Beyond setup access sets (\cref{sec:law,sec:gap}), proportional transport \eqref{eq:transport} requires $\pi_a(\mu)\ge\xi/B$ on every block, yet the transport program turns infeasible whenever any share obeys $\hat w_a<\xi/B$. Over-pruning off-diagonal halos in $\mathcal E_{\mathrm{halo}}$ can also drop an exact minimizer of $F_w$ slightly below $(1-\xi)\hat w_a$.

\smallskip
When bipartite flow stalls, we set the diagonal core weights to $\mu_{(b,b)}=\frac{\xi}{B}+(1-\xi)u_b/\sum_{b'}u_{b'}$ via block peak $u_b:=\max\{\hat w_{\mathrm p,b},\hat w_{\mathrm d,b}\}$. That paired law ensures $\pi_a\ge\frac{1}{2}(1-\xi)\hat w_a$, and \cref{prop:win} then holds with $2\alpha$.

\medskip
\subsubsection{Coupled knobs and echo collapse}
Within that bipartite graph (\cref{sec:graph,sec:law}), five scheduler knobs $(\kappa,\phi,\beta,\eta,\xi)$ interact across scales. As $\phi\to 1^-$, the diffusion operator $\mathcal G_\phi$ converges row-wise to the stationary law of each component in $\mathcal P_{\mathrm{crs}}$ rather than uniform means. That limit flattens spatial contrast.

\smallskip
Under that echo limit (large $\phi$ and $\beta$), shifting transport sharpness $\kappa$ moves block weights much like shifting $\eta$. Ablations over $\eta$ therefore fix $(\kappa,\phi,\beta)$, while $\eta=0$ restores uniform weights ($0^0:=1$).

\medskip
\subsubsection{Error spread and interior anchor}
Outside parameter coupling (\cref{sec:work}), \cref{prop:win} drops below break-even when initial error spreads evenly ($B_{\mathrm{eff}}\approx B$) or hides inside quiet blocks. With missed error share $s_{\mathcal M}:=\|\omega_{\mathcal M}\|_2^2/\|\omega\|_2^2$, we obtain the bound $D_{t_0}\le\bigl(\frac{\alpha}{1-\xi}B_{\mathrm{eff}}+\frac{B}{\xi}s_{\mathcal M}\bigr)D^W_{t_0}$. Minimizing that multiplier over $\xi$ yields the interior anchor,
\[
  \xi^\star=\frac{\sqrt{Bs_{\mathcal M}}}{\sqrt{\alpha B_{\mathrm{eff}}}+\sqrt{Bs_{\mathcal M}}}.
\]
\smallskip
Under that trade-off, small $\xi$ exposes missed blocks to a severe $B/\xi$ penalty, while large $\xi$ surrenders the $B/B_{\mathrm{eff}}$ concentration gain.

\medskip
\subsubsection{LP sharpness on coupled models}
While that anchor protects sublinear distance $D_{t_0}$, linear contraction triggers a separate metric tension (\cref{sec:theory-descent}). On separable LPs, sampling proportional to $\gamma_a^2$ sharpens \cref{prop:law-sharpness}(c). On coupled LPs with a unique solution $Z^\star=\{z^\star\}$, part (d) forces $\gamma_H^2\ge 1/\pi_{\min}$. Concentrating mass onto the hot blocks therefore raises $\gamma_H^2$ to at least $B/\xi$.

\smallskip
Sublinear $D_{t_0}$ favors error-proportional draws, while linear $\gamma_H$ favors inverse block LP sharpness. Both goals align when active error sits on the hardest blocks.

\medskip
\subsubsection{Batch starvation at sharp laws}
Along that concentration axis (\cref{sec:mesh,sec:impl-sched}), raising $\eta$ cuts wasted work, yet consecutive draws from $\mu^k$ collide on the hot cores and three-hop neighborhoods $J_e^{\mathrm{in}}$. Because \cref{lem:commute} rejects repeats and overlaps, the batch width $|\mathcal B|$ shrinks toward one. Thus, multi-GPU lanes stall unless clones ($Q\ge 2$) fill the batch.

\medskip
\subsubsection{Post-warm-up drift and ray gaps}
Across later epochs (\cref{sec:impl-ctrl}), \cref{sec:theory} pauses restarts and holds $\mu:=\mu^{k_{\mathrm{warm}}}$. Adopting fresh fits $\mu^k:=\hat\mu$ creates metric jumps $\Lambda_k:=\max_a\pi_a(\mu^{k-1})/\pi_a(\mu^k)\in[1,B/\xi]$ across epoch boundaries. Those jumps expand $\|z^{kL}-z^\star\|_{H_k}^2$ unless mixing cools ($\sum_k(\Lambda_k-1)<\infty$) or each epoch satisfies $(B/\xi)(1-\pi_{\min}/\gamma_R^2)^L<1$.

\smallskip
Alongside metric jumps, three runtime shortcuts introduce distinct hazards (\cref{sec:impl-ctrl,sec:infeasibility}). Gating checkpoints on the $O(m+n)$ monitor drops \cref{thm:work}(b), and skipping FP64 flushes leaks rounding error into the primal cache. Per-sweep Halpern ($\lambda_{\mathrm{km}}>1$) stays outside our masked proofs, while stalled residuals hand over to $U_e=I$ so D-PDLP completes ray detection safely.

\clearpage
\section{Ledger and additional discussion}
\label{app:ledger}

\smallskip
Beyond those preflight guards and failure modes, \cref{app:ledger} aligns our prior-work bridges, claim statuses, and empirical controls along the \cref{sec:method,sec:theory,sec:impl,sec:conclusion} spine. Each item ties a mathematical role directly to a verification target.

\medskip
\subsection{Object bridges from prior work}
\label{app:bridges}

Inside that alignment, \cref{tab:bridges} maps each prior object to its shared role and its realization in \method. Every spore in \cref{fig:hub-spore} takes the weakest grade among its rows, linking prior theory to our modules.

\smallskip
\begin{table}[!htbp]
  \centering\footnotesize\renewcommand{\arraystretch}{1.26}
  \caption{Object-level bridges from prior work to \method. Grades:
  $\cong$ isomorphism, $\hookrightarrow$ embedding, $\sim$ analogy. A
  spore's grade in \cref{fig:hub-spore} is the weakest grade of its rows.}
  \label{tab:bridges}
  \begin{tabular}{@{}llllc@{}}
    \toprule
    Spore & Their object & Shared role & Our object & Grade \\
    \midrule
    First-order LP & Chambolle--Pock iteration & Fej\'er-monotone map
      & $\mathcal T$, case $B=1$ & $\cong$ \\
    & LP sharpness constant & Hoffman-type error bound
      & $\gamma_R$, \cref{thm:linear} & $\cong$ \\
    \addlinespace
    Distributed LP & nonzero-aware grid partition & load balance
      & capacity budget on $\mathcal A_0$ & $\hookrightarrow$ \\
    & graph partition, support routing & communication support
      & halo meshes, access sets & $\hookrightarrow$ \\
    \addlinespace
    Partitioning & normalized cut & partition quality
      & access inflation $\chi_\mu$ & $\sim$ \\
    \addlinespace
    Stochastic PD & inverse probabilities & unbiased block update
      & metric $H=W\Pi^{-1}$ & $\cong$ \\
    & random-sweeping Fej\'er argument & almost-sure convergence
      & \cref{lem:descent,thm:convergence} & $\cong$ \\
    \addlinespace
    Prioritized & Bellman error & local inconsistency
      & block residual $\rho_a$ & $\cong$ \\
    & discounted policy resolvent & residual diffusion
      & $\mathcal G_\phi$ on $\mathcal P_{\mathrm{crs}}$ & $\hookrightarrow$ \\
    & priority exponent, floor constant & concentration, floor
      & $\eta$, $\xi$ & $\hookrightarrow$ \\
    & full importance correction & bias correction & $\Pi^{-1}$ & $\cong$ \\
    \addlinespace
    Stratified & size times spread & spread of a stratum
      & block weight $w_a$ & $\cong$ \\
    & sampling fraction & budget share & marginal $\pi_a$ & $\cong$ \\
    & estimator variance & estimator second moment
      & energy $F_w(\mu)$ & $\cong$ \\
    \bottomrule
  \end{tabular}
\end{table}

\medskip
\subsection{Claim and system ledger}
\label{app:ledger-claims}

From those bridges, \cref{tab:claim-ledger} traces every mechanism across \cref{sec:method,sec:theory,sec:impl,sec:conclusion}, separating mathematical guarantees from system choices and empirical targets. Proven bounds and deferred extensions sit in separate rows.

\smallskip
\begin{table}[!htbp]
  \centering\footnotesize\setlength{\tabcolsep}{4pt}\renewcommand{\arraystretch}{1.26}
  \caption{Traceability ledger ordered along \cref{sec:method,sec:theory,sec:impl,sec:conclusion}.}
  \label{tab:claim-ledger}
  \begin{tabular}{@{}*{1}{>{\raggedright\arraybackslash}p{0.30\linewidth}}*{1}{>{\raggedright\arraybackslash}p{0.13\linewidth}}*{1}{>{\raggedright\arraybackslash}p{0.21\linewidth}}*{1}{>{\raggedright\arraybackslash}p{0.30\linewidth}}@{}}
    \toprule
    Claim or mechanism & Status & Anchor & Empirical verification target \\
    \midrule
    Exact masked step \& cache invariance & Derived & \cref{prop:mesh-realization} & $0$ discrepancy vs.\ full $\mathcal T_e$ on unit LPs \\
    Three-hop commuting batch equivalence & Derived & \cref{lem:commute} & bitmask batches match serial chain \\
    Almost-sure \& $O(1/T)$ gap (held $\mu$) & Derived & \cref{thm:convergence,thm:expected-gap} & residual decay after $k_{\mathrm{warm}}$ \\
    Linear LP contraction \& $\gamma_H$ rate & Derived & \cref{thm:linear,prop:law-sharpness} & linear slopes under bounded orbits \\
    Certified convex law \& staleness & Derived & \cref{prop:variance-optimal,prop:staleness} & $\overline F_\xi/F$ and refit skip rate \\
    $(m,n,N)$-free FW law cost & Derived & \cref{prop:law-cost} & $t_k^{\mathrm{sched}}\le t_k^{\mathrm{pdhg}}$ overlap \\
    Clone stopping tail ($Q\ge 2$) & Derived & \cref{cor:clones} & $Q=2$ vs.\ $Q=1$ pass epochs \\
    Concentration win \& $1/\xi$ cap & Derived & \cref{prop:bounded-price,prop:win} & measure $(B_{\mathrm{eff}},\alpha,\chi_\mu,\mathcal M)$ \\
    Async GPU refit, mask, 0-copy switch & Design spec & \cref{sec:impl} & batch width $|\mathcal B|$, NVLink traffic \\
    Continuous refits ($\Lambda_k$) \& restarts & Open / Deferred & \cref{sec:impl-ctrl,sec:conclusion} & metric jump $\Lambda_k$ and stability \\
    Per-mesh Halpern, reflection, Anderson & Open / Deferred & \cref{rem:km,sec:conclusion} & convergence under $\lambda_{\mathrm{km}}>1$ \\
    Masked ray convergence \& wall win & Open / Deferred & \cref{sec:infeasibility,sec:complexity} & ray fallback rate \& MIPLIB speedups \\
    \bottomrule
  \end{tabular}
\end{table}

\bigskip
\paragraph{Quarantined extensions}
Inside that ledger, we keep continuous post-warm-up refits and Anderson acceleration outside the theorem box of \cref{sec:theory}. Continuous refits form variable-metric quasi-Fej\'er sequences \citep{combettes2013variable} governed by metric jumps $\Lambda_k$. Once those jumps stabilize, checkpointed Anderson acceleration \citep{walkerni2011acceleration,toth2015anderson,zhou2026aapdhg} can act on the checkpointed states $z^{kL}$.

\medskip
\subsection{Benchmark controls for empirical work}
\label{app:eval-protocol}

Within that boundary, empirical studies on MIPLIB 2017 and Mittelmann suites \citep{gleixner2021miplib,mittelmann2005decision} can isolate algorithmic selectivity from engineering effects through three strict controls:
\smallskip
\begin{enumerate}[itemsep=3pt,topsep=3pt]
  \item \textbf{Shared baseline setup.} We hold presolve, Ruiz equilibration, step sizes $(\Gamma,\Sigma)$, FP64 arithmetic, Farkas ray tests, and stopping tolerances fixed across D-PDLP, cuOpt, cuPDLPx, and \method. Only masks and batch scheduling ($U_e$ versus $U_e=I$) vary across runs.
  \item \textbf{Joint SPD telemetry.} We report wall-clock speedups beside all observables of \cref{prop:win}. Those logs track $B_{\mathrm{eff}}$, $\alpha$, $\chi_\mu$, $\chi_{\mathrm{core}}$, $\overline F_\xi/F$, batch width $|\mathcal B|$, checkpoint ratio $\delta_{\mathrm{chk}}$, fallback frequency, and NVLink volume. Joint telemetry isolates every failure cause.
  \item \textbf{Replay determinism.} Each run logs cluster labels, adopted law version IDs $\mu^k$, per-clone RNG seeds, and checkpoint steps $T_k$. Because FP64 delta sums are non-associative, exact shadow sweeps and cache flushes at $T_k$ establish deterministic recovery boundaries for long multi-GPU runs.
\end{enumerate}

\medskip
\subsection{Scope and reproducibility}
\label{app:repro}

From those three controls, our theoretical bounds in \cref{sec:theory} rest on three explicit scope boundaries. First, scale separation \eqref{eq:scale-sep} ($\delta_{\mathrm{sched}}\ll 1$) requires large $N$ to amortize the $O(B^3)$ Green and Frank--Wolfe solves beside $O(N)$ checkpoints. Second, \cref{thm:linear,thm:work}(c) assume bounded orbits (\cref{ass:bounded}), paused restarts after $k_{\mathrm{warm}}$, and scalar $\lambda_{\mathrm{km}}=1$. Both results track the $W$-norm KKT residual, while empirical runs pair it with PDLP tolerances. Third, stateless partitioning relies on static cuts that keep halos thin, while dense global linking rows call for bordered block-diagonal handling.

\smallskip
Within those three boundaries, Appendices~\ref{app:proofs}, \ref{app:clarification}, and \ref{app:ledger} supply every derivation, preflight rule, failure boundary, and baseline control needed for independent audit and GPU implementation. Proofs and system design establish the mathematical contract, and measured speedups belong directly to controlled benchmarks under \cref{app:eval-protocol}.

\end{document}